\documentclass[10pt]{article}

\usepackage[T1]{fontenc}    
\usepackage[utf8]{inputenc} 
\usepackage{lmodern}        
\usepackage{microtype}      
\usepackage{bm}             
\usepackage{xspace}

\usepackage[margin=1in]{geometry} 

\usepackage{amsmath,amsthm,amssymb,mathtools, mathrsfs} 
\DeclareMathSizes{9.5}{9}{6}{5} 

\usepackage{array,booktabs}
\usepackage{graphicx} 
\graphicspath{{images/}}

\usepackage[shortlabels]{enumitem} 

\usepackage{algorithm}      
\usepackage{algpseudocode}  

\usepackage[section]{placeins} 

\usepackage{xcolor}

\usepackage[
    backend=biber,
    style=numeric,
    maxbibnames=99,        
    sorting=nyt,           
    giveninits=true,
    sortcites=true,
    doi=false
]{biblatex}

\renewbibmacro*{volume+number+eid}{%
    \printfield{volume}%
    \iffieldundef{number}
        {}
        {\printtext[parens]{\printfield{number}}}%
    \setunit{\addcomma\space}%
    \printfield{eid}%
}

\usepackage{hyperref} 
\hypersetup{
    colorlinks,
    citecolor = blue,
    linkcolor = blue,
    urlcolor  = blue
}

\newtheorem{theorem}{Theorem}[section]
\newtheorem{proposition}[theorem]{Proposition}
\newtheorem{lemma}[theorem]{Lemma}

\newtheorem*{theorem*}{Theorem}

\theoremstyle{definition}

\newtheorem{ass}{Assumption}
\newtheorem{remark}[theorem]{Remark}

\newcommand{\N}{\mathbb{N}}

\newcommand{\R}{\mathbb{R}}

\newcommand{\cA}{\mathcal{A}}
\newcommand{\cH}{\mathcal{H}}
\newcommand{\cX}{\mathcal{X}}
\newcommand{\cY}{\mathcal{Y}}

\newcommand{\cE}{\mathcal{E}}

\newcommand{\cD}{\mathcal{D}}
\newcommand{\cL}{\mathcal{L}}
\newcommand{\bF}{\bm{F}}
\newcommand{\bG}{\bm{G}}
\newcommand{\sF}{\mathscr{F}}
\newcommand{\sG}{\mathscr{G}}
\newcommand{\bH}{\bm{\cH}}
\newcommand{\bhF}{\widehat{\bF}}
\newcommand{\bhG}{\widehat{\bG}}
\newcommand{\bz}{\bm{z}}
\newcommand{\by}{\bm{y}}
\newcommand{\bw}{\bm{w}}
\newcommand{\bPhi}{\bm{\Phi}}
\newcommand{\bPsi}{\bm{\Psi}}

\DeclareRobustCommand{\rph}[1]{\mathrel{\phantom{#1}}} 

\DeclareMathOperator{\zer}{zer}
\DeclareMathOperator{\prox}{prox}
\DeclareMathOperator{\id}{Id}
\DeclareMathOperator{\dom}{dom}

\DeclareMathOperator{\argmin}{argmin}
\DeclareMathOperator{\dist}{dist}
\DeclareMathOperator{\graph}{gra}

\usepackage{todonotes}

\allowdisplaybreaks

\title{Fast diagonal methods for hierarchical variational inequalities}
\author{
    Radu Ioan Bo\c{t}\thanks{Faculty of Mathematics, University of Vienna,
    Oskar-Morgenstern-Platz 1, 1090 Vienna, Austria.
    \texttt{E-mail addresses:}
    \{radu.bot, robert.csetnek, david.alexander.hulett\}@univie.ac.at}
    \and
     Enis Chenchene\thanks{Independent,
    \texttt{E-mail address:}
    enis.chenchene@gmail.com}
\and
    Ernö Robert Csetnek\footnotemark[1]
    \and
    David A. Hulett\footnotemark[1]
}
\date{}

\begin{document}

\maketitle

\begin{abstract}
    We study a variational inequality over the zero set of a monotone inclusion in a real Hilbert space.  At each level,  the operator may be the sum of a Lipschitz continuous monotone operator and a maximally monotone operator. We first study a second-order system for
    single-valued operators, whose analysis motivates our subsequent algorithm for problems with set-valued terms at both levels. The algorithm combines fast reflected forward-backward splitting with a vanishing regularization. Under a Fitzpatrick-gap summability condition and suitable boundedness assumptions, we obtain last-iterate rates for the inner and regularized residuals, together with weak convergence of the weighted averages to a solution of the hierarchical problem. For a regularization parameter of order $k^{-\delta}$, with $0<\delta<1$, the inner residual is of order $\mathcal{O}(k^{-\delta})$ and, if the inner solution set is bounded, the absolute value of the outer Minty gap at the averages is of order $\mathcal{O}(k^{-(1-\delta)})$. We also treat the endpoint $\delta=1$. Finally, we derive a primal-dual algorithm for bilevel convex optimization with linear compositions at both levels and characterize the geometric condition in terms of the inner problem data.
\end{abstract}

\par\medskip


\begingroup
    \fontsize{9.5pt}{10.5pt}\selectfont
    \tableofcontents
\endgroup

\section{Introduction}
When a variational inequality admits several solutions, a second variational inequality can be used to select among them. For instance, given a nonempty, closed and convex subset $C$ of a real Hilbert space $\cH$ and two continuous monotone operators $F,G:\cH\to\cH$, one may wish to solve
\begin{equation}\label{eq:VI-example-intro}
    \text{find } x^{*}\in K \text{ such that }
    \langle z-x^{*},G(x^{*})\rangle\geq 0 \quad \forall z\in K,  \quad \text{where} \quad K:=\{x\in C:\langle y-x,F(x)\rangle\geq 0\ \forall y\in C\}.
\end{equation}
Such problems are referred to as \emph{hierarchical}, \emph{nested} or \emph{bilevel variational inequalities}. In a monotone game, for example, $K$ may represent the set of Nash equilibria. Minimizing a differentiable convex function over $K$ amounts to choosing its gradient as $G$. Allowing $G$ to be a general monotone operator also accommodates a second game played over the equilibrium set of the first one \cite{SamadiYousefian2025,LamparielloSagratellaSasso2025,DvurechenskyMarschnerShternStaudigl2026}.

We study the following more general problem in $\cH$:
\[
    \operatorname{VI}(G + \hat{G}, K) \text{: find }x^{*}\in K := \zer (F + \hat{F}) \text{ such that } 0\in (G + \hat{G})(x^{*}) + N_{K}(x^{*}).
\]
Here, $F: \cH \to \cH$ and $G: \cH \to \cH$ are continuous and monotone operators, $\hat{F},\hat{G}:\cH\to 2^{\cH}$ are (set-valued) maximally monotone operators,  and $N_{K}$ denotes the normal cone operator to $K$.  Since $F + \hat{F}$ is maximally monotone, its zero set $\zer (F + \hat{F}) = \{x \in \cH : 0 \in \zer (F + \hat{F})(x)\}$ is convex and closed.  We assume that the hierarchical problem $\operatorname{VI}(G + \hat{G}, K)$ admits at least one solution. Taking $\hat{F}=N_{C}$ and $\hat{G}=0$ yields precisely the nested variational inequality \eqref{eq:VI-example-intro}. One of the motivations for allowing a set-valued operator also at the outer level comes from structured bilevel optimization, to which we return at the end of this section.

Even when projecting onto $C$ is straightforward, projecting onto $K$ may already require solving a variational inequality. A way around this difficulty is to combine the two levels by means of a vanishing regularization: given $\varepsilon>0$, consider the inclusion:
\[
 \text{find } x_{\varepsilon} \in {\cH} \text{ such that }    0\in (F + \hat{F})(x_{\varepsilon}) + \varepsilon (G + \hat{G})(x_{\varepsilon}).
\]
The idea behind a \emph{diagonal method} is to perform iterations for this inclusion while simultaneously decreasing $\varepsilon$. Thus, the speed at which the regularization parameter vanishes determines how much weight is given to the selection criterion as the method progresses. Informally speaking, $\varepsilon$ must approach $0$ quickly enough to maintain feasibility at the inner level, yet slowly enough to retain information from the outer level. In hierarchical minimization, this idea has been investigated, among others, by Cabot \cite{Cabot2005} and Solodov \cite{Solodov2007-2}, and then extensively studied through continuous- and discrete-time schemes by Attouch and Czarnecki \cite{AttouchCzarnecki2010}, Peypouquet \cite{Peypouquet2012}, and in \cite{AttouchCabotCzarnecki2018, AttouchCzarneckiPeypouquet2011, BotCsetnek2014}, among other works. Recent accelerated schemes for convex objectives at both levels include \cite{MerchavSabachTeboulle2024,BotChencheneCsetnekHulett2025,ShternTaiwo2025}.

In the context of nested variational inequalities, Lampariello, Neumann, Ricci, Sagratella and Stein \cite{LamparielloEtAl2020} proposed an explicit Tikhonov method. Subsequently, Lampariello, Priori and Sagratella \cite{LamparielloPrioriSagratella2022} developed a projected averaging method allowing for mere monotonicity at both levels and provided complexity estimates. See also the regularization projection method of Hieu and Moudafi \cite{VanHieuMoudafi2021} and, for optimization under variational inequality constraints, the work of Kaushik and Yousefian \cite{KaushikYousefian2021}.

Of particular relevance to us is the work of Samadi and Yousefian \cite{SamadiYousefian2025}. For monotone and Lipschitz continuous mappings on a bounded, closed and convex set in finite dimensions, they applied Korpelevich's extragradient method \cite{Korpelevich1976} to the regularized variational inequality. Given a regularization parameter proportional to $(k+1)^{-\delta}$, with $0<\delta<1$, they obtained, at an average of the intermediate iterates, an inner dual gap of order $\mathcal{O}(k^{-\delta})$ and an upper bound of order $\mathcal{O}(k^{-(1-\delta)})$ for the outer dual gap. The distinction between the two statements is important. An average $x$ of points in $C$ need not belong to $K$, so that
\[
    \Gamma^{G,K}(x):=\sup_{z\in K}\langle x-z,G(z)\rangle
\]
may be negative. Under weak sharpness of order $q$ of the inner problem, they also obtain a lower bound of the form $-C_{0}k^{-\delta/q}$, with $C_{0}\geq 0$. For order-one weak sharpness and a constant regularization parameter below a known threshold, they obtain the faster rate $\mathcal{O}(1/k)$ for both the distance to $K$ and the absolute outer gap. For diminishing regularization, the same polynomial upper bounds have since been obtained for inertial extragradient methods by Marques Alves, Chen and Fukuda \cite{AlvesChenFukuda2025} and, in a Bregman setting, by Chen, Hori and Fukuda \cite{ChenHoriFukuda2026}.

Two recent developments in Hilbert spaces are particularly close to our setting. Marschner and Staudigl \cite{MarschnerStaudigl2025} and Cortild, Marschner and Staudigl \cite{CortildMarschnerStaudigl2025} consider a single-valued outer mapping over the zero set of a monotone inclusion. The latter authors accommodate a general maximally monotone inner operator with bounded domain and derive gap estimates for a double-loop scheme. Dvurechensky, Marschner, Shtern and Staudigl \cite{DvurechenskyMarschnerShternStaudigl2026} consider a mixed variational inequality at each level, with a convex, possibly nonsmooth function entering each inequality. This corresponds to taking $\hat{F}$ and $\hat{G}$ to be subdifferentials, provided the relevant subdifferential sum rule holds at the outer level. Their optimistic extragradient method gives rates for restricted gaps and, under additional assumptions, weak convergence of the averages. Their analysis also gives inner feasibility of weak cluster points of the intermediate iterates. For stochastic and finite-sum variants of hierarchical variational inequalities, we refer to \cite{KhalafiBoob2026,DvurechenskyEtAl2026,DvurechenskySchnebelShternStaudigl2026}.

Last-iterate estimates for the squared distance to the selected equilibrium are available in a game with a strongly monotone pseudogradient and a lower-level penalty \cite{TatarenkoLatafatBemporad2026}. Our interest here lies in estimating the inner residual at the current iterate under mere monotonicity at the outer level. When the outer operator comes from a convex objective, such estimates are already available. We studied the Regularized Proximal-Extragradient method (\textsf{Bi-EG}) \cite{BotChencheneHulett2026-2} and the Bilevel Fast Reflected Forward-Backward algorithm (\textsf{Bi-F-RFB}) \cite{BotChencheneHulett2026} for this purpose.  In particular, for $0<\delta<1$, the analysis of \textsf{Bi-F-RFB} gives a last-iterate inner residual of order $\mathcal{O}(k^{-\delta})$ and an absolute outer objective error of order $\mathcal{O}(k^{-(1-\delta)})$ at the same iterate, as well as weak convergence of the iterates, under the assumptions of \cite[Theorem~3.13]{BotChencheneHulett2026-2}. A key ingredient of the proof in \cite{BotChencheneHulett2026-2} is a correction to the energy involving the difference of two outer objective values. For a general monotone operator $G + \hat{G}$, there may be no such objective. This leads us to the following question:

\begin{center}
    \emph{Can one retain the last-iterate rate for the inner inclusion when the selection criterion is itself a variational inequality, and still quantify the error at the outer level?}
\end{center}

\noindent The answer turns out to be yes.  We estimate the inner and regularized residuals at the last-iterate and the outer Minty gap at an average weighted by the regularization parameters.  We achieve this by combining vanishing regularization with the Fast Reflected Forward-Backward algorithm of Bo\c{t}, Nguyen and Zong \cite{BotNguyenZong2025}, in the spirit of \textsf{Bi-F-RFB} \cite{BotChencheneHulett2026-2}, which yields our \emph{Hierarchical VI Fast Reflected Forward-Backward} algorithm (\textsf{VI-F-RFB}). For the underlying reflected forward-backward method and the related forward-reflected-backward method, see Cevher and V\~u \cite{CevherVu2021} and Malitsky and Tam \cite{MalitskyTam2020}, respectively. We estimate the inner and regularized residuals at the current iterate and the outer Minty gap at a weighted average. The weights are precisely the successive regularization parameters. This choice allows us to estimate both signs of the outer gap directly, without first estimating the distance of the average to $K$.

The present work continues a line of research on diagonal methods for increasingly general classes of hierarchical problems. In \cite{BotChencheneCsetnekHulett2025}, we considered bilevel convex optimization problems in which both the inner and outer levels consist of convex minimization problems. Subsequently, in \cite{BotChencheneHulett2026,BotChencheneHulett2026-2}, we extended this framework by replacing the inner minimization problem with a monotone inclusion, while retaining a convex objective at the outer level. In the present work, we take the corresponding step at the outer level, thereby arriving at a hierarchical variational inequality in which none of the operators $F$, $\hat{F}$, $G$ and $\hat{G}$ is required to be the gradient or subdifferential of a convex function.

\subsection{Dynamical system}
We first take $\hat{F}=\hat{G}=0$. Motivated by the Fast Optimistic Gradient Descent Ascent (OGDA) dynamics of Bo\c{t}, Csetnek and Nguyen \cite{BotCsetnekNguyen2025} and their extension in \cite{BotChencheneFadili2024}, we study the \emph{Hierarchical VI Fast OGDA} dynamics (\textsf{VI-F-OGDA} for short) for $t \geq t_0 >0$, 
\begin{equation*}\label{eq:system-intro}
    \ddot{x}(t)+\frac{\alpha}{t}\dot{x}(t)+\frac{d}{dt}\Phi_{t}(x(t))+\frac{c}{t}\Phi_{t}(x(t))=0, \tag{\textup{\textsf{VI-F-OGDA}}}
\end{equation*}
where $\Phi_{t}(x) := F(x) + \varepsilon(t) G(x)$, $\alpha>2$, $1<c<\alpha-1$ and $\varepsilon(t) = \frac{a}{t^{\delta}}$, with $a>0$ and $0<\delta\leq 1$. We can collect our findings in the following simplified statement. 
\begin{theorem*}[Informal statement]
    Let $x : [t_{0}, +\infty) \to \cH$ be a solution trajectory to \ref{eq:system-intro}.  Suppose Assumption \ref{ass:Attouch-Czarnecki} holds, and that $G$ is bounded along $t\mapsto x(t)$. Then,  as $t \to +\infty$,
    \[
        \|F(x(t))\| = 
        \begin{dcases}
            \mathcal{O}\left(\frac{1}{t^{\delta}}\right) & \text{if } 0 < \delta < 1, \\
            \mathcal{O}\left(\frac{\sqrt{\ln t}}{t}\right) & \text{if } \delta = 1.
        \end{dcases}
    \]
    Moreover, the $\varepsilon(t)$-weighted average $t\mapsto \bar{x}(t):=\frac{1}{\chi(t)} \int_{t_0}^t \varepsilon(s) x(s) ds$, where $\chi(t):= \int_{t_0}^t \varepsilon(s)ds$,  converges weakly to a solution to the hierarchical problem. If, in addition, $\zer F$ is bounded, then, as $t \to +\infty$,
    \[
        \left|\Gamma^{G,\zer F}(\bar{x}(t))\right|=
        \begin{dcases}
            \mathcal{O}\left(\frac{1}{t^{1 - \delta}}\right) & \text{if } 0<\delta<1,\\
            \mathcal{O}\left(\frac{1}{\ln t}\right) & \text{if } \delta=1,
        \end{dcases}
        \qquad
        \Gamma^{G, \zer F}(x):=\sup_{ z\in \zer F}\langle x - z, G(z)\rangle.
    \]
\end{theorem*}
\noindent See Proposition~\ref{prop:rate-Phi-t} and Theorem~\ref{thm:rates-cont} for the full details. 

\subsection{Numerical algorithm}
For the full problem $ \operatorname{VI}(G + \hat{G}, K)$,  we further assume that $F$ and $G$ are $L_{F}$- and $L_{G}$-Lipschitz continuous, respectively. Given $a>0$, $b\in\N$, $b\geq 1$, and $0<\delta\leq 1$, set for every $k \geq 1$
\[
    \varepsilon_{k}:=\frac{a}{(k+b)^{\delta}},\qquad
    \Phi_{k}:=F+\varepsilon_{k}G,\qquad \Psi_{k}:=\hat{F}+\varepsilon_{k}\hat{G}.
\]
To compute the iterate $x_{k}$, Algorithm~\ref{alg:VI-fast-rfb-intro} requires one evaluation of $\Phi_{k}$ at a reflected point and one application of the resolvent $J_{\gamma\Psi_{k}} = (\id + \gamma \Psi_k)^{-1}$, whose well-definedness will be ensured by the assumed maximal monotonicity of $\Psi_k$.  For $\hat{F}=N_{C}$ and $\hat{G}=0$, the latter step is simply a projection onto $C$. For general $\hat{F}$ and $\hat{G}$, computing this resolvent can be more demanding than evaluating the two resolvents separately.

\begin{algorithm}[H]
    \caption{\textsf{VI-F-RFB}: Hierarchical VI Fast Reflected Forward-Backward}
    \label{alg:VI-fast-rfb-intro}
    \begin{algorithmic}[1]
        \Require Initial points $x_{0}, y_{0}, w_{0} \in \cH$, $x_{1} = J_{\gamma \Psi_{1}}(y_{0} - \gamma\Phi_{1}(w_{0}))$, parameters $\alpha > 2$, $1 < c < \alpha - 1$, stepsize $0 < \gamma L_F < \frac{1}{2}$, regularization parameter $\varepsilon_{k} = \frac{a}{(k + b)^{\delta}}$, $a > 0$, $b\in \N$, $b\geq 1$, $0 < \delta \leq 1$.
        \For{$k = 1,2,\dots$}
            \State $y_k \gets x_{k} + \left( 1 - \frac{\alpha}{k + \alpha}\right) (x_{k} - x_{k - 1}) + \left(1 - \frac{c}{k + \alpha}\right)(y_{k - 1} - x_{k})$
            \State $w_{k} \gets x_{k} + (y_{k} - y_{k - 1})$
            \State $x_{k + 1} \gets J_{\gamma \Psi_{k + 1}} (y_{k} - \gamma \Phi_{k + 1}(w_{k}))$
        \EndFor
    \end{algorithmic}
\end{algorithm} 

\begin{theorem*}[Informal statement]
    Let $0 < \gamma L_{F}<1/2$ and suppose Assumption~\ref{ass:Attouch-Czarnecki-disc} holds,  that the iterates are bounded and that $\hat{G}$ is bounded on $(x_{k})_{k\geq 1}$. Then, for the selections $f_{k}\in (F + \hat{F})(x_{k})$ and $g_{k}\in (G + \hat{G})(x_{k})$ in \eqref{eq:def-xi},  we have,  as $k \to +\infty$,
    \[
        \|f_{k}\|+\|f_{k}+\varepsilon_{k}g_{k}\|=
        \begin{dcases}
            \mathcal{O}\left(\frac{1}{k^{\delta}}\right)& \text{if }0<\delta<1,\\
            \mathcal{O}\left(\frac{\sqrt{\ln k}}{k}\right) & \text{if }\delta=1.
        \end{dcases}
    \]
    Moreover, the $\varepsilon_{k}$-weighted average $(\bar{x}_{k})_{k\geq 1}$,  $\bar{x}_{k} := \frac{1}{\chi_k} \sum_{j=1}^k \varepsilon_j x_j$,  where $\chi_k:= \sum_{j=1}^k \varepsilon_j x_j$,  for every $k \geq 1$,  converges weakly to a solution of the hierarchical problem. If, in addition, $K$ is bounded, then, as $k \to +\infty$,
    \[
        \left|\Gamma^{G + \hat{G},K}(\bar{x}_{k})\right|=
        \begin{dcases}
            \mathcal{O}\left(\frac{1}{k^{1 - \delta}}\right) & \text{if }0<\delta<1,\\
            \mathcal{O}\left(\frac{1}{\ln k}\right) & \text{if }\delta=1,
        \end{dcases}
        \qquad
        \Gamma^{G + \hat{G},K}(x):=\sup_{\substack{z\in K\\g\in (G + \hat{G})(z)}}\langle x-z,g\rangle.
    \]
\end{theorem*}

\noindent Boundedness of the iterates follows from the geometric assumption when $\gamma L_{F}<1/6$ by Proposition~\ref{prop:boundedness-iterates}. For the precise statements, see Proposition~\ref{prop:rate-inner-discrete} and Theorem~\ref{thm:rates-disc}. In particular, at $\delta=1$ the accumulated weight $(\chi_{k})_{k \geq 1}$ still diverges, albeit logarithmically.

To compare the inner estimate with the gap estimates in the literature, consider again the case $\hat{F}=N_{C}$, with $C$ bounded. For every $y\in C$, monotonicity of $F$ and $f_{k}-F(x_{k})\in N_{C}(x_{k})$ give
\[
    \langle x_{k}-y,F(y)\rangle\leq\langle x_{k}-y,F(x_{k})\rangle
    \leq\langle x_{k}-y,f_{k}\rangle.
\]
Consequently,  for every $k \geq 1$
\[
    0\leq\Gamma^{F,C}(x_{k})\leq\operatorname{diam}(C)\dist(0,F(x_{k})+N_{C}(x_{k})).
\]
Indeed, the preceding inequalities hold for every selection in $F(x_{k})+N_{C}(x_{k})$. Thus, under our assumptions, the exponent obtained for the inner gap at an average in \cite{SamadiYousefian2025,AlvesChenFukuda2025} is attained at the last iterate. Table~\ref{tab:comparison} summarizes the comparison.

\begin{table}[H]
    \centering
    \caption{Selected guarantees for monotone outer operators and polynomially vanishing regularization, $0<\delta<1$. Each row is subject to the hypotheses of the cited result.}
    \label{tab:comparison}
    \small
    \setlength{\tabcolsep}{4pt}
    \begin{tabular}{@{}>{\raggedright\arraybackslash}p{.245\linewidth}>{\raggedright\arraybackslash}p{.215\linewidth}>{\raggedright\arraybackslash}p{.22\linewidth}>{\raggedright\arraybackslash}p{.245\linewidth}@{}}
        \toprule
        Method & Output & Inner estimate & Outer estimate\\
        \midrule
        Extragradient \cite{SamadiYousefian2025} and inertial variants \cite{AlvesChenFukuda2025,ChenHoriFukuda2026}
        & Average of intermediate iterates & Dual gap \(\mathcal{O}(k^{-\delta})\) & Dual gap \(\leq C_{1}k^{-(1-\delta)}\)\\
        \addlinespace
        Optimistic extragradient~\cite{DvurechenskyMarschnerShternStaudigl2026}
        & Average of intermediate iterates & Restricted gap \(\mathcal{O}(k^{-\delta})\) & Restricted gap \(\leq C_{2}k^{-(1-\delta)}\)\\
        \addlinespace
        Double-loop method \cite{CortildMarschnerStaudigl2025}
        & Average over $k$ outer iterations & Graph gap\newline\(\widetilde{\mathcal{O}}(k^{-\min\{\delta,1-\delta\}})\) & Dual gap \(\leq C_{3}k^{-(1-\delta)}\)\\
        \addlinespace
        Algorithm~\ref{alg:VI-fast-rfb-intro}
        & $x_{k}$ for the inner level, $\bar{x}_{k}$ for the outer level & Residual norm\newline\(\mathcal{O}(k^{-\delta})\) & Absolute Minty gap\newline\(\mathcal{O}(k^{-(1-\delta)})\) for bounded $K$\\
        \bottomrule
    \end{tabular}
    \par\smallskip
    \begin{minipage}{.99\linewidth}
        \footnotesize
        The upper estimates in the first three rows are complemented by lower estimates under appropriate sharpness assumptions. In \cite[Corollary~3.11]{CortildMarschnerStaudigl2025}, the inner estimate contains a logarithmic factor at $\delta=1/2$. Outer iterations there can require several inner iterations. The constants $C_{i},  i= 1,2,3,$ are independent of $k$.
    \end{minipage}
\end{table}

There is also a difference in the outer estimates. In the common setting $\hat{F} = N_{C}$, $\hat{G} = 0$, combining the published upper and lower bounds of \cite{SamadiYousefian2025} under weak sharpness of order $q$ gives an absolute gap estimate of order $\mathcal{O}(k^{-\min\{1-\delta,\delta/q\}})$. Whenever both sets of assumptions hold and $\delta/q < 1- \delta \Leftrightarrow \delta<q/(q+1)$, our estimate for the absolute gap at the regularization-weighted average has a larger decay exponent. The two estimates concern different averages, and our geometric assumption restricts the admissible choices of $\delta$.

\subsection{The geometric condition}
For a solution $x^{*}$ of the hierarchical problem and $p\in N_{K}(x^{*})$, our discrete assumption reads
\[
    \sum_{k=0}^{+\infty}\bigl[\mathcal{F}_{F + \hat{F}}(x^{*},\varepsilon_{k}p)
    -\sigma_{K}(\varepsilon_{k}p)\bigr]<+\infty,
\]
where $\mathcal{F}_{F + \hat{F}}$ is the Fitzpatrick function of $F + \hat{F}$ \cite{Fitzpatrick1988} and $\sigma_{K}$ is the support function of $K$. This is an operator version of the condition introduced by Attouch and Czarnecki \cite{AttouchCzarnecki2010} in the study of multiscale dynamics. Closely related conditions appear in the analysis of nonautonomous monotone inclusions \cite{AttouchCabotCzarnecki2018} and penalty schemes \cite{AttouchCzarneckiPeypouquet2011,BotCsetnek2014,BanertBot2015,QuStaudiglPeypouquet2026}. In particular, the summand is the Br\'ezis--Haraux function of $F + \hat{F}$~\cite{BrezisHaraux1976} evaluated at $(x^{*},\varepsilon_{k}p)$, since $\sigma_{K}(\varepsilon_{k}p)=\langle x^{*},\varepsilon_{k}p\rangle$.

It is instructive to compare this assumption with weak sharpness assumptions as considered in \cite{MarcotteZhu1998,SamadiYousefian2025,DvurechenskyMarschnerShternStaudigl2026}. Suppose, for instance, that for some $q>1$ and $\tau>0$,
\[
    \langle y-x^{*},u\rangle\geq\tau\dist(y,K)^{q}
    \qquad \forall (y,u)\in\graph (F + \hat{F}).
\]
For $\hat{F} = N_{C}$, this follows from the weak sharpness inequality in \cite{SamadiYousefian2025} by monotonicity. Since $\langle y-x^{*},p\rangle\leq\|p\|\dist(y,K)$, we obtain for every $s\geq 0$
\[
    0\leq\mathcal{F}_{F + \hat{F}}(x^{*},sp)-\sigma_{K}(sp)
    \leq\sup_{r\geq 0}\{s\|p\|r-\tau r^{q}\}
    =C_{q,\tau}(s\|p\|)^{q/(q-1)}.
\]
Hence, if this growth estimate holds at every hierarchical solution, $\delta>1-1/q$ suffices. In particular, the comparison above applies throughout $1-1/q<\delta<q/(q+1)$ in the bounded-set model under the remaining common assumptions. For $q=1$ the gap vanishes for all sufficiently small $s$, and one only needs finiteness of the remaining terms. In the mixed variational inequality setting, \cite[Assumption~3 and Appendix~B]{DvurechenskyMarschnerShternStaudigl2026} uses a bifunction transform which majorizes $\mathcal{F}_{F + N_{C}}$ and takes a supremum over the inner solution set. For constant stepsizes their summability condition implies ours on the common class of problems. Here we only test normals at solutions of the hierarchical problem.

The weak sharpness condition of \cite{SamadiYousefian2025} is not necessary for our analysis. For instance, take $C=[-1,1]$, $F(x)=x$ and $\hat{F}=N_{C}$. Then $K=\{0\}$, and the weak sharpness inequality $\langle y,F(0)\rangle\geq\tau |y|^{q}$ fails for every $\tau>0$ and $q\geq 1$. On the other hand, $\mathcal{F}_{F + N_{C}}(0,sp)=\sup_{|y|\leq 1}\{spy-y^{2}\}\leq s^{2}p^{2}/4$, so that Assumption~\ref{ass:Attouch-Czarnecki-disc} holds whenever $\delta>1/2$.

\subsection{A structured bilevel problem}
Finally, we consider the problem
\[
    \begin{aligned}
        &\text{minimize} && g(x)+\hat{g}_{1}(Bx)+\hat{g}_{2}(x)\\
        &\text{subject to} && x\in\argmin_{y\in\cH}\{f(y)+\hat{f}_{1}(Ay)+\hat{f}_{2}(y)\}.
    \end{aligned}
\]
The linear compositions occur at \emph{both} levels. Introducing a dual variable for each composition gives rise to the skew couplings $(A^{*}\lambda,-Ax)$ and $(B^{*}\mu,-Bx)$ in the formulation of the corresponding KKT optimality conditions. In particular, even though the outer objective is convex, its lifted operator need no longer be a gradient. This explains the usefulness of a variational inequality at the outer level. Under suitable qualification conditions, Proposition~\ref{prop:structured-reformulation} gives the precise reformulation. We derive the corresponding primal-dual algorithm and establish last-iterate estimates for the inner level and ergodic estimates for the outer level in Theorem~\ref{thm:structured-convergence}. The lifted inner zero set contains a free dual component and can thus be unbounded. The outer estimates follow directly from the primal-dual structure. We conclude by characterizing the geometric assumption through two summability conditions involving the primal and dual data of the inner problem in Proposition~\ref{prop:structured-AC}.

\section{Fast dynamics for the hierarchical VI problem with single-valued operators}\label{sec:continuous}

Let $\cH$ be a real Hilbert space and $F, G : \cH \to \cH$ be continuous and monotone operators.  We want to solve the monotone VI 
\begin{equation}\label{eq:VI-problem-cont}
    \operatorname{VI}(G, \zer F) \text{: find }x^{*} \in \zer F \text{ such that } 0 \in G(x^{*}) + N_{\zer F}(x^{*}).
\end{equation}
Equivalently, \eqref{eq:VI-problem-cont} may be rewritten as 
\[
    \operatorname{VI}(G, \zer F) \text{: find }x^{*} \in \zer F \text{ such that } \langle z - x^{*}, G(x^{*})\rangle \geq 0 \ \forall z\in \zer F.
\]
Recall that to study \eqref{eq:VI-problem-cont}, for $t\geq t_{0} > 0$ we will analyze the asymptotic properties of 
\begin{equation*}\label{eq:system}
    \ddot{x}(t) + \frac{\alpha}{t} \dot{x}(t) + \frac{d}{dt} \Phi_{t}(x(t)) + \frac{c}{t}\Phi_{t}(x(t)) = 0, \tag{\textup{\textsf{VI-F-OGDA}}}
\end{equation*}
where $\alpha > 2$, $1 < c < \alpha - 1$, and $\Phi_{t} : \cH \to \cH$ denotes the regularized operator defined by
\[
    \Phi_{t}(x) := F(x) + \varepsilon(t) G(x),
\]
and the regularization parameter $\varepsilon(t)$ is taken as $\varepsilon(t) := \frac{a}{t^{\delta}}$, with $a > 0$ and $0 < \delta \leq 1$.  We consider global classical solutions $x:[t_0 ,+\infty) \to \cH $ of class $C^2$ for which $t \mapsto \Phi_t(x(t))$ is continuously differentiable. 

We make the following standing assumption throughout this section. 
\begin{ass}
    The solution set of \eqref{eq:VI-problem-cont} is nonempty.  $F, G : \cH \to \cH$ are continuous and monotone operators. 
\end{ass} 

\subsection{A geometric assumption on \texorpdfstring{$F$}{}}
In order to derive meaningful convergence statements for \eqref{eq:VI-problem-cont}, we will be making the following assumption, which in its earliest form was formulated by Attouch and Czarnecki in \cite{AttouchCzarnecki2010}, but whose extension in the monotone operator setting was introduced by Bo\c t and Csetnek in \cite{BotCsetnek2014}. 
\begin{ass}\label{ass:Attouch-Czarnecki}
    We say the operator $F$ satisfies a Fitzpatrick-gap integrability condition if for every solution $x^{*}$ to \eqref{eq:VI-problem-cont} and every $p \in N_{\zer F}(x^{*})$,  we have
    \[
        \int_{t_{0}}^{+\infty} \Bigl[ \mathcal{F}_{F}(x^{*}, \varepsilon(t) p) - \sigma_{\zer F}(\varepsilon(t) p)\Bigr] dt < +\infty. 
    \]
\end{ass}
\noindent The \emph{Fitzpatrick function} of the operator $F$ is given by 
\[
    \mathcal{F}_{F}(x, u) := \sup_{y \in \cH} \bigl\{ \langle y, u\rangle + \langle x, F(y)\rangle - \langle y, F(y)\rangle\bigr\},
\]
and the \emph{support} function of $\zer F$ is given by 
\[
    \sigma_{\zer F}(u) := \sup_{y\in \zer F} \langle y, u\rangle.
\]
The following lemma will be fundamental to establishing our convergence results. An interpretation of $\varphi_{x^{*}, p}$, at least when the outer level is given by a convex objective, can be found in \cite{BotChencheneHulett2026-2}. 
\begin{lemma}\label{lem:assumptions}
    Let $x^{*}$ be a solution to \eqref{eq:VI-problem-cont} and let $p \in N_{\zer F}(x^{*})$, and define $\varphi_{x^{*}, p} : [0, +\infty) \to \overline{\R}$ by
    \[
        \varphi_{x^{*}, p}(s) := \mathcal{F}_{F}(x^{*}, s p) - \sigma_{\zer F}(s p). 
    \]
    Then, the following hold: 
    \begin{enumerate}[\rm (i)]
        \item $\varphi_{x^{*}, p}(s) \geq 0$ for every $s \geq 0$ and $\varphi_{x^{*}, p}(0) = 0$; 
        \item $\varphi_{x^{*}, p}$ is convex;
        \item $\varphi_{x^{*}, p}$ is nondecreasing on $[0, +\infty)$; 
        \item If $p^{*} = - G(x^{*})$, then for every $x \in \cH$ and every $s \geq 0$ we have 
        \[
            - \langle x - x^{*}, F(x)\rangle - s \langle x - x^{*}, G(x)\rangle \leq \varphi_{x^{*}, p^{*}} (s) \text{;}
        \]
        \item If $F$ satisfies Assumption \ref{ass:Attouch-Czarnecki}, then $\varphi_{x^{*}, p}(\varepsilon(t)) = o\left(\frac{1}{t}\right)$ as $t\to +\infty$. 
    \end{enumerate}
\end{lemma}
\begin{proof}
    (i) Since for $x, u \in \cH$ we have
    \[
        \mathcal{F}_{F}(x, u) \geq \sup_{y\in \zer F} \bigl\{ \langle y, u\rangle + \langle x, 0\rangle - \langle y, 0\rangle\bigr\} = \sup_{y\in \zer F} \langle y, u\rangle = \sigma_{\zer F}(u),
    \]
    it holds $\varphi_{x^{*}, p}(s) \geq 0$ for every $s\geq 0$. Furthermore, noting that $\sigma_{\zer F}(sp) = \langle x^{*}, s p\rangle$ (on account of $p \in N_{\zer F}(x^{*})$), we have 
    \[
        \varphi_{x^{*}, p}(0) = \sup_{y\in \cH} \{ \langle x^{*}, F(y)\rangle - \langle y, F(y)\rangle\} = \sup_{y\in \cH} - \langle y - x^{*}, F(y)\rangle = 0, 
    \]
    since $\langle y - x^{*}, F(y)\rangle \geq 0$ for every $y\in \cH$ and the inequality is saturated when $y = x^{*}$. 

    (ii) We write 
    \[
        \varphi_{x^{*}, p}(s) = \sup_{y\in \cH} \bigl\{ \langle y, sp\rangle + \langle x^{*}, F(y)\rangle - \langle y, F(y)\rangle\bigr\} - \langle x^{*}, sp\rangle = \sup_{y\in \cH} \bigl\{ s \langle y - x^{*}, p\rangle + \langle x^{*} - y, F(y)\rangle\bigr\}, 
    \]
    i.e., $\varphi_{x^{*}, p}$ is a pointwise supremum of affine functions in $s$, thus convex. 

    (iii) Take $0 \leq s_{1} < s_{2}$. The claim follows from (i) if $s_1=0$ or $\varphi_{x^{*},p}(s_2)=+\infty$. Otherwise, using the convexity of $\varphi_{x^{*}, p}$ together with $\varphi_{x^{*}, p}(0) = 0$ gives
    \begin{equation*}
        \varphi_{x^{*}, p}(s_{1}) = \varphi_{x^{*}, p}\left( \left(1 - \frac{s_{1}}{s_{2}}\right)\cdot 0 + \frac{s_{1}}{s_{2}} \cdot s_{2}\right) \leq \left(1 - \frac{s_{1}}{s_{2}}\right) \varphi_{x^{*}, p}(0) + \frac{s_{1}}{s_{2}} \varphi_{x^{*}, p}(s_{2}) = \frac{s_{1}}{s_{2}} \varphi_{x^{*}, p}(s_{2}) \leq \varphi_{x^{*}, p}(s_{2}). 
    \end{equation*}

    (iv) We use the fact that $\sigma_{\zer F}(s p^{*}) = \langle x^{*}, sp^{*}\rangle$, together with the monotonicity of $G$ and the definition of the Fitzpatrick function of $F$ to obtain, for every $x \in \cH$, 
    \begin{align*}
        -\langle x - x^{*}, F(x)\rangle - s \langle x - x^{*}, G(x)\rangle &\leq - \langle x - x^{*}, F(x)\rangle - s \langle x - x^{*}, G(x^{*})\rangle \\
        &= \langle x, s p^{*}\rangle + \langle x^{*}, F(x)\rangle - \langle x, F(x)\rangle - \langle x^{*}, s p^{*}\rangle \\
        &= \langle x, s p^{*}\rangle + \langle x^{*}, F(x)\rangle - \langle x, F(x)\rangle - \sigma_{\zer F}(s p^{*}) \\
        &\leq \sup_{y\in \cH} \Bigl\{ \langle y, s p^{*}\rangle + \langle x^{*}, F(y)\rangle - \langle y, F(y)\rangle\Bigr\} - \sigma_{\zer F}(s p^{*}) \nonumber \\
        &= \mathcal{F}_{F}(x^{*}, s p^{*}) - \sigma_{\zer F}(s p^{*}). 
    \end{align*}

    (v) Assumption \ref{ass:Attouch-Czarnecki} means that $\int_{t_{0}}^{+\infty} \varphi_{x^{*}, p}(\varepsilon(t)) dt < +\infty$. For $t \geq 2t_{0}$, we focus on the interval $[t/2, t]$. Since $\varepsilon$ is decreasing, we have $\varepsilon(t) \leq \varepsilon(s)$ for all $s \in [t/2, t]$. Since $\varphi_{x^{*}, p}$ is monotonically increasing, this gives $\varphi_{x^{*}, p} (\varepsilon(t)) \leq \varphi_{x^{*}, p}(\varepsilon(s))$ for every $s \in [t/2, t]$, which entails
    \[
        \frac{t}{2} \cdot \varphi_{x^{*}, p}(\varepsilon(t)) \leq \int_{t/2}^{t} \varphi_{x^{*}, p}(\varepsilon(s)) ds  \to 0
    \]
    as $t\to +\infty$. 
\end{proof}

\subsection{Energy estimates and convergence results}
Here, we will develop the energy analysis which will aid us in establishing the convergence properties of \ref{eq:system}. Let $x : [t_{0}, +\infty) \to \cH$ be a solution trajectory to \ref{eq:system}, let $z\in \cH$, and let $x^{*}$ be a solution to \eqref{eq:VI-problem-cont}. For $0 < \lambda < \alpha - 1$ and $t\geq t_{0}$, set
\begin{equation}\label{eq:def-cD-cE-cont}
    \left\{
        \begin{aligned}
            \beta &:= \frac{2(\alpha - c - 1)}{\alpha - 2}, \quad \varsigma := 2\beta(c - 1), \\
            \cD_{z}(t) &:= \frac{1}{2(\alpha - c)} \left\| t \bigl( \dot{x}(t) + \Phi_{t}(x(t))\bigr) + (\alpha - c)(x(t) - z)\right\|^{2} + \frac{c - 1}{2} \| x(t) - z\|^{2}, \\
            V(t) &:= 2\lambda (x(t) - x^{*}) + t \bigl( 2\dot{x}(t) + \beta \Phi_{t}(x(t))\bigr), \\
            \cE(t) &:= \frac{1}{2} \| V(t)\|^{2} + 2\lambda(\alpha - 1 - \lambda)\| x(t) - x^{*}\|^{2} + 2\lambda(2 - \beta) t \langle x(t) - x^{*}, \Phi_{t}(x(t))\rangle \\
            &\rph{:=}{} + \frac{\beta(2 - \beta)}{2} t^{2} \| \Phi_{t}(x(t))\|^{2}. 
        \end{aligned}
    \right.
\end{equation}
\begin{lemma}\label{lem:Ez-descent}
    Let $x : [t_{0}, +\infty) \to \cH$ be a solution trajectory to \ref{eq:system}. Then, for every $z\in \cH$ and $t\geq t_{0}$, we have 
    \begin{equation*}
        \dot{\cD}_{z}(t) = - \frac{c - 1}{\alpha - c} t \bigl\| \dot{x}(t) + \Phi_{t}(x(t))\bigr\|^{2} - (c - 1) \langle x(t) - z, \Phi_{t}(x(t))\rangle. 
    \end{equation*}
\end{lemma}
\begin{proof}
    According to \eqref{eq:system}, we have, for every $t\geq t_{0}$,
    \begin{align*}
        &\rph{=}{}\frac{d}{dt} \left( \frac{1}{2(\alpha - c)} \left\| t \bigl( \dot{x}(t) + \Phi_{t}(x(t))\bigr) + (\alpha - c)(x(t) - z)\right\|^{2} \right) \\
        &= \frac{1}{\alpha - c} \Bigl\langle t \bigl( \dot{x}(t) + \Phi_{t}(x(t))\bigr) + (\alpha - c)(x(t) - z), (1 - c) \bigl( \dot{x}(t) + \Phi_{t}(x(t))\bigr)\Bigr\rangle \\
        &= - \frac{c - 1}{\alpha - c} t \bigl\| \dot{x}(t) + \Phi_{t}(x(t))\bigr\|^{2} + (1 - c) \bigl\langle x(t) - z, \dot{x}(t)\bigr\rangle - (c - 1) \langle x(t) - z, \Phi_{t}(x(t))\rangle, 
    \end{align*} 
    so the statement follows after differentiating the other summand of $\cD_{z}(t)$ and cancelling the term corresponding to $\bigl\langle x(t) - z, \dot{x}(t)\bigr\rangle$.
\end{proof}
We now establish the existence of two important limits. 
\begin{proposition}\label{prop:limit-Ex*-cont}
    Let $x : [t_{0}, +\infty) \to \cH$ be a solution solution trajectory to \ref{eq:system} and let $x^{*}$ be a solution to \eqref{eq:VI-problem-cont}.  Suppose that $F$ satisfies Assumption \ref{ass:Attouch-Czarnecki}. Then, the following hold: 
    \begin{enumerate}[\rm (i)]
        \item $\lim_{t\to +\infty} \cD_{x^{*}}(t)$ exists;
        \item $\lim_{t\to +\infty} \| x(t) - x^{*}\|$ exists. 
    \end{enumerate}
\end{proposition}
\begin{proof}
    (i) Set $p^{*}=-G(x^{*})$. According to Lemma \ref{lem:Ez-descent} and Lemma \ref{lem:assumptions}, we have, for every $t\geq t_{0}$, 
    \begin{align*}
        \dot{\cD}_{x^{*}}(t) &= - \frac{c - 1}{\alpha - c} t \bigl\| \dot{x}(t) + \Phi_{t}(x(t))\bigr\|^{2} - (c - 1) \Bigl[ \langle x(t) - x^{*}, F(x(t))\rangle + \varepsilon(t) \langle x(t) - x^{*}, G(x(t))\rangle\Bigr] \\
        &\leq - \frac{c - 1}{\alpha - c} t \bigl\| \dot{x}(t) + \Phi_{t}(x(t))\bigr\|^{2} + (c - 1) \varphi_{x^{*}, p^{*}}(\varepsilon(t)). 
    \end{align*}
    Therefore, since the term corresponding to $\varphi_{x^{*}, p^{*}}$ is integrable and $\cD_{x^{*}}$ is nonnegative, we immediately obtain the existence of $\lim_{t\to +\infty} \cD_{x^{*}}(t)$ and 
    \begin{equation}\label{eq:limit-Ex*-cont-1}
        \int_{t_{0}}^{+\infty} t \bigl\| \dot{x}(t) + \Phi_{t}(x(t))\bigr\|^{2} dt < +\infty. 
    \end{equation}

    (ii) Set, for every $t\geq t_{0}$, 
    \[
        q(t) := \frac{1}{2} \| x(t) - x^{*}\|^{2} + \int_{t_{0}}^{t} \langle x(s) - x^{*}, \Phi_{s}(x(s))\rangle ds.
    \]
    Expanding the squared norm in $\cD_{x^{*}}(t)$ gives 
    \begin{align}
            & \ \cD_{x^{*}}(t) = \frac{t^{2}}{2(\alpha - c)} \bigl\| \dot{x}(t) + \Phi_{t}(x(t))\bigr\|^{2} + t \bigl\langle x(t) - x^{*}, \dot{x}(t) + \Phi_{t}(x(t))\bigr\rangle + \frac{\alpha - 1}{2} \| x(t) - x^{*}\|^{2} \nonumber \\
            \iff & \ t\bigl\langle x(t) - x^{*}, \dot{x}(t) + \Phi_{t}(x(t))\bigr\rangle + \frac{\alpha - 1}{2} \| x(t) - x^{*}\|^{2} = \cD_{x^{*}}(t) - \frac{t^{2}}{2(\alpha - c)} \bigl\| \dot{x}(t) + \Phi_{t}(x(t))\bigr\|^{2}.
    \end{align}
    It follows that  
    \begin{align}
        &\rph{=} t \dot{q}(t) + (\alpha - 1) q(t) \nonumber\\
        &= t \bigl\langle x(t) - x^{*}, \dot{x}(t) + \Phi_{t}(x(t))\bigr\rangle + \frac{\alpha - 1}{2} \| x(t) - x^{*}\|^{2} + (\alpha - 1)\int_{t_{0}}^{t} \langle x(s) - x^{*}, \Phi_{s}(x(s))\rangle ds \nonumber \\
        &= \cD_{x^{*}}(t) - \frac{t^{2}}{2(\alpha - c)} \bigl\| \dot{x}(t) + \Phi_{t}(x(t))\Bigr\|^{2} + (\alpha - 1) \int_{t_{0}}^{t} \langle x(s) - x^{*}, \Phi_{s}(x(s))\rangle ds. \label{eq:limit-Ex*-cont-2}
    \end{align}
    Notice that, according to Lemma \ref{lem:Ez-descent}, we get, for every $t\geq t_{0}$,, 
    \begin{align*}
        (c - 1) \int_{t_{0}}^{t} \langle x(s) - x^{*}, \Phi_{s}(x(s))\rangle ds &= - \int_{t_{0}}^{t} \dot{\cD}_{x^{*}}(s) ds - \frac{c - 1}{\alpha - c} \int_{t_{0}}^{t} s \bigl\| \dot{x}(s) + \Phi_{s}(x(s))\bigr\|^{2} ds \\
        &= \cD_{x^{*}}(t_{0}) - \cD_{x^{*}}(t) - \frac{c - 1}{\alpha - c} \int_{t_{0}}^{t} s \bigl\| \dot{x}(s) + \Phi_{s}(x(s))\bigr\|^{2} ds.
    \end{align*}
    According to part (i) of this proposition and \eqref{eq:limit-Ex*-cont-1}, the right-hand side of the previous expression has a limit as $t\to +\infty$, which yields the existence of $\lim_{t\to +\infty} \int_{t_{0}}^{t} \langle x(s) - x^{*}, \Phi_{s}(x(s))\rangle ds$. Plugging this back into \eqref{eq:limit-Ex*-cont-2} and using \eqref{eq:limit-Ex*-cont-1} once again allows us to apply Lemma \ref{lem:lim-q-cont}, with 
    \[
        \ell(t) := \cD_{x^{*}}(t) + (\alpha - 1) \int_{t_{0}}^{t} \langle x(s) - x^{*}, \Phi_{s}(x(s))\rangle ds \quad \text{and} \quad r(t) := -\frac{t^{2}}{2(\alpha - c)} \bigl\| \dot{x}(t) + \Phi_{t}(x(t))\bigr\|^{2}, 
    \]
    and obtain the existence of $\lim_{t\to +\infty} q(t)$. Again using the existence of $\lim_{t\to +\infty} \int_{t_{0}}^{t} \langle x(s) - x^{*}, \Phi_{s}(x(s))\rangle ds$, we deduce that $\lim_{t\to +\infty} \|x(t) - x^{*}\|$ exists. 
\end{proof}

Now, we want to produce a convergence rate for $\| \Phi_{t}(x(t))\|$. To that end, we will make use of the energy $t\mapsto \cE(t)$ defined in \eqref{eq:def-cD-cE-cont}. 
\begin{proposition}\label{prop:rate-Phi-t}
    Let $x : [t_{0}, +\infty) \to \cH$ be a solution trajectory to \ref{eq:system} and let $x^{*}$ be a solution to \eqref{eq:VI-problem-cont}. Suppose that $F$ satisfies Assumption \ref{ass:Attouch-Czarnecki} and that $G$ is bounded along $t\mapsto x(t)$. Then,  as $t\to +\infty$,
    \[
        \| \Phi_{t}(x(t))\| = 
        \begin{dcases}
            \mathcal{O}\left(\frac{1}{t^{\delta}}\right) & \text{if } 0 < \delta < 1, \\
            \mathcal{O}\left(\frac{\sqrt{\ln t}}{t}\right) & \text{if } \delta = 1, 
        \end{dcases}
        \qquad \text{and} \qquad 
        \| F(x(t))\| = 
        \begin{dcases}
            \mathcal{O}\left(\frac{1}{t^{\delta}}\right) & \text{if } 0 < \delta < 1, \\
            \mathcal{O}\left(\frac{\sqrt{\ln t}}{t}\right) & \text{if } \delta = 1.
        \end{dcases}
    \]
\end{proposition}
\begin{proof}
 Set $p^{*}:=-G(x^{*}) \in N_{\zer F}(x^*)$. We first use $\cE(t)$ to bound $t^{2}\| \Phi_{t}(x(t))\|^{2}$ from above. We then show that $\cE(t) = \mathcal{O}(t^{2 - 2\delta})$ for $0 < \delta < 1$ and $\cE(t) = \mathcal{O}(\ln t)$ for $\delta = 1$ as $t\to +\infty$. We take $\lambda := \alpha - 1 - \varsigma/2$. Since $1 < c < \alpha - 1$, we have $0 < \beta < 2$ and
    \[
        0 < \varsigma = \frac{4(\alpha - c - 1)(c - 1)}{\alpha - 2} \leq \alpha - 2,
    \]
    so that $0 < \lambda < \alpha - 1$. For our first claim, notice that Lemma \ref{lem:assumptions} gives us 
    \[
        2 \lambda (2 - \beta) t \langle x(t) - x^{*}, \Phi_{t}(x(t))\rangle \geq - 2 \lambda (2 - \beta) t \varphi_{x^{*}, p^{*}}(\varepsilon(t)) \to 0
    \]
    as $t\to +\infty$, which means that there exists a constant $C_{0} \geq 0$ such that 
    \[
        2 \lambda (2 - \beta) t \langle x(t) - x^{*}, \Phi_{t}(x(t))\rangle \geq - C_{0}
    \] 
    for every $t\geq t_{0}$, which gives 
    \begin{equation}\label{eq:rate-Phi-t-3}
        \frac{\beta(2 - \beta)}{2} t^{2} \| \Phi_{t}(x(t))\|^{2} \leq \cE(t) + C_{0}. 
    \end{equation}
    Now, we want to obtain a descent property for $\cE$, so we differentiate it term by term.  For every $t \geq t_0$, we have
    \begin{align*}
        \dot{V}(t) &= 2(\lambda + 1)\dot{x}(t) + \beta \Phi_{t}(x(t)) + t \left(2\ddot{x}(t) + \beta \frac{d}{dt} \Phi_{t}(x(t))\right) \\
        &= 2(\lambda + 1 - \alpha) \dot{x}(t) + (\beta - 2c) \Phi_{t}(x(t)) - (2 - \beta)t \frac{d}{dt} \Phi_{t}(x(t)),
    \end{align*}
    and hence
    \begin{align*}
        \frac{d}{dt} \frac{1}{2}\| V(t)\|^{2}
        &= 4\lambda (\lambda + 1 - \alpha) \bigl\langle x(t) - x^{*}, \dot{x}(t)\bigr\rangle + 2\lambda(\beta - 2c) \langle x(t) - x^{*}, \Phi_{t}(x(t))\rangle \\
        &\rph{=}{} - 2\lambda(2 - \beta)t \left\langle x(t) - x^{*}, \frac{d}{dt} \Phi_{t}(x(t))\right\rangle + 4(\lambda + 1 - \alpha) t \bigl\| \dot{x}(t)\bigr\|^{2} \\
        &\rph{=}{} + \bigl[2\beta(\lambda + 2 - \alpha) - 4c\bigr] t \bigl\langle \dot{x}(t), \Phi_{t}(x(t))\bigr\rangle + \beta(\beta - 2c)t \| \Phi_{t}(x(t))\|^{2} \\
        &\rph{=}{} - 2(2 - \beta)t^{2} \left\langle \dot{x}(t), \frac{d}{dt} \Phi_{t}(x(t))\right\rangle - \beta(2 - \beta)t^{2} \left\langle \Phi_{t}(x(t)), \frac{d}{dt} \Phi_{t}(x(t))\right\rangle.
    \end{align*}
    Moreover,  for every $t \geq t_0$,
    \begin{align*}
        \frac{d}{dt} 2\lambda(\alpha - 1 - \lambda) \| x(t) - x^{*}\|^{2} &= 4 \lambda (\alpha - 1 - \lambda) \bigl\langle x(t) - x^{*}, \dot{x}(t)\bigr\rangle, \\
        \frac{d}{dt} \Bigl(2\lambda(2 - \beta)t \langle x(t) - x^{*}, \Phi_{t}(x(t))\rangle\Bigr)
        &= 2\lambda(2 - \beta) \langle x(t) - x^{*}, \Phi_{t}(x(t))\rangle \\
        &\rph{=}{} + 2\lambda(2 - \beta)t \bigl\langle \dot{x}(t), \Phi_{t}(x(t))\bigr\rangle \\
        &\rph{=}{} + 2\lambda(2 - \beta)t \left\langle x(t) - x^{*}, \frac{d}{dt} \Phi_{t}(x(t))\right\rangle, \\
        \frac{d}{dt} \left(\frac{\beta(2 - \beta)}{2} t^{2} \| \Phi_{t}(x(t))\|^{2}\right)
        &= \beta(2 - \beta)t \| \Phi_{t}(x(t))\|^{2} \\
        &\rph{=}{} + \beta(2 - \beta)t^{2} \left\langle \Phi_{t}(x(t)), \frac{d}{dt} \Phi_{t}(x(t))\right\rangle.
    \end{align*}
    Notice that,  for every $t \geq t_0$,
    \[
        \left\langle \dot{x}(t), \frac{d}{dt} \Phi_{t}(x(t))\right\rangle = \left\langle \dot{x}(t), \frac{d}{dt} F(x(t)) + \varepsilon(t) \frac{d}{dt} G(x(t))\right\rangle + \dot{\varepsilon}(t) \bigl\langle \dot{x}(t), G(x(t))\bigr\rangle \geq \dot{\varepsilon}(t) \bigl\langle \dot{x}(t), G(x(t))\bigr\rangle, 
    \]
    by monotonicity of $F$ and $G$. We combine this inequality with our previous statements, part (iv) of Lemma \ref{lem:assumptions} and $\beta(\alpha - 2) = 2(\alpha - c - 1)$ to obtain,  for every $t \geq t_0$, 
    \begin{equation}\label{eq:rate-Phi-t-1}
        \begin{split}
            \dot{\cE}(t) &\leq 4(\lambda + 1 - \alpha) t \bigl\| \dot{x}(t)\bigr\|^{2} + 4(\lambda + 1 - \alpha) t \bigl\langle \dot{x}(t), \Phi_{t}(x(t))\bigr\rangle - \varsigma t \| \Phi_{t}(x(t))\|^{2} \\
            &\rph{\leq}{} + 4\lambda(c - 1) \varphi_{x^{*}, p^{*}}(\varepsilon(t)) - 2(2 - \beta)t^{2} \dot{\varepsilon}(t) \bigl\langle \dot{x}(t), G(x(t))\bigr\rangle.
        \end{split}
    \end{equation}
    Since $\lambda + 1 - \alpha = -\varsigma/2$, the first three terms on the right-hand side of \eqref{eq:rate-Phi-t-1} sum to
    \[
        -\varsigma t \bigl\| \dot{x}(t)\bigr\|^{2} - \varsigma t \bigl\| \dot{x}(t) + \Phi_{t}(x(t))\bigr\|^{2}.
    \]
    By Young's inequality, we have
    \[
        -2(2 - \beta)t^{2} \dot{\varepsilon}(t) \bigl\langle \dot{x}(t), G(x(t))\bigr\rangle
        \leq \varsigma t \bigl\| \dot{x}(t)\bigr\|^{2} + \frac{(2 - \beta)^{2}}{\varsigma} t^{3} \bigl(\dot{\varepsilon}(t)\bigr)^{2} \| G(x(t))\|^{2}.
    \]
    Thus, using the boundedness of $t\mapsto G(x(t))$, we obtain, for some constant $C_{3} \geq 0$,  for every $t \geq t_0$,
    \begin{equation}\label{eq:rate-Phi-t-2}
        \dot{\cE}(t) \leq 4\lambda(c - 1) \varphi_{x^{*}, p^{*}}(\varepsilon(t)) + C_{3} t^{1 - 2\delta}.
    \end{equation}
    Integrating the previous inequality from $t_{0}$ to $t\geq t_{0}$ gives
    \[
        \cE(t) \leq \cE(t_{0}) + 4\lambda(c - 1)\int_{t_{0}}^{+\infty} \varphi_{x^{*}, p^{*}}(\varepsilon(s))\,ds + C_{3}\int_{t_{0}}^{t}s^{1-2\delta}\,ds.
    \]
    The last integral equals $(t^{2-2\delta}-t_{0}^{2-2\delta})/(2-2\delta)$ if $0<\delta<1$ and $\ln(t/t_{0})$ if $\delta=1$. Combining this with \eqref{eq:rate-Phi-t-3} gives 
    \[
        \frac{\beta(2 - \beta)}{2} t^{2} \| \Phi_{t}(x(t))\|^{2} \leq \cE(t) + C_{0} = 
        \begin{dcases}
            \mathcal{O}(t^{2 - 2\delta}) & \text{if } 0 < \delta < 1, \\
            \mathcal{O}(\ln t) & \text{if } \delta = 1
        \end{dcases}
    \]
    as $t\to +\infty$, so the stated rates for $\| \Phi_{t}(x(t)) \|$ follow. Since $G$ is bounded along $t\mapsto x(t)$, this also means that 
    \[
        \| F(x(t))\| \leq \bigl\| F(x(t)) + \varepsilon(t) G(x(t))\bigr\| + \varepsilon(t) \| G(x(t))\| = 
        \begin{dcases}
            \mathcal{O}\left(\frac{1}{t^{\delta}}\right) & \text{if } 0 < \delta < 1, \\
            \mathcal{O}\left(\frac{\sqrt{\ln t}}{t}\right) & \text{if } \delta = 1
        \end{dcases}
    \]
    as $t\to +\infty$. 
\end{proof}
We next prove weak convergence of the ergodic trajectories generated by \ref{eq:system} towards solutions to \eqref{eq:VI-problem-cont}.
\begin{proposition}\label{prop:ergodic-trajectory-convergence}
    Let $x : [t_{0}, +\infty) \to \cH$ be a solution trajectory to \ref{eq:system}.  Suppose that $F$ satisfies Assumption \ref{ass:Attouch-Czarnecki}, and that $G$ is bounded along $t\mapsto x(t)$.  For every $t > t_0$, set 
\begin{align}\label{eq:ergodic_traj}
        \bar{x}(t) := \frac{1}{\chi(t)} \int_{t_{0}}^{t} \varepsilon(s) x(s) ds, \quad \text{where} \quad \chi(t) := \int_{t_{0}}^{t} \varepsilon(s) ds. 
\end{align}
    Then, $\bar{x}(t)$ converges weakly to a solution to \eqref{eq:VI-problem-cont} as $t\to +\infty$. 
\end{proposition}
\begin{proof}
    By Proposition \ref{prop:limit-Ex*-cont}, $\lim_{t\to +\infty} \| x(t) - x^{*}\|$ exists for any solution $x^{*}$ to \eqref{eq:VI-problem-cont}, which verifies the first condition of the ergodic version of Opial's Lemma. Now, let $x^{\diamond}$ be a weak sequential cluster point of $t\mapsto \bar{x}(t)$. Choose $t_{k}\to +\infty$ such that $\bar{x}(t_{k})\rightharpoonup x^{\diamond}$. First, we show that $F(x^{\diamond})=0$. For any $y \in \cH$, by monotonicity of $F$ we have, for every $t \geq t_0$,
    \[
        \langle x(t) - y, F(y)\rangle \leq \langle x(t) - y, F(x(t))\rangle.
    \]
    Linearity of integration further yields 
    \[
        \langle \bar{x}(t) - y, F(y)\rangle \leq \frac{1}{\chi(t)} \int_{t_{0}}^{t} \varepsilon(s) \langle x(s) - y, F(x(s))\rangle ds.
    \]
    We already showed that $F(x(t)) \to 0$ as $t \to +\infty$. The boundedness of $t\mapsto x(t)$ implies that $\langle x(t) - y, F(x(t))\rangle \to 0$ as $t\to +\infty$. Thus, applying Lemma \ref{lem:Cesaro-cont} gives 
    \[
        \limsup_{t \to +\infty} \langle \bar{x}(t) - y, F(y)\rangle \leq \lim_{t\to +\infty} \frac{1}{\chi(t)} \int_{t_{0}}^{t} \varepsilon(s) \langle x(s) - y, F(x(s))\rangle ds = 0. 
    \]
    This immediately gives $\langle x^{\diamond} - y, F(y)\rangle \leq 0$. Since $y\in \cH$ was arbitrary and $F$ is maximally monotone, this gives $F(x^{\diamond}) = 0$. Now, we check that $x^{\diamond}$ is a Minty solution to problem \eqref{eq:VI-problem-cont}. Let $z\in \zer F$. From Lemma \ref{lem:Ez-descent}, dropping the nonpositive inner product term corresponding to $F$ and integrating from $t_{0}$ to $t\geq t_{0}$ gives 
    \begin{equation}\label{eq:ergodic-trajectory-convergence-1}
        \cD_{z}(t) - \cD_{z}(t_{0}) \leq - (c - 1) \int_{t_{0}}^{t} \varepsilon(s) \langle x(s) - z, G(x(s))\rangle ds.
    \end{equation}
    Again, monotonicity of $G$ gives
    \[
        \langle x(s) - z, G(z)\rangle \leq \langle x(s) - z, G(x(s))\rangle,
    \]
    so after multiplication by $\varepsilon(s)$, integration from $t_{0}$ to $t$, division by $\chi(t)$, and after using \eqref{eq:ergodic-trajectory-convergence-1} and dropping the nonpositive term $ -\cD_{z}(t)$ we arrive at
    \begin{equation}\label{eq:ergodic-trajectory-convergence-3}
        \langle \bar{x}(t) - z, G(z)\rangle \leq \frac{1}{\chi(t)} \int_{t_{0}}^{t} \varepsilon(s)\langle x(s) - z, G(x(s))\rangle ds \leq \frac{\cD_{z}(t_{0})}{(c - 1)\chi(t)}.
    \end{equation}
    Passing to the limit along $(t_{k})_{k\geq 1}$ yields
    \begin{equation}\label{eq:ergodic-trajectory-convergence-2}
        \langle x^{\diamond} - z, G(z)\rangle = \lim_{k\to +\infty} \langle \bar{x}(t_{k}) - z, G(z)\rangle \leq \lim_{k\to +\infty} \frac{\cD_{z}(t_{0})}{(c - 1) \chi(t_{k})} = 0.
    \end{equation}
    Notice that \eqref{eq:ergodic-trajectory-convergence-2} holds for arbitrary $z\in \zer F$. In other words, $x^{\diamond}$ is a Minty solution to problem \eqref{eq:VI-problem-cont}. By the standing assumption, $\zer F$ is nonempty, closed and convex, and $G$ is maximally monotone with full domain. Therefore, any Minty solution to \eqref{eq:VI-problem-cont} is also a solution to \eqref{eq:VI-problem-cont} (see, for example, \cite[A.6]{LamparielloSagratellaSasso2025}). Thus, both conditions of the ergodic version of Opial's Lemma have been verified, which finishes the proof. 
\end{proof}

When $\zer F$ is bounded, we can additionally produce a rate for the Minty gap associated to the outer level of \eqref{eq:VI-problem-cont}, as shown by the following proposition. 

\begin{proposition}\label{prop:Minty-cont}
    Define the \emph{Minty gap} function associated to the outer level of \eqref{eq:VI-problem-cont} by 
    \[
        \Gamma^{G, \zer F}(x) := \sup_{z\in \zer F} \langle x - z, G(z)\rangle. 
    \]
    Let $x : [t_{0}, +\infty) \to \cH$ be a solution trajectory to \ref{eq:system}.  Suppose that $F$ satisfies Assumption \ref{ass:Attouch-Czarnecki} and that $\zer F$ is bounded. Then,  as $t\to +\infty$,
    \[
        \bigl| \Gamma^{G, \zer F}(\bar{x}(t))\bigr| = 
        \begin{dcases}
            \mathcal{O}\left(\frac{1}{t^{1 - \delta}}\right) & \text{if } 0 < \delta < 1, \\
            \mathcal{O}\left(\frac{1}{\ln t}\right) & \text{if } \delta = 1.,
        \end{dcases}
    \]
where $\bar{x} : [t_{0}, +\infty) \to \cH$ is the ergodic trajectory defined in \eqref{eq:ergodic_traj}.
\end{proposition}
\begin{proof}
    The boundedness of $\zer F$ ensures that $\sup_{z\in \zer F} \cD_{z}(t_{0}) < +\infty$. Combining this with \eqref{eq:ergodic-trajectory-convergence-3} gives, for every $t \geq t_0$,
    \[
        \Gamma^{G, \zer F}(\bar{x}(t)) \leq \frac{\sup_{z\in \zer F} \cD_{z}(t_{0})}{(c - 1) \chi(t)} = \frac{C_{4}}{\chi(t)}
    \]
    for an appropriately defined constant $C_{4} \geq 0$. For the lower bound, fix a solution $x^{*}$ to \eqref{eq:VI-problem-cont} and set $p^{*} = -G(x^{*}) \in N_{\zer F}(x^*)$.  Arguing as in the proof of part (iv) of Lemma \ref{lem:assumptions}, and using the monotonicity of $G$, we respectively get, for every $t \geq t_0$, 
    \begin{align*}
        - \langle x(t) - x^{*}, F(x(t))\rangle - 2\varepsilon(t) \langle x(t) - x^{*}, G(x^{*})\rangle &\leq \varphi_{x^{*}, p^{*}} (2\varepsilon(t)) = \varphi_{x^{*}, 2p^{*}}(\varepsilon(t)), \\
        \varepsilon(t) \langle x(t) - x^{*}, G(x^{*})\rangle &\leq \varepsilon(t)\langle x(t) - x^{*}, G(x(t))\rangle.
    \end{align*}
    Adding both inequalities together and rearranging yields
    \[
        -\varepsilon(t)\langle x(t)-x^{*},G(x^{*})\rangle \leq \langle x(t)-x^{*},\Phi_t(x(t))\rangle +\varphi_{x^{*},2p^{*}}(\varepsilon(t)), 
    \]
    and integrating from $t_{0}$ to $t$ yields 
    \[
        - \int_{t_{0}}^{t} \varepsilon(s) \langle x(s) - x^{*}, G(x^{*})\rangle ds \leq \int_{t_{0}}^{t} \langle x(s) - x^{*}, \Phi_{s}(x(s))\rangle ds + \int_{t_{0}}^{t} \varphi_{x^{*}, 2p^{*}}(\varepsilon(s)) ds \leq C_{5}
    \]
    for some constant $C_{5}$ independent of $t$ and $z\in \zer F$, since $t \mapsto \int_{t_{0}}^{t} \langle x(s) - x^{*}, \Phi_{s}(x(s))\rangle ds$  was shown to converge in the proof of Proposition \ref{prop:limit-Ex*-cont}, and $t \mapsto \int_{t_{0}}^{t} \varphi_{x^{*}, 2p^{*}}(\varepsilon(s)) ds$ converges according to Assumption \ref{ass:Attouch-Czarnecki}. Dividing by $\chi(t)$ yields 
    \[
        \Gamma^{G, \zer F}(\bar{x}(t)) \geq -\frac{C_{5}}{\chi(t)}. 
    \]
    Combining the upper and lower bounds yields our stated rates, after observing that 
    \[
        \chi(t) \asymp
        \begin{dcases}
            t^{1 - \delta} & \text{if } 0 < \delta < 1, \\
            \ln t & \text{if } \delta = 1
        \end{dcases}
    \]
    as $t\to +\infty$. 
\end{proof}

All in all, our previous results can be collected in the following theorem. 
\begin{theorem}\label{thm:rates-cont}
    Let $x : [t_{0}, +\infty) \to \cH$ be a solution trajectory to \ref{eq:system}. Suppose that $F$ satisfies Assumption \ref{ass:Attouch-Czarnecki}, and that $G$ is bounded along $t\mapsto x(t)$. Then,  as $t\to +\infty$,
    \[
        \| F(x(t))\| = 
        \begin{dcases}
            \mathcal{O}\left(\frac{1}{t^{\delta}}\right) & \text{if } 0 < \delta < 1, \\
            \mathcal{O}\left(\frac{\sqrt{\ln t}}{t}\right) & \text{if } \delta = 1.
        \end{dcases}
    \]
Moreover, the ergodic trajectory $t\mapsto \bar{x}(t)$ (defined in \eqref{eq:ergodic_traj}) converges weakly to a solution to \eqref{eq:VI-problem-cont}. Furthermore, if $\zer F$ is bounded, then we have the following convergence rates for the outer Minty gap along the ergodic trajectory: 
    \[
        \bigl| \Gamma^{G, \zer F}(\bar{x}(t))\bigr| = 
        \begin{dcases}
            \mathcal{O}\left(\frac{1}{t^{1 - \delta}}\right) & \text{if } 0 < \delta < 1, \\
            \mathcal{O}\left(\frac{1}{\ln t}\right) & \text{if } \delta = 1
        \end{dcases}
    \]
    as $t\to +\infty$. 
\end{theorem}
\begin{proof}
    The rate for $\| F(x(t))\|$ is obtained in Proposition \ref{prop:rate-Phi-t}, the weak convergence of $t\mapsto \bar{x}(t)$ is obtained in Proposition \ref{prop:ergodic-trajectory-convergence}, and the rate for the Minty gap is obtained in Proposition \ref{prop:Minty-cont}.
\end{proof}

\section{A fast reflected forward-backward algorithm for the hierarchical VI problem with set-valued terms at both levels}\label{sec:discrete}

To \eqref{eq:VI-problem-cont}, we add nonsmooth components in the inner and outer levels: let $\hat{F}, \hat{G} : \cH \to 2^{\cH}$ be maximally monotone operators. We now consider the problem
\begin{equation}\label{eq:VI-problem-disc}
    \operatorname{VI}(G + \hat{G}, \zer (F + \hat{F})) \text{: find }x^{*} \in \zer (F + \hat{F}) \text{ such that } 0 \in G(x^{*}) + \hat{G}(x^{*}) + N_{\zer (F + \hat{F})}(x^{*}).
\end{equation}
Equivalently, \eqref{eq:VI-problem-disc} may be rewritten as 
\begin{align*}
    \operatorname{VI}(G + \hat{G}, \zer (F + \hat{F})):  & \ \text{ find }x^{*} \in \zer (F + \hat{F}) \text{ and } g^{*} \in (G + \hat{G})(x^{*}) \text{ such that} \\
    & \ \langle z - x^{*}, g^{*}\rangle \geq 0 \ \forall z \in \zer (F + \hat{F}).
\end{align*}
To approach a solution to \eqref{eq:VI-problem-disc}, we analyze the asymptotic properties of Algorithm \ref{alg:VI-fast-rfb-intro}, which we recall below for the reader's convenience: we initialize $x_{0}, y_{0}, w_{0} \in \cH$ and $x_{1} = J_{\gamma \Psi_{1}}(y_{0} - \gamma \Phi_{1}(w_{0}))$, and,  for $k\geq 1$, we define
\begin{equation*}\label{alg:VI-fast-rfb} 
    \left\{
        \begin{aligned}
            y_{k} &:= x_{k} + \left( 1 - \frac{\alpha}{k + \alpha}\right)(x_{k} - x_{k - 1}) + \left(1 - \frac{c}{k + \alpha}\right)(y_{k - 1} - x_{k}), \\
            w_{k} &:= x_{k} + (y_{k} - y_{k - 1}), \\
            x_{k + 1} &:= J_{\gamma \Psi_{k + 1}}\bigl( y_{k} - \gamma \Phi_{k + 1}(w_{k})\bigr),
        \end{aligned}
    \right. \tag{\textup{\textsf{VI-F-RFB}}}
\end{equation*}
where the parameters are chosen such that 
\[
    \alpha > 2, \quad 1 < c < \alpha - 1, \quad 0 < \gamma L_F < \frac{1}{2}, \quad \varepsilon_{k} := \frac{a}{(k + b)^{\delta}}, \text{ with } a > 0, \ b\in \N, \ b\geq 1, \ 0 < \delta \leq 1.
\]
Throughout this section, we make the following standing assumption.
\begin{ass}
    The solution set of \eqref{eq:VI-problem-disc} is nonempty. The operators $F, G : \cH \to \cH$ are monotone and $L_{F}$- and $L_{G}$-Lipschitz continuous, respectively. The operators $\hat{F}, \hat{G} : \cH \to 2^{\cH}$ are maximally monotone. The operator $\hat{F} + \varepsilon_{k} \hat{G}$ is maximally monotone for every $k\geq 1$. 
\end{ass}
We immediately derive some important equalities, which we collect in the following lemma. 
\begin{lemma}\label{lem:algorithm-facts}
    Let $(x_{k})_{k\geq 0}, (y_{k})_{k\geq 0}, (w_{k})_{k\geq 0}$ be the sequences given by \ref{alg:VI-fast-rfb}.  With 
 \begin{align}
        \xi_{k} &:= \frac{1}{\gamma} (y_{k - 1} - x_{k}) - \Phi_{k}(w_{k - 1}) \in \Psi_{k}(x_{k}) \label{eq:alg-facts-1}
    \end{align}
and
  \begin{equation}
        v_{k} := \Phi_{k}(w_{k - 1}) + \xi_{k} = \frac{1}{\gamma} (y_{k - 1} - x_{k}), \label{eq:alg-facts-5}
    \end{equation}
the following identities hold for every $k\geq 1$: 
    \begin{align}
        w_{k} &= x_{k} + \frac{k}{k + \alpha}(x_{k} - x_{k - 1}) - \frac{c \gamma }{k + \alpha} v_{k}, \label{eq:alg-facts-2}\\
        x_{k + 1} &= w_{k} - \gamma (v_{k + 1} - v_{k}), \label{eq:alg-facts-3}\\
        (k + \alpha) (x_{k + 1} - x_{k}) - k (x_{k} - x_{k - 1}) &= - c \gamma v_{k + 1} - \gamma (k + \alpha - c) (v_{k + 1} - v_{k}). \label{eq:alg-facts-4}
    \end{align}
    Additionally, choose $\bar{L}$ such that $\gamma L_{F} < \gamma \bar{L} < \frac{1}{2}$. Then, there exists an integer $n_{0} \geq 2$ (independent of $b$) such that $\bar{L}$ is a Lipschitz constant for $\Phi_{k}$, for every $k\geq n_{0}$. Moreover,  for every $k\geq n_{0}$,  it holds 
    \begin{equation}
        \| \Phi_{k}(x_{k}) + \xi_{k} - v_{k}\| = \| \Phi_{k}(x_{k}) - \Phi_{k}(w_{k - 1})\| \leq \gamma \bar{L} \| v_{k} - v_{k - 1}\| \leq \| v_{k} - v_{k - 1}\|. \label{eq:alg-facts-6}
    \end{equation}
\end{lemma}
\begin{proof}
    Let $k\geq 1$. From the third update rule of \eqref{alg:VI-fast-rfb}, we deduce that $\xi_{k} \in \Psi_{k}(x_{k})$ (using the initialization for $k=1$). Moreover, from its definition and \eqref{eq:alg-facts-5} we get $y_{k - 1} - x_{k} = \gamma v_{k}$. Combining this with the first and second update rules of \eqref{alg:VI-fast-rfb} gives 
    \begin{align*}
		w_{k} &= x_{k} + (y_{k} - y_{k - 1}) \\
		&= x_{k} + \left[ x_{k} + \frac{k}{k + \alpha}(x_{k} - x_{k - 1}) + \left(1 - \frac{c}{k + \alpha}\right)(y_{k - 1} - x_{k})\right] - y_{k - 1} \\
		&= x_{k} + \frac{k}{k + \alpha}(x_{k} - x_{k - 1}) - \frac{c}{k + \alpha} (y_{k - 1} - x_{k}) \\
		&= x_{k} + \frac{k}{k + \alpha}(x_{k} - x_{k - 1}) - \frac{c\gamma}{k + \alpha}v_{k}, 
	\end{align*}
    Again using that $y_{k - 1} - x_{k} = \gamma v_{k}$, and from the second update rule of \eqref{alg:VI-fast-rfb}, we get 
    \[
        x_{k + 1} = y_{k} - \gamma v_{k + 1} = w_{k} - x_{k} + y_{k - 1} - \gamma v_{k + 1} = w_{k} - \gamma (v_{k + 1} - v_{k}).
    \]
    By summing \eqref{eq:alg-facts-2} and \eqref{eq:alg-facts-3} and rearranging terms we get 
    \[
        (k + \alpha) (x_{k + 1} - x_{k}) - k(x_{k} - x_{k - 1}) = -c\gamma v_{k + 1} - \gamma (k + \alpha - c)(v_{k + 1} - v_{k}). 
    \]
A Lipschitz constant for $\Phi_{k}$ is given by $L_{k} := L_{F} + \varepsilon_{k} L_{G}$. Since 
    \[
        L_{F} \leq L_{k} = L_{F} + \frac{a}{(k + b)^{\delta}} L_{G} \leq L_{F} + \frac{a}{k^{\delta}} L_{G} \to L_{F}
    \]
    as $k\to +\infty$, there exists $n_{0}$ (independent of $b$) such that $L_{k} \leq \bar{L}$ for every $k\geq n_{0}$. Thus, from the definition of $v_{k}$ and \eqref{eq:alg-facts-3} we get \eqref{eq:alg-facts-6}. 
\end{proof}

\subsection{A geometric assumption on \texorpdfstring{$F + \hat{F}$}{}}
Just as we did in the continuous-time analysis, we will be working under an Attouch--Czarnecki-type assumption on the inner-level operator. 
\begin{ass}\label{ass:Attouch-Czarnecki-disc}
    We say the operator $F + \hat{F}$ satisfies a (discrete) Fitzpatrick-gap summability condition if for every solution $x^{*}$ to \eqref{eq:VI-problem-disc} and every $p \in N_{\zer (F + \hat{F})}(x^{*})$,  we have
    \[
        \sum_{k = 0}^{+\infty} \Bigl[ \mathcal{F}_{F + \hat{F}}(x^{*}, \varepsilon_{k} p) - \sigma_{\zer(F + \hat{F})}(\varepsilon_{k} p ) \Bigr] < +\infty.
    \]
\end{ass}
\noindent We collect some important results in the following lemma, which serves as the counterpart of Lemma \ref{lem:assumptions} for the VI with set-valued terms at both levels,  and admits a similar proof (save for part (vi)),  so we defer it to Subsection \ref{subsec:proof-lem:assumptions-disc} in Appendix \ref{sec:missing-proofs}.
\begin{lemma}\label{lem:assumptions-disc}
    Let $x^{*}$ be a solution to \eqref{eq:VI-problem-disc} and let $p \in N_{\zer (F + \hat{F})}(x^{*})$, and define $\varphi_{x^{*}, p} : [0, +\infty) \to \overline{\R}$ by
    \[
        \varphi_{x^{*}, p}(s) := \mathcal{F}_{F + \hat{F}}(x^{*}, s p) - \sigma_{\zer (F + \hat{F})}(s p). 
    \]
    Then, the following hold: 
    \begin{enumerate}[\rm (i)]
        \item $\varphi_{x^{*}, p}(s) \geq 0$ for every $s \geq 0$ and $\varphi_{x^{*}, p}(0) = 0$; 
        \item $\varphi_{x^{*}, p}$ is convex;
        \item $\varphi_{x^{*}, p}$ is nondecreasing on $[0, +\infty)$; 
        \item If $p^{*} \in - (G(x^{*}) + \hat{G}(x^{*}))\cap N_{\zer(F + \hat{F})}(x^{*})$, then for every $x \in \cH$ and every $s \geq 0$ and every $f \in F(x) + \hat{F}(x)$, $g\in G(x) + \hat{G}(x)$ we have 
        \[
            - \langle x - x^{*}, f\rangle - s \langle x - x^{*}, g\rangle \leq \varphi_{x^{*}, p^{*}} (s) \text{;}
        \]
        \item If $F + \hat{F}$ satisfies Assumption \ref{ass:Attouch-Czarnecki-disc}, then $\varphi_{x^{*}, p}(\varepsilon_{k}) = o\left(\frac{1}{k}\right)$ as $k\to +\infty$. 
        \item Let $0 < \rho < 1$. Then, for $x\in \dom \hat{F}$, $\xi_{\hat{F}} \in \hat{F}(x)$, $s\geq 0$ and $z = x^{*} + \rho(x - x^{*})$, it holds 
        \begin{equation}\label{eq:ass-disc-1}
            \bigl\langle x - x^{*}, F(z) + \xi_{\hat{F}} - sp\bigr\rangle \geq -\frac{1}{\rho} \varphi_{x^{*}, p}(s). 
        \end{equation}
    \end{enumerate}
\end{lemma}

\subsection{Energy estimates}\label{subsec:energy-estimates}
In this subsection, we will be laying out the suite of energy functionals that will aid in our convergence analysis of Algorithm \ref{alg:VI-fast-rfb-intro} (i.e., \ref{alg:VI-fast-rfb}), as well as the relevant estimates. We start by defining the following constants and quantities. For $0 < \lambda < \alpha - 1$,  $1 < s < 2$ and $k\geq 0$, set
\begin{equation}\label{eq:def-constants}
    \left\{
    \begin{aligned}
        t &:= 2 - s > 0, \quad \omega_{1} := t \lambda + s(\lambda + 1 - \alpha) + s - 2c, \quad \omega_{2} := 2\alpha \lambda + s - 2\alpha c, \\
        \omega_{3} &:= 2(\lambda + 1 - \alpha) < 0, \quad \omega_{4} := 2s(1 - c) < 0, \quad \omega_{5} := (\alpha - 2) t > 0, \\
        \omega_{6} &:= \alpha - c > 0, \quad \omega_{7} := (\alpha - 1)(2\omega_{6} - t) > 0, \\
   \Omega_{k} &:= (2 - s)k + 2(\alpha - c) = t k + 2\omega_{6}\\
        \mu_{k} &:= t(1 - 2\gamma \bar{L})k^{2} + (2\omega_{6} + \alpha t)k + 2\omega_{6}\alpha \\
        &\rph{:=}{} - 2\gamma \bar{L} \Bigl[ \Bigl( 2(t + 2\omega_{6}) - s\omega_{6} \Bigr)k + (t + 2\omega_{6})(\alpha + 1 - c)\Bigr] - (k + 1)^{\frac{3}{2}} \\
        &\rph{:=}{} -\bigl( \omega_{5}(k + 1) + \omega_{7}\bigr)^{\frac{3}{2}} - \gamma^{2} \bar{L}^{2} c \Omega_{k + 1}^{\frac{3}{2}}.
    \end{aligned}
    \right.
\end{equation}
From the sequence $(\xi_{k})_{k\geq 1}$ defined in Lemma \ref{lem:algorithm-facts},  for every $k \geq 1$,  we fix one decomposition of $\xi_k$ as follows
\begin{equation}\label{eq:def-xi}
    \begin{gathered}
        \xi_{k} = \xi_{\hat{F}, k} + \varepsilon_{k} \xi_{\hat{G}, k} \text{ for certain } \xi_{\hat{F}, k} \in \hat{F}(x_{k}), \ \xi_{\hat{G}, k} \in \hat{G}(x_{k}), \\
        f_{k} := F(x_{k}) + \xi_{\hat{F}, k}, \ g_{k} := G(x_{k}) + \xi_{\hat{G}, k}.
    \end{gathered}
\end{equation}
The parameter $\lambda$ will be chosen later, as well as the parameter $t = 2 - s > 0$, which will be made small enough such that certain estimates hold. Now we introduce the energy functions we will be using. Let $(x_{k})_{k\geq 0}, (w_{k})_{k\geq 0}$ be the sequences generated by \ref{alg:VI-fast-rfb}, and let $(v_{k})_{k\geq 1}$ be given by \eqref{eq:alg-facts-5}. For a given solution $x^{*}$ to \eqref{eq:VI-problem-disc}, fix $p^{*}\in -(G + \hat{G})(x^{*}) \cap N_{\zer(F + \hat{F})}(x^{*})$. For $z\in \cH$, $\rho \in (0, 1)$, $\gamma L_{F} < \varrho < \frac{1}{2}$ and $k \geq 1$, set
\begin{equation}\label{eq:def-cD-cL-cA-cE}
    \left\{
    \begin{aligned}
        U_{z, k} &:= k(x_{k} - x_{k - 1}) + \gamma (k + \alpha - c)v_{k} + (\alpha - c)(x_{k} - z),\\
        \cD_{z, k} &:= \frac{1}{2(\alpha - c)} \| U_{z, k}\|^{2} + \frac{c - 1}{2} \|x_{k} - z\|^{2}, \\
        z_{k} &:= x^{*} + \rho (x_{k} - x^{*}), \\
        \cL_{k} &:= \cD_{x^{*}, k} - \frac{(c - 1) \gamma^{2}}{1 - \rho} \langle v_{k}, \Phi_{k}(w_{k}) - \Phi_{k}(z_{k})\rangle + \frac{(c - 1) \varrho\gamma^{2}}{2} \| v_{k}\|^{2}, \\
        V_{k} &:= 2\lambda (x_{k} - x^{*}) + 2k (x_{k} - x_{k - 1}) + s\gamma k v_{k}, \\
        \cA_{k} &:= \frac{1}{2} \| V_{k}\|^{2} + 2\lambda (\alpha - 1 - \lambda) \| x_{k} - x^{*}\|^{2} + 2\lambda \gamma \Omega_{k} \langle x_{k} - x^{*}, v_{k}\rangle + \frac{\gamma^{2}}{2} \Omega_{k}(sk + 2c) \| v_{k}\|^{2}, \\
        \cE_{k} &:= \cA_{k} - 2\gamma \Omega_{k} k \bigl\langle x_{k} - x_{k - 1}, \Phi_{k}(x_{k}) - \Phi_{k}(w_{k - 1})\bigr\rangle + \gamma^{3} \bar{L} \Omega_{k} \Bigl[ k + \alpha - c + c\gamma \bar{L} \sqrt{\Omega_{k}}\Bigr] \| v_{k} - v_{k - 1}\|^{2}.
    \end{aligned}
    \right.
\end{equation}
Here we set $v_{0}:=0$ so that $\cE_1$ is defined. We will now show some descent estimates involving these quantities. 
\begin{lemma}\label{lem:descent-cD}
    Let $(x_{k})_{k\geq 0}$ be the sequence generated by \ref{alg:VI-fast-rfb}, and let $(v_{k})_{k\geq 1}$ be given by \eqref{eq:alg-facts-5}. Then, for every $z\in \cH$ and every $k\geq 1$, we have 
    \begin{align*}
        \cD_{z, k + 1} - \cD_{z, k} &= - \frac{(c - 1) (2k + \alpha + 1)}{2(\alpha - c)} \bigl\| x_{k + 1} - x_{k} + \gamma v_{k + 1}\bigr\|^{2} - \frac{(c - 1) \gamma^{2}}{2} \| v_{k + 1}\|^{2} \\
        &\rph{=}{} - (c - 1)\gamma \langle x_{k + 1} - z, v_{k + 1}\rangle.
    \end{align*}
\end{lemma}
\begin{proof}
 Let $k \geq 1$.  We use the elementary identity $\frac{1}{2}(\| x\|^{2} - \| y\|^{2}) = \langle x, x - y\rangle - \frac{1}{2} \| x - y\|^{2}$. First, it is easy to check that, according to \eqref{eq:alg-facts-4}, we have 
    \[
        U_{z, k + 1} - U_{z, k} = - (c - 1) \bigl(x_{k + 1} - x_{k} + \gamma v_{k + 1} \bigr), 
    \]
    which in turn gives 
    \begin{align*}
        \frac{1}{2(\alpha - c)} \bigl(\| U_{z, k + 1}\|^{2} - \| U_{z, k}\|^{2}\bigr) &= - \frac{(c - 1) (2k + c + 1)}{2(\alpha - c)} \bigl\| x_{k + 1} - x_{k} + \gamma v_{k + 1}\bigr\|^{2} \\
        &\rph{=}{} - (c - 1) \gamma \bigl\langle x_{k + 1} - x_{k}, v_{k + 1}\bigr\rangle - (c - 1) \gamma^{2} \| v_{k + 1}\|^{2} \\
        &\rph{=}{} - (c - 1) \gamma \langle x_{k + 1} - z, v_{k + 1}\rangle - (c - 1) \langle x_{k + 1} - z, x_{k + 1} - x_{k}\rangle.
    \end{align*}
    Combining the previous equality with 
    \[
        \frac{c - 1}{2} \bigl( \| x_{k + 1} - z\|^{2} - \| x_{k} - z\|^{2}\bigr) = (c - 1)\langle x_{k + 1} - z, x_{k + 1} - x_{k}\rangle - \frac{c - 1}{2} \| x_{k + 1} - x_{k}\|^{2}
    \]
    yields the desired result. 
\end{proof}

For the proof of the following lemma,  we refer the reader to Subsection \ref{subsec:proof-lem:coercive-descent-cL} in Appendix \ref{sec:missing-proofs}.

\begin{lemma}\label{lem:coercive-descent-cL}
    Let $(x_{k})_{k\geq 0}$ and $(w_{k})_{k\geq 0}$ be the sequences generated by \ref{alg:VI-fast-rfb}, let $(v_{k})_{k\geq 1}$ be given by \eqref{eq:alg-facts-5} and let $x^{*}$ be a solution to \eqref{eq:VI-problem-disc}. Then, the following hold: 
    \begin{enumerate}[\rm (i)]
        \item There exists a constant $\kappa_{1} > 0$ such that for $k$ large enough, it holds
        \begin{equation}\label{eq:coercive-cL-1}
            \cL_{k} \geq \kappa_{1} \Bigl( \cD_{x^{*}, k} + (c - 1) \varrho\gamma^{2} \| v_{k}\|^{2}\Bigr)\text{;}
        \end{equation}
        \item Define $u_{k} := x_{k} - x_{k - 1} + \gamma v_{k}$ for $k\geq 1$.  If $\gamma L_{F} < \frac{1}{6}$, choose  $\gamma L_{F} <  \varrho < \frac{1}{6}$,  and, in both stepsize regimes,  take $0 < \rho < (\varrho - \gamma L_F)/(\varrho + \gamma L_F)$.  Then, there exist constants $C_{1}, C_{2} > 0$ such that for $k$ large enough it holds 
        \begin{equation}\label{eq:descent-cL}
            \begin{split}
                &\rph{\leq} \cL_{k + 1} - \cL_{k} + \frac{(c - 1)(2k + \alpha + 1)}{2(\alpha - c)} \| u_{k + 1}\|^{2} + C_{1} \gamma^{2} \|v_{k + 1}\|^{2} \\
                &\leq \frac{(c - 1)\gamma}{\rho} \varphi_{x^{*}, p^{*}}(\varepsilon_{k + 1}) + C_{2} \bigl( \| u_{k + 1}\|^{2} + \| u_{k + 2}\|^{2}\bigr) + C_{2} (\varepsilon_{k} - \varepsilon_{k + 1})\cL_{k} + C_{2} R_{k + 1}, 
            \end{split}
        \end{equation}
        where 
        \[
            R_{k} :=
            \begin{dcases}
                0 &\text{if }\gamma L_{F} < \frac{1}{6}, \\
                \gamma^{2} \| v_{k} - v_{k - 1}\|^{2} &\text{otherwise}.
            \end{dcases}
        \]
    \end{enumerate}
\end{lemma}

\begin{lemma}\label{lem:descent-cA}
    Let $(x_{k})_{k\geq 0}$ be the sequence generated by \ref{alg:VI-fast-rfb}, let $(v_{k})_{k\geq 1}$ be given by \eqref{eq:alg-facts-5} and let $x^{*}$ be a solution to \eqref{eq:VI-problem-disc}. Then, for every $k\geq 1$, we have 
    \begin{align*}
        \cA_{k + 1} - \cA_{k} &= - 4(c - 1) \lambda \gamma \langle x_{k + 1} - x^{*}, v_{k + 1}\rangle \\
        &\rph{=}{} + 2(\lambda + 1 - \alpha) (2k + \alpha + 1) \| x_{k + 1} - x_{k}\|^{2} \\
        &\rph{=}{} + 2\gamma (\omega_{1}k + \omega_{2}) \langle x_{k + 1} - x_{k}, v_{k + 1}\rangle \\
        &\rph{=}{} - 2\gamma (k + \alpha) \Omega_{k} \langle x_{k + 1} - x_{k}, v_{k + 1} - v_{k}\rangle \\
        &\rph{=}{} - \gamma^{2} (k + \alpha) \Omega_{k} \| v_{k + 1} - v_{k}\|^{2} \\
        &\rph{=}{} + \gamma^{2} \Bigl[ (1 - c) (2sk + 2c + s) + s(\alpha - c)\Bigr] \| v_{k + 1}\|^{2}. 
    \end{align*}
\end{lemma}
\begin{proof} Let $k \geq 1$.  Again, we use the fact that $\frac{1}{2}(\| x\|^{2} - \| y\|^{2}) = \langle x, x - y\rangle - \frac{1}{2} \| x - y\|^{2}$, and again from \eqref{eq:alg-facts-4}, we deduce that 
    \[
        V_{k + 1} - V_{k} = 2(\lambda + 1 - \alpha) (x_{k + 1} - x_{k}) - (2c - s) \gamma v_{k + 1} - \gamma \Omega_{k} (v_{k + 1} - v_{k}), 
    \]
    which gives 
    \begin{align}
        &\rph{=}{} \frac{1}{2} \bigl( \| V_{k + 1}\|^{2} - \| V_{k}\|^{2}\bigr) \nonumber\\
        &= 4\lambda (\lambda + 1 - \alpha) \langle x_{k + 1} - x^{*}, x_{k + 1} - x_{k}\rangle - 2\lambda (2c - s) \gamma \langle x_{k + 1} - x^{*}, v_{k + 1}\rangle - 2\lambda \gamma \Omega_{k} \langle x_{k + 1} - x^{*}, v_{k + 1} - v_{k}\rangle \nonumber\\
        &\rph{=}{} + \Bigl[ 4(\lambda + 1 - \alpha)(k + 1) - 2(\lambda + 1 - \alpha)^{2}\Bigr] \| x_{k + 1} - x_{k}\|^{2} - \left[ (2c - s)\gamma^{2} s (k + 1) + \frac{1}{2} (2c - s)^{2} \gamma^{2}\right] \| v_{k + 1}\|^{2} \nonumber\\
        &\rph{=}{} - \frac{1}{2} \gamma^{2} \Omega_{k}^{2} \| v_{k + 1} - v_{k}\|^{2} + 2\gamma \Bigl\{  \Bigl[ s(\lambda + 1 - \alpha) + s - 2c\Bigr](k + 1) + (2c - s) (\lambda + 1 - \alpha)\Bigr\} \langle x_{k + 1} - x_{k}, v_{k + 1}\rangle \nonumber\\
        &\rph{=}{} - \gamma^{2} \Omega_{k} (sk + 2c) \langle v_{k + 1}, v_{k + 1} - v_{k}\rangle - 2\gamma \Omega_{k} (k + \alpha - \lambda) \langle x_{k + 1} - x_{k}, v_{k + 1} - v_{k}\rangle. \label{eq:descent-cE-1}
    \end{align}
    Furthermore, we have 
    \begin{equation}\label{eq:descent-cE-2}
        \begin{split}
            &\rph{=}{} 2\lambda (\alpha - 1 - \lambda) \bigl( \| x_{k + 1} - x^{*}\|^{2} - \| x_{k} - x^{*}\|^{2}\bigr) \\
            &= 4\lambda (\alpha - 1 - \lambda) \langle x_{k + 1} - x^{*}, x_{k + 1} - x_{k}\rangle - 2\lambda (\alpha - 1 - \lambda) \| x_{k + 1} - x_{k}\|^{2}. 
        \end{split}
    \end{equation}
    We also obtain
    \begin{align}
		&\rph{=}{} 2\lambda \gamma \Omega_{k + 1} \langle x_{k + 1} - x^{*}, v_{k + 1}\rangle - 2\lambda \gamma \Omega_{k} \langle x_{k} - x^{*}, v_{k}\rangle \nonumber\\
		&= 2\lambda \gamma \Omega_{k} \Bigl[ \langle x_{k + 1} - x^{*}, v_{k + 1}\rangle - \langle x_{k} - x^{*}, v_{k}\rangle\Bigr] + 2\lambda \gamma (\Omega_{k + 1} - \Omega_{k}) \langle x_{k + 1} - x^{*}, v_{k + 1}\rangle \nonumber\\
		&= 2\lambda \gamma (2 - s) \langle x_{k + 1} - x^{*}, v_{k + 1}\rangle + 2\lambda \gamma \Omega_{k} \langle x_{k + 1} - x^{*}, v_{k + 1} - v_{k}\rangle - 2\lambda \gamma \Omega_{k} \langle x_{k + 1} - x_{k}, v_{k + 1} - v_{k}\rangle \nonumber\\
		&\rph{=}{} + 2\lambda\gamma \Omega_{k}\langle x_{k + 1} - x_{k}, v_{k + 1}\rangle, \label{eq:descent-cE-3}
	\end{align}
    and 
    \begin{align}
		&\rph{=}{}\frac{1}{2} \gamma^{2} \Omega_{k + 1} (s(k + 1) + 2c) \| v_{k + 1}\|^{2} - \frac{1}{2} \gamma^{2} \Omega_{k} (sk + 2c) \| v_{k}\|^{2} \nonumber\\
		&= \gamma^{2} \Omega_{k} (sk + 2c) \left( \langle v_{k + 1}, v_{k + 1} - v_{k}\rangle - \frac{1}{2} \| v_{k + 1} - v_{k}\|^{2}\right) + \frac{1}{2} \gamma^{2} \Bigl[ (2 - s)(2ks + 2c + s) + 2(\alpha - c)s\Bigr] \| v_{k + 1}\|^{2}. \label{eq:descent-cE-4}
	\end{align}
    By putting \eqref{eq:descent-cE-1}, \eqref{eq:descent-cE-2}, \eqref{eq:descent-cE-3} and \eqref{eq:descent-cE-4} together and recalling the definition of $\omega_{1}$ and $\omega_{2}$ (see \eqref{eq:def-constants}) we arrive at the desired result. 
\end{proof}

For the proof of the following lemma,  we refer the reader to Subsection \ref{subsec:proof-lem:preliminary-descent-cE} in Appendix \ref{sec:missing-proofs}.

\begin{lemma}\label{lem:preliminary-descent-cE}
    Let $(x_{k})_{k\geq 0}$ be the sequence generated by \ref{alg:VI-fast-rfb}, let $(v_{k})_{k\geq 1}$ be given by \eqref{eq:alg-facts-5}, and let $(\xi_{k})_{k\geq 1}$ and $(g_{k})_{k\geq 1}$ be given by \eqref{eq:def-xi}. Recall the quantities defined in \eqref{eq:def-constants}, and let $x^{*}$ be a solution to \eqref{eq:VI-problem-disc}. Then, for large enough $k$, we have 
    \begin{align*}
        \cE_{k + 1} - \cE_{k} &\leq \frac{4(c - 1)^{2} \lambda^{2}}{(k + 1)^{\frac{3}{2}}} \| x_{k + 1} - x^{*}\|^{2} \\
        &\rph{\leq}{} - 4(c - 1) \lambda \gamma \langle x_{k + 1} - x^{*}, \Phi_{k + 1}(x_{k + 1}) + \xi_{k + 1}\rangle \\
        &\rph{\leq}{} + 2\gamma (\omega_{1}k + \omega_{2}) \langle x_{k + 1} - x_{k}, v_{k + 1}\rangle \\
        &\rph{\leq}{} - \mu_{k} \gamma^{2} \| v_{k + 1} - v_{k}\|^{2} \\
        &\rph{\leq}{} + 2\Bigl( \omega_{3} k + \sqrt{\omega_{5}(k + 1) + \omega_{7}}\Bigr) \| x_{k + 1} - x_{k}\|^{2} \\
        &\rph{\leq}{} + \gamma^{2} \Bigl( \omega_{4} k + c \sqrt{\Omega_{k}} + s\omega_{6}\Bigr) \| v_{k + 1}\|^{2} \\
        &\rph{\leq}{} + 2\gamma (k + \alpha) \Omega_{k} (\varepsilon_{k} - \varepsilon_{k + 1}) \langle x_{k + 1} - x_{k}, g_{k}\rangle.
    \end{align*}
\end{lemma}

\begin{lemma}\label{lem:quad-inequality}
    Set $\lambda := \alpha - c$ and take 
    \[
        \eta := \frac{\alpha - c - 1}{8(c - 1)} > 0, \quad \theta := 1 - \eta t.
    \]
    Then, it is possible to choose $t := 2 - s > 0$ sufficiently small such that $s = 2 - t \in (1, 2)$, $0 < \theta < 1$, and 
    \[
        \lambda < \frac{s(\alpha - 1)}{2}, \quad \omega_{1}^{2} - 2\theta^{2} \omega_{3}\omega_{4} < 0.
    \]
    With this choice, for $k$ large enough,  it holds 
    \begin{equation}\label{eq:quad-inequality}
        0 \geq 2\gamma (\omega_{1} k + \omega_{2}) \langle x, y\rangle + 2\theta \Bigl(\omega_{3}k + \sqrt{\omega_{5}(k + 1) + \omega_{7}} \Bigr)\| x\|^{2} + \theta \gamma^{2} \Bigl( \omega_{4}k + c \sqrt{\Omega_{k}} + s\omega_{6}\Bigr) \| y\|^{2} 
    \end{equation}
    for every $x, y\in \cH$. 
\end{lemma}
\begin{proof}
    The corresponding quadratic expression reads 
    \begin{align*}
		&\rph{=}{}(\omega_{1}k + \omega_{2})^{2} - 2\theta^{2} \Bigl( \omega_{3}k + \sqrt{\omega_{5} (k + 1) + \omega_{7}}\Bigr)\Bigl( \omega_{4} k + c\sqrt{\Omega_{k}} + s\omega_{6}\Bigr) \\
		&= \Bigl( \omega_{1}^{2} - 2\theta^{2} \omega_{3}\omega_{4}\Bigr)k^{2} - 2\theta^{2} \Bigl[ \omega_{3} \Bigl( c \sqrt{\Omega_{k}} + s\omega_{6}\Bigr) + \omega_{4} \sqrt{\omega_{5} (k + 1) + \omega_{7}}\Bigr]k + 2\omega_{1}\omega_{2} k \\
		&\rph{=}{} + \omega_{2}^{2} - 2\theta^{2} \Bigl(c \sqrt{\Omega_{k}} + s\omega_{6}\Bigr) \sqrt{\omega_{5}(k + 1) + \omega_{7}}.
	\end{align*}
    The coefficient of the leading $k^{2}$ term is $\omega_{1}^{2} - 2\theta^{2} \omega_{3}\omega_{4}$. We readily see that, for the choice $\lambda = \alpha - c$, we get
    \begin{align*}
        \omega_{1}^{2} - 2 \theta^{2} \omega_{3}\omega_{4} &= \bigl[ -4(c - 1) + (\alpha - 2)t\bigr]^{2} - 2 (1 - \eta t)^{2} \cdot 2(c - 1) \cdot 2 (c - 1) (2 - t) \\
        &= - 4 (c - 1) (\alpha - 1 - c) t + \mathcal{O}(t^{2})
    \end{align*}
    as $t\to 0$, which means there exists some $t = 2 - s > 0$ small enough such that $\omega_{1}^{2} - 2\theta^{2} \omega_{3}\omega_{4} < 0$, which in turn means that for a sufficiently small $t$, \eqref{eq:quad-inequality} holds for large enough $k$. Since $\lambda = \alpha - c < \alpha - 1$, it is possible to have $\lambda < \frac{s(\alpha - 1)}{2}$ for $t$ small enough, since $s \to 2$ as $t\to 0$.
\end{proof}

The following lemma, whose proof is provided in Subsection \ref{subsec:proof-lem:lower-bound-descent-cE} in Appendix \ref{sec:missing-proofs}  establishes a lower bound for $(\cE_{k})_{k\geq 1}$ and an upper bound for the increment of the discrete energy.

\begin{lemma}\label{lem:lower-bound-descent-cE}
    Let $(x_{k})_{k\geq 0}$ be the sequence generated by \ref{alg:VI-fast-rfb}, let $(v_{k})_{k\geq 1}$ be given by \eqref{eq:alg-facts-5}, and let $(g_{k})_{k\geq 1}$ be given by \eqref{eq:def-xi}. Let $x^{*}$ be a solution to \eqref{eq:VI-problem-disc}, and take $\lambda := \alpha - c$, $t$, $s$ and $\theta$ as in Lemma \ref{lem:quad-inequality}. Then, the following hold:
    \begin{enumerate}[\rm (i)]
        \item There exists a constant $\kappa_{2} > 0$ such that, for $k$ large enough, it holds 
        \[  
            \cE_{k} \geq \kappa_{2} \Bigl( \| x_{k} - x^{*}\|^{2} + k^{2} \| x_{k} - x_{k - 1}\|^{2} + k^{2}\| v_{k}\|^{2} + k^{2} \| v_{k} - v_{k - 1}\|^{2}\Bigr) \text{;}
        \]
        \item There exists a constant $C_{3} > 0$ such that, for $k$ large enough, it holds
        \begin{align*}
            \cE_{k + 1} - \cE_{k} &\leq \frac{4(c - 1)^{2} \lambda^{2}}{(k + 1)^{\frac{3}{2}}} \| x_{k + 1} - x^{*}\|^{2} + 4(c - 1)\lambda \gamma \varphi_{x^{*}, p^{*}}(\varepsilon_{k + 1})\\
            &\rph{\leq}{} - \frac{\gamma^{2} t (1 - 2\gamma \bar{L})}{2} k^{2} \| v_{k + 1} - v_{k}\|^{2} + \frac{(1 - \theta) \omega_{3}}{2} k \| x_{k + 1} - x_{k}\|^{2} + \frac{(1 - \theta)\gamma^{2} \omega_{4}}{2} k \| v_{k + 1}\|^{2}\\
            &\rph{\leq}{} + C_{3} k^{3} (\varepsilon_{k} - \varepsilon_{k + 1})^{2} \| g_{k}\|^{2}.
        \end{align*}
    \end{enumerate}
\end{lemma}

\subsection{Convergence results}
In this subsection, we will be applying the energy estimates obtained in Subsection \ref{subsec:energy-estimates} to obtain convergence statements on \ref{alg:VI-fast-rfb}. 

We first establish the boundedness of $(x_{k})_{k\geq 0}$ for $0 < \gamma L_{F} < \frac{1}{6}$.  We then derive convergence results and convergence rates over the full stepsize range under a boundedness assumption.

\begin{proposition}\label{prop:boundedness-iterates}
    Let $(x_{k})_{k\geq 0}$ be the sequence generated by \ref{alg:VI-fast-rfb}. Assume that $F + \hat{F}$ satisfies Assumption \ref{ass:Attouch-Czarnecki-disc} and that $0 < \gamma L_{F} < \frac{1}{6}$. Then, $(x_{k})_{k\geq 0}$ is bounded. 
\end{proposition}
\begin{proof}
 Fix a solution $x^{*}$ to \eqref{eq:VI-problem-disc}. Let $(u_{k})_{k \geq 1}$ and $(R_{k})_{k \geq 1}$ be as defined in Lemma \ref{lem:coercive-descent-cL}. Recall that, since $\gamma L_{F} < \frac{1}{6}$, we have $R_{k} = 0$ for every $k\geq 1$. First, from $\gamma v_{k} = y_{k - 1} - x_{k}$, the definition of $u_{k}$ and the update rule for $y_{k + 1}$ in \eqref{alg:VI-fast-rfb}, we obtain, for every $k \geq 1$,
    \begin{align*}
        u_{k + 2} &= y_{k + 1} - x_{k + 1} \\
        &= \frac{k + 1}{k + \alpha + 1} (x_{k + 1} - x_{k}) + \left(1 - \frac{c}{k + \alpha + 1}\right) \gamma v_{k + 1} \\
        &= \frac{k + 1}{k + \alpha + 1} u_{k + 1} + \frac{\alpha - c}{k + \alpha + 1} \gamma v_{k + 1},
    \end{align*}
    which yields
    \[
        \|u_{k + 2}\|^{2} \leq 2\|u_{k + 1}\|^{2} + \frac{2(\alpha - c)^{2}}{(k + \alpha + 1)^{2}} \gamma^{2}\|v_{k + 1}\|^{2}.
    \]
    Inserting this estimate into \eqref{eq:descent-cL} and rearranging terms, for $k$ large enough,  we obtain
    \begin{align*}
        &\rph{\leq} \cL_{k + 1} - \cL_{k} + \left( \frac{(c - 1)(2k + \alpha + 1)}{2(\alpha - c)} - 3C_{2}\right) \|u_{k + 1}\|^{2} + \left( C_{1} - \frac{2C_{2}(\alpha - c)^{2}}{(k + \alpha + 1)^{2}}\right) \gamma^{2}\|v_{k + 1}\|^{2} \\
        &\leq \frac{(c - 1)\gamma}{\rho} \varphi_{x^{*}, p^{*}}(\varepsilon_{k + 1}) + C_{2}(\varepsilon_{k} - \varepsilon_{k + 1})\cL_{k}.
    \end{align*}
    Since the coefficients of $\|u_{k + 1}\|^{2}$ and $\gamma^{2}\|v_{k + 1}\|^{2}$ converge to $+\infty$ and $C_{1} > 0$ respectively, for large enough $k$ we obtain
    \begin{equation*}
        0 \leq \cL_{k + 1} \leq \bigl(1 + C_{2}(\varepsilon_{k} - \varepsilon_{k + 1})\bigr)\cL_{k} + \frac{(c - 1)\gamma}{\rho} \varphi_{x^{*}, p^{*}}(\varepsilon_{k + 1}).
    \end{equation*}
    Since $(\varepsilon_{k} - \varepsilon_{k + 1})_{k\geq 1}$ is summable and $(\varphi_{x^{*}, p^{*}}(\varepsilon_{k + 1}))_{k \geq 1}$ is also summable according to Assumption \ref{ass:Attouch-Czarnecki-disc}, we can apply Lemma \ref{lem:quasi-Fejer} to obtain the existence of $\lim_{k\to +\infty} \cL_{k}$; in particular, $(\cL_{k})_{k\geq 1}$ is bounded.  Finally, combining \eqref{eq:coercive-cL-1} and \eqref{eq:coercive-cL-2}, we obtain, for $k$ large enough,
    \[
        \|x_{k} - x^{*}\|^{2} \leq \frac{2}{c - 1} \cD_{x^{*}, k} \leq \frac{2}{(c - 1)\kappa_{1}} \cL_{k},
    \]
    which establishes the boundedness of $(x_{k})_{k\geq 0}$.
\end{proof}

\begin{proposition}\label{prop:limit-cD-disc}
    Let $(x_{k})_{k\geq 0}$ be the sequence generated by \ref{alg:VI-fast-rfb} and let $x^{*}$ be a solution to \eqref{eq:VI-problem-disc}. Assume that $F + \hat{F}$ satisfies Assumption \ref{ass:Attouch-Czarnecki-disc} and that $(x_{k})_{k\geq 0}$ is bounded. Furthermore, assume $\hat{G}$ to be bounded on $(x_{k})_{k\geq 1}$. Then, the following hold:
    \begin{enumerate}[\rm (i)]
        \item $\lim_{k\to +\infty} \cD_{x^{*}, k}$ exists;
        \item $\lim_{k\to +\infty} \| x_{k} - x^{*}\|$ exists.
    \end{enumerate}
\end{proposition}
\begin{proof}
    (i) Let $(u_{k})_{k \geq 1}$ and $(R_{k})_{k \geq 1}$ be as defined in Lemma \ref{lem:coercive-descent-cL}. We start by showing that $(R_{k})_{k\geq 1}$ is summable.  To this end, according to part (i) of Lemma \ref{lem:lower-bound-descent-cE}, we have $\cE_{k} \geq 0$ for $k$ large enough. Thus, dividing the descent estimate in part (ii) of the same lemma by $k^{2}$ and dropping two nonpositive terms, for $k$ large enough we obtain
    \begin{align*}
        \frac{\cE_{k + 1}}{(k + 1)^{2}} - \frac{\cE_{k}}{k^{2}}
        &\leq \frac{1}{k^{2}} (\cE_{k + 1} - \cE_{k}) \\
        &\leq \frac{4(c - 1)^{2}\lambda^{2}}{k^{2}(k + 1)^{\frac{3}{2}}} \|x_{k + 1} - x^{*}\|^{2} + \frac{4(c - 1)\lambda\gamma}{k^{2}} \varphi_{x^{*}, p^{*}}(\varepsilon_{k + 1}) \\
        &\rph{\leq}{} - \frac{\gamma^{2}t(1 - 2\gamma\bar{L})}{2} \|v_{k + 1} - v_{k}\|^{2} + C_{3} k(\varepsilon_{k} - \varepsilon_{k + 1})^{2} \|g_{k}\|^{2}.
    \end{align*}
    Since $(x_{k})_{k\geq 0}$ is bounded, by the Lipschitz continuity of $G$ and the fact that we are assuming $\hat{G}$ to be bounded on $(x_{k})_{k\geq 1}$, we have $\sup_{k\geq 1} \|g_{k}\| < +\infty$. Furthermore, by the mean value theorem,
    \[
        0 \leq \varepsilon_{k} - \varepsilon_{k + 1} \leq \frac{a\delta}{(k + b)^{1 + \delta}},
    \]
    which yields
    \[
        k(\varepsilon_{k} - \varepsilon_{k + 1})^{2} \|g_{k}\|^{2} = \mathcal{O}\left(\frac{1}{k^{1 + 2\delta}}\right)
    \]
    as $k\to +\infty$. Consequently, recalling Assumption \ref{ass:Attouch-Czarnecki-disc} and using once again the boundedness of $(x_{k})_{k\geq 0}$, we can apply Lemma \ref{lem:quasi-Fejer} to the sequence $(\cE_{k}/k^{2})_{k\geq 1}$ to obtain
    \begin{equation}\label{eq:lim-cD-summability-1}
        \sum_{k = 1}^{+\infty} \|v_{k} - v_{k - 1}\|^{2} < +\infty.
    \end{equation}
    Since $0\leq R_{k} \leq \gamma^{2} \| v_{k} - v_{k - 1}\|^{2}$, this implies that $\sum_{k = 1}^{+\infty} R_{k} < +\infty$. Now, proceeding as in the proof of Proposition \ref{prop:boundedness-iterates}, we use the estimate
    \[
        \|u_{k + 2}\|^{2} \leq 2\|u_{k + 1}\|^{2} + \frac{2(\alpha - c)^{2}}{(k + \alpha + 1)^{2}} \gamma^{2}\|v_{k + 1}\|^{2}
    \]
    in \eqref{eq:descent-cL} to obtain, for $k$ large enough,
    \begin{equation*}
        \begin{split}
            &\rph{\leq} \cL_{k + 1} - \cL_{k} + \left( \frac{(c - 1)(2k + \alpha + 1)}{2(\alpha - c)} - 3C_{2}\right) \|u_{k + 1}\|^{2} + \left( C_{1} - \frac{2C_{2}(\alpha - c)^{2}}{(k + \alpha + 1)^{2}}\right) \gamma^{2}\|v_{k + 1}\|^{2} \\
            &\leq \frac{(c - 1)\gamma}{\rho} \varphi_{x^{*}, p^{*}}(\varepsilon_{k + 1}) + C_{2}(\varepsilon_{k} - \varepsilon_{k + 1})\cL_{k} + C_{2} R_{k + 1}, 
        \end{split}
    \end{equation*}
    which gives, for $k$ large enough, 
    \[
        \cL_{k + 1} \leq \bigl( 1 + C_{2} (\varepsilon_{k} - \varepsilon_{k + 1})\bigr) \cL_{k} - \frac{(c - 1)}{2(\alpha - c)} k \| u_{k + 1}\|^{2} - \frac{C_{1} \gamma^{2}}{2} \| v_{k + 1}\|^{2} + \frac{(c - 1)\gamma}{\rho} \varphi_{x^{*}, p^{*}}(\varepsilon_{k + 1}) + C_{2} R_{k + 1}. 
    \]
The sequence   $(\cL_{k})_{k\geq 1}$ is lower bounded according to part (i) of Lemma \ref{lem:coercive-descent-cL}. Moreover, $(\varepsilon_{k} - \varepsilon_{k + 1})_{k\geq 1}$ and $(R_{k})_{k\geq 1}$ are summable, and so is the term corresponding to $\varphi_{x^{*}, p^{*}}$, according to Assumption \ref{ass:Attouch-Czarnecki-disc}. In light of Lemma \ref{lem:quasi-Fejer}, we obtain the existence of $\lim_{k\to +\infty} \cL_{k}$, as well as
    \begin{equation}\label{eq:lim-cD-summability-2}
        \sum_{k = 1}^{+\infty} k\|u_{k}\|^{2} < +\infty \quad \text{and} \quad \sum_{k = 1}^{+\infty} \|v_{k}\|^{2} < +\infty.
    \end{equation}
    In particular, $\lim_{k\to +\infty} u_{k} = \lim_{k\to +\infty} v_{k} = 0$. Since $w_{k} = x_{k} + u_{k + 1} - \gamma v_{k}$ and $z_{k} = x^{*} + \rho(x_{k} - x^{*})$, both $(w_{k})_{k\geq 0}$ and $(z_{k})_{k\geq 1}$ are bounded.  Consequently, recalling the definition of $\cL_{k}$, we have
    \begin{equation*}
        \bigl| \langle v_{k}, \Phi_{k}(w_{k}) - \Phi_{k}(z_{k})\rangle\bigr| \leq \| v_{k}\| (L_{F} + \varepsilon_{k} L_{G}) \| w_{k} - z_{k}\| \to 0 \quad \text{and} \quad \| v_{k}\|^{2} \to 0
    \end{equation*}
    as $k\to +\infty$, which gives 
    \begin{equation}\label{eq:lim-cD-summability-3}
        \lim_{k\to +\infty} \cL_{k} = \lim_{k\to +\infty} \cD_{x^{*}, k}.
    \end{equation}

    (ii) First of all, summing the equality in Lemma \ref{lem:descent-cD} with $z = x^{*}$, we obtain, for every $k \geq 1$,
    \begin{align*}
        (c - 1)\gamma \sum_{j = 1}^{k} \langle x_{j + 1} - x^{*}, v_{j + 1}\rangle
        &= \cD_{x^{*}, 1} - \cD_{x^{*}, k + 1} - \frac{c - 1}{2(\alpha - c)} \sum_{j = 1}^{k} (2j + \alpha + 1) \|u_{j + 1}\|^{2} \\
        &\rph{=}{} - \frac{(c - 1)\gamma^{2}}{2} \sum_{j = 1}^{k} \|v_{j + 1}\|^{2}.
    \end{align*}
    According to \eqref{eq:lim-cD-summability-2} and \eqref{eq:lim-cD-summability-3}, the right-hand side of the previous equality has a limit as $k\to +\infty$. In other words,
    \begin{equation}\label{eq:lim-cD-1}
        \lim_{k\to +\infty} \sum_{j = 1}^{k} \langle x_{j} - x^{*}, v_{j}\rangle \quad \text{exists.}
    \end{equation}
    Now, for every $k\geq 1$, set
    \[
        q_{k} := \frac{1}{2} \|x_{k} - x^{*}\|^{2} + \gamma \sum_{j = 1}^{k} \langle x_{j} - x^{*}, v_{j}\rangle.
    \]
    For every $k\geq 2$, recalling the definition of $u_{k}$, we compute
    \begin{align*}
        q_{k} - q_{k - 1}
        &= \frac{1}{2} \bigl( \|x_{k} - x^{*}\|^{2} - \|x_{k - 1} - x^{*}\|^{2}\bigr) + \gamma \langle x_{k} - x^{*}, v_{k}\rangle \\
        &= \langle x_{k - 1} - x^{*}, x_{k} - x_{k - 1}\rangle + \frac{1}{2} \|x_{k} - x_{k - 1}\|^{2} + \gamma \langle x_{k - 1} - x^{*}, v_{k}\rangle + \gamma \langle x_{k} - x_{k - 1}, v_{k}\rangle \\
        &= \langle x_{k - 1} - x^{*}, u_{k}\rangle + \frac{1}{2} \|u_{k}\|^{2} - \frac{\gamma^{2}}{2} \|v_{k}\|^{2}.
    \end{align*}
    On the other hand, recalling that $U_{x^{*}, k - 1} = (k + \alpha - 1)u_{k} + (\alpha - c)(x_{k - 1} - x^{*})$, expanding the squared norm in the definition of $\cD_{x^{*}, k - 1}$ gives
    \begin{equation*}
        \cD_{x^{*}, k - 1}
        = \frac{(k + \alpha - 1)^{2}}{2(\alpha - c)} \|u_{k}\|^{2} + (k + \alpha - 1) \langle x_{k - 1} - x^{*}, u_{k}\rangle + \frac{\alpha - 1}{2} \|x_{k - 1} - x^{*}\|^{2}.
    \end{equation*}
    Combining the previous two equalities, we obtain
    \begin{align*}
        (\alpha - 1)q_{k} + k(q_{k} - q_{k - 1}) &= (\alpha - 1)q_{k - 1} + (k + \alpha - 1)(q_{k} - q_{k - 1}) \\
        &= \frac{\alpha - 1}{2} \|x_{k - 1} - x^{*}\|^{2} + (\alpha - 1)\gamma \sum_{j = 1}^{k - 1} \langle x_{j} - x^{*}, v_{j}\rangle \\
        &\rph{=}{} + (k + \alpha - 1) \left( \langle x_{k - 1} - x^{*}, u_{k}\rangle + \frac{1}{2} \|u_{k}\|^{2} - \frac{\gamma^{2}}{2} \|v_{k}\|^{2}\right) \\
        &= \left[ \cD_{x^{*}, k - 1} + (\alpha - 1)\gamma \sum_{j = 1}^{k - 1} \langle x_{j} - x^{*}, v_{j}\rangle \right] \\
        &\rph{=}{} - \left[ \frac{(k + \alpha - 1)(k + c - 1)}{2(\alpha - c)} \|u_{k}\|^{2} + \frac{\gamma^{2}(k + \alpha - 1)}{2} \|v_{k}\|^{2} \right].
    \end{align*}
    According to part (i) and \eqref{eq:lim-cD-1}, the expression in the first pair of brackets has a limit as $k\to +\infty$. Furthermore, the expression in the second pair of brackets is summable when divided by $k$, according to \eqref{eq:lim-cD-summability-2}. Thus, we can apply Lemma \ref{lem:lim-q-disc} with $a := \alpha - 1 > 0$ to obtain
    \[
        \lim_{k\to +\infty} q_{k} = \frac{1}{\alpha - 1} \lim_{k\to +\infty} \cD_{x^{*}, k} + \gamma \lim_{k\to +\infty} \sum_{j = 1}^{k} \langle x_{j} - x^{*}, v_{j}\rangle.
    \]
    Recalling the definition of $q_{k}$ and using \eqref{eq:lim-cD-1} once again, we conclude that
    \[
        \lim_{k\to +\infty} \|x_{k} - x^{*}\|^{2} = \frac{2}{\alpha - 1} \lim_{k\to +\infty} \cD_{x^{*}, k},
    \]
    which completes the proof.
\end{proof}

We now come to a last-iterate rate for the inner-level operator. 
\begin{proposition}\label{prop:rate-inner-discrete}
    Let $(x_{k})_{k\geq 0}$ be the sequence generated by \ref{alg:VI-fast-rfb}, let $(\xi_{k})_{k\geq 1}, (f_{k})_{k\geq 1}$ be given by \eqref{eq:def-xi} and let $x^{*}$ be a solution to \eqref{eq:VI-problem-disc}. Assume that $F + \hat{F}$ satisfies Assumption \ref{ass:Attouch-Czarnecki-disc} and that $(x_{k})_{k\geq 0}$ is bounded. Furthermore, assume $\hat{G}$ to be bounded on $(x_{k})_{k\geq 1}$. Then, 
    \[
        \begin{aligned}
            \| \Phi_{k}(x_{k}) + \xi_{k}\| &= 
            \begin{dcases}
                \mathcal{O}\left( \frac{1}{k^{\delta}}\right) & \text{if } 0 < \delta < 1, \\
                \mathcal{O}\left( \frac{\sqrt{\ln k}}{k}\right) & \text{if } \delta = 1,
            \end{dcases} \\
            \text{and} \quad 
            \dist(0, F(x_{k}) + \hat{F}(x_{k})) \leq \| f_{k}\| &= 
            \begin{dcases}
                \mathcal{O}\left( \frac{1}{k^{\delta}}\right) & \text{if } 0 < \delta < 1, \\
                \mathcal{O}\left( \frac{\sqrt{\ln k}}{k}\right) & \text{if } \delta = 1
            \end{dcases}
        \end{aligned}
    \]
    as $k\to +\infty$. 
\end{proposition}
\begin{proof}
    From part (ii) of Lemma \ref{lem:lower-bound-descent-cE}, we drop the nonpositive terms and,  for large enough $k$,  we are left with 
    \begin{equation}\label{eq:rate-inner-discrete-1}
        \cE_{k + 1} - \cE_{k} \leq \frac{4(c - 1)^{2} \lambda^{2}}{(k + 1)^{\frac{3}{2}}} \| x_{k + 1} - x^{*}\|^{2} + 4(c - 1) \lambda \gamma \varphi_{x^{*}, p^{*}}(\varepsilon_{k + 1}) + C_{3} k^{3} (\varepsilon_{k} - \varepsilon_{k + 1})^{2} \| g_{k}\|^{2}.
    \end{equation}
    The boundedness of $(x_{k})_{k\geq 0}$, the Lipschitz continuity of $G$ and the boundedness of $\hat{G}$ on $(x_{k})_{k\geq 1}$ imply the boundedness of $(\| g_{k}\|^{2})_{k\geq 1}$. The terms involving $\| x_{k + 1} - x^{*}\|^{2}$ and $\varphi_{x^{*}, p^{*}}(\varepsilon_{k + 1})$ are summable; therefore, we only need to be concerned with the contribution coming from $k^{3} (\varepsilon_{k} - \varepsilon_{k + 1})^{2}$, easily seen to be of order $\mathcal{O}(k^{1 - 2\delta})$ as $k\to +\infty$. Thus, after summing \eqref{eq:rate-inner-discrete-1} up to some $k$ we come to
    \[
        \cE_{k} = 
        \begin{dcases}
            \mathcal{O}(k^{2 - 2\delta}) & \text{if } 0 < \delta < 1, \\
            \mathcal{O}(\ln k) & \text{if } \delta = 1
        \end{dcases}
    \]
    as $k\to +\infty$. From part (i) of Lemma \ref{lem:lower-bound-descent-cE}, this means that 
    \[
        \| v_{k}\|^{2} + \| v_{k} - v_{k - 1}\|^{2} = 
        \begin{dcases}
            \mathcal{O} \left( \frac{1}{k^{2\delta}}\right) & \text{if } 0 < \delta < 1, \\
            \mathcal{O} \left( \frac{\ln k}{k^{2}}\right) & \text{if } \delta = 1
        \end{dcases}
    \]
    as $k\to +\infty$. Using the definition \eqref{eq:alg-facts-5} together with \eqref{eq:alg-facts-6} gives 
    \[
        \| \Phi_{k}(x_{k}) + \xi_{k}\| \leq \| \Phi_{k}(x_{k}) + \xi_{k} - v_{k}\| + \| v_{k}\| \leq \| v_{k} - v_{k - 1}\| + \| v_{k}\| = 
        \begin{dcases}
            \mathcal{O}\left(\frac{1}{k^{\delta}}\right) & \text{if } 0 < \delta < 1, \\
            \mathcal{O}\left(\frac{\sqrt{\ln k}}{k}\right) & \text{if } \delta = 1
        \end{dcases}
    \]
    as $k\to +\infty$. Furthermore, since $\Phi_{k}(x_{k}) + \xi_{k} = f_{k} + \varepsilon_{k} g_{k}$ and $(g_{k})_{k\geq 1}$ is bounded, this also gives 
    \[
        \dist(0, F(x_{k}) + \hat{F}(x_{k})) \leq \| f_{k}\| = 
        \begin{dcases}
            \mathcal{O}\left(\frac{1}{k^{\delta}}\right) & \text{if } 0 < \delta < 1, \\
            \mathcal{O}\left(\frac{\sqrt{\ln k}}{k}\right) & \text{if } \delta = 1
        \end{dcases}
    \]
    as $k\to +\infty$. 
\end{proof}

We next prove weak convergence of the averaged iterates (weighted with $\varepsilon_{k}$) to a solution of the bilevel problem. 

\begin{proposition}\label{prop:ergodic-iterates-convergence} 
    Let $(x_{k})_{k\geq 0}$ be the sequence generated by \ref{alg:VI-fast-rfb}. Assume that $F + \hat{F}$ satisfies Assumption \ref{ass:Attouch-Czarnecki-disc}, that $(x_{k})_{k\geq 0}$ is bounded, and that $\hat{G}$ is bounded on $(x_{k})_{k\geq 1}$. Set,  for every $k \geq 1$, 
 \begin{align}\label{eq:ergodic_iter}
        \bar{x}_{k} := \frac{1}{\chi_{k}} \sum_{j = 1}^{k} \varepsilon_{j} x_{j}, \quad \text{where} \quad \chi_{k} := \sum_{j = 1}^{k} \varepsilon_{j}.
\end{align}
    Then, $(\bar{x}_{k})_{k \geq 1}$ converges weakly to a solution to \eqref{eq:VI-problem-disc} as $k\to +\infty$.
\end{proposition}
\begin{proof}
    By Proposition \ref{prop:limit-cD-disc}, $\lim_{k\to +\infty} \| x_{k} - x^{*}\|$ exists for any solution $x^{*}$ to \eqref{eq:VI-problem-disc}, which verifies the first condition of the ergodic version of Opial's Lemma. Now, let $x^{\diamond}$ be a weak sequential cluster point of $(\bar{x}_{k})_{k\geq 1}$. First, we want to show that $x^{\diamond}$ belongs to $\zer(F+\hat F)$. Take any $(y, f) \in \graph(F + \hat{F})$. Monotonicity of $F + \hat{F}$ yields 
    \begin{equation}\label{eq:ergodic-iterates-1}
        \langle x_{k} - y, f\rangle \leq \langle x_{k} - y, f_{k}\rangle.
    \end{equation}
    Linearity yields
    \[
        \langle \bar{x}_{k} - y, f\rangle \leq \frac{1}{\chi_{k}} \sum_{j = 1}^{k} \varepsilon_{j} \langle x_{j} - y, f_{j}\rangle.
    \]
    Since $f_{k} \to 0$ as $k\to +\infty$ and $(x_{k})_{k\geq 0}$ is bounded, $\langle x_{k} - y, f_{k}\rangle \to 0$ as $k\to +\infty$. Thus, applying Lemma \ref{lem:Cesaro-disc} yields 
    \[
        \limsup_{k\to +\infty} \langle \bar{x}_{k} - y, f\rangle \leq \lim_{k\to +\infty}\frac{1}{\chi_{k}} \sum_{j = 1}^{k} \varepsilon_{j} \langle x_{j} - y, f_{j}\rangle = 0,
    \]
    which immediately gives $ \langle x^{\diamond} - y, f\rangle \leq 0$. Since $(y, f) \in \graph(F + \hat{F})$ was arbitrary and $F + \hat{F}$ is maximally monotone, we obtain $x^{\diamond} \in \zer (F + \hat{F})$, i.e., $x^{\diamond}$ is feasible for \eqref{eq:VI-problem-disc}. 

    Second, we wish to show that $x^{\diamond}$ is optimal for \eqref{eq:VI-problem-disc}. Since $(g_{k})_{k\geq 1}$ is bounded, so is $(\bar{g}_{k})_{k\geq 1}$, where $ \bar{g}_{k} := \frac{1}{\chi_{k}} \sum_{j = 1}^{k} \varepsilon_{j} g_{j}$. Choose $g^{\diamond}$ such that $\bar{x}_{k}\rightharpoonup x^{\diamond}$ and $\bar{g}_{k}\rightharpoonup g^{\diamond}$ along a common subsequence. We claim that 
    \[
        g^{\diamond} \in (G + \hat{G})(x^{\diamond}) \quad \text{and} \quad \langle z - x^{\diamond}, g^{\diamond}\rangle \geq 0 \quad \forall z \in \zer (F + \hat{F}), 
    \]
    which would show that $x^{\diamond}$ is optimal. Let $z \in \zer(F + \hat{F})$. Recalling the definition of $v_{k}$ and $\xi_{k}$ (see \eqref{eq:alg-facts-5} and \eqref{eq:def-xi}) we have, for every $k \geq 1$, 
    \begin{align*}
        v_{k} &= F(w_{k - 1}) + \xi_{\hat{F}, k} + \varepsilon_{k} (G(w_{k - 1}) + \xi_{\hat{G}, k}) \\
        &= F(w_{k - 1}) - F(z) + \xi_{\hat{F}, k} + F(z) + \varepsilon_{k} (G(w_{k - 1}) - G(x_{k})) + \varepsilon_{k} (G(x_{k}) + \xi_{\hat{G}, k}), 
    \end{align*}
    so after reordering we get 
    \begin{equation}\label{eq:ergodic-iterates-2}
        \varepsilon_{k} g_{k} = \varepsilon_{k} (G(x_{k}) + \xi_{\hat{G}, k}) = v_{k} - (F(w_{k - 1}) - F(z)) - (\xi_{\hat{F}, k} + F(z)) + \varepsilon_{k} (G(x_{k}) - G(w_{k - 1})).
    \end{equation}
    Since $z\in \zer (F + \hat{F})$, we have $ - F(z) \in \hat{F}(z)$, and we also have $\xi_{\hat{F}, k} \in \hat{F}(x_{k})$. Thus, monotonicity of $\hat{F}$ yields 
    \begin{equation}\label{eq:ergodic-iterates-3}
        \langle x_{k} - z, \xi_{\hat{F}, k} + F(z)\rangle \geq 0. 
    \end{equation}
    Putting \eqref{eq:ergodic-iterates-2} and \eqref{eq:ergodic-iterates-3} together gives, for every $k \geq 1$, 
    \begin{align}
        \varepsilon_{k} \langle x_{k} - z, g_{k}\rangle &= \langle x_{k} - z, v_{k}\rangle - \langle x_{k} - z, F(w_{k - 1}) - F(z)\rangle - \langle x_{k} - z, \xi_{\hat{F}, k} + F(z)\rangle \nonumber\\
        &\rph{=}{} + \varepsilon_{k} \langle x_{k} - z, G(x_{k}) - G(w_{k - 1})\rangle \nonumber \\
        &\leq \langle x_{k} - z, v_{k}\rangle - \langle x_{k} - z, F(w_{k - 1}) - F(z)\rangle + \varepsilon_{k} \langle x_{k} - z, G(x_{k}) - G(w_{k - 1})\rangle.
    \end{align}
    Now, using that $w_{k - 1} = x_{k} + \gamma(v_{k} - v_{k - 1})$ for $k\geq 2$ (see \eqref{eq:alg-facts-3}) and the monotonicity of $F$, we get
    \begin{align}
        &\rph{=} - \langle x_{k} - z, F(w_{k - 1}) - F(z)\rangle \nonumber\\
        &= - \langle w_{k - 1} - z, F(w_{k - 1}) - F(z)\rangle + \gamma \langle v_{k} - v_{k - 1}, F(w_{k - 1}) - F(z)\rangle \nonumber\\
        &\leq \gamma \langle v_{k} - v_{k - 1}, F(w_{k - 1}) - F(z)\rangle. \label{eq:ergodic-iterates-8}
    \end{align}
    Consequently, setting $W_{z, k} := F(w_{k - 1}) - F(z)$ for $k\geq 1$ and using Lemma \ref{lem:descent-cD}, we obtain,  for every $k\geq 2$, 
    \begin{align}
        &\rph{\leq} (c - 1)\gamma\varepsilon_{k} \langle x_{k} - z, g_{k}\rangle \nonumber\\
        &\leq (c - 1)\gamma \langle x_{k} - z, v_{k}\rangle + (c - 1)\gamma^{2} \langle v_{k} - v_{k - 1}, W_{z, k}\rangle + (c - 1)\gamma \varepsilon_{k} \langle x_{k} - z, G(x_{k}) - G(w_{k - 1})\rangle \nonumber\\
        &\leq \cD_{z, k - 1} - \cD_{z, k} + (c - 1)\gamma^{2} \langle v_{k} - v_{k - 1}, W_{z, k}\rangle + (c - 1)\gamma \varepsilon_{k} \langle x_{k} - z, G(x_{k}) - G(w_{k - 1})\rangle. \label{eq:ergodic-iterates-4}
    \end{align}
    We claim that the series $\sum_{k = 2}^{+\infty} \langle v_{k} - v_{k - 1}, W_{z, k}\rangle$ converges. Indeed, by summation by parts, we have
    \begin{equation}\label{eq:ergodic-iterates-5}
        \sum_{j = 2}^{k} \langle v_{j} - v_{j - 1}, W_{z, j}\rangle
        = \langle v_{k}, W_{z, k}\rangle - \langle v_{1}, W_{z, 2}\rangle - \sum_{j = 2}^{k - 1} \langle v_{j}, W_{z, j + 1} - W_{z, j}\rangle.
    \end{equation}
    First of all, according to \eqref{eq:lim-cD-summability-2}, we have $(k \| u_{k}\|^{2})_{k\geq 1}$ and $(\| v_{k}\|^{2})_{k\geq 1}$ summable. Just as we argued in part (i) of Proposition \ref{prop:limit-cD-disc}, the boundedness of $(x_{k})_{k\geq 0}$ implies that $(w_{k})_{k\geq 0}$ is bounded, hence $(W_{z, k})_{k\geq 1}$ is bounded as well. Thus, $\lim_{k\to +\infty} \langle v_{k}, W_{z, k}\rangle = 0$. Furthermore, since $w_{k - 1} - w_{k} = \gamma(2v_{k} - v_{k - 1}) - u_{k + 1}$ (recall \eqref{eq:descent-cL-11}), it follows that
    \begin{equation}\label{eq:ergodic-iterates-9}
        \sum_{k = 2}^{+\infty} \|w_{k} - w_{k - 1}\|^{2} \leq 12 \gamma^{2} \sum_{k = 2}^{+\infty} \| v_{k}\|^{2} + 3\gamma^{2} \sum_{k = 2}^{+\infty} \| v_{k - 1}\|^{2} + 3 \sum_{k = 2}^{+\infty} \| u_{k + 1}\|^{2} < +\infty.
    \end{equation}
    Therefore, by the Lipschitz continuity of $F$, 
    \begin{equation*}
        \sum_{k = 2}^{+\infty} \|W_{z, k + 1} - W_{z, k}\|^{2} = \sum_{k = 2}^{+\infty}\| F(w_{k}) - F(w_{k - 1})\|^{2} \leq L_{F}^{2} \sum_{k = 2}^{+\infty} \| w_{k} - w_{k - 1}\|^{2} < +\infty.
    \end{equation*}
    Consequently, by Young's inequality,
    \[
        \sum_{k = 2}^{+\infty} |\langle v_{k}, W_{z, k + 1} - W_{z, k}\rangle|
        \leq \frac{1}{2} \sum_{k = 2}^{+\infty} \|v_{k}\|^{2} + \frac{1}{2} \sum_{k = 2}^{+\infty} \|W_{z, k + 1} - W_{z, k}\|^{2} < +\infty.
    \]
    Going back to \eqref{eq:ergodic-iterates-5}, we conclude that
    \begin{equation}\label{eq:ergodic-iterates-5a}
        \lim_{k\to +\infty} \sum_{j = 2}^{k} \langle v_{j} - v_{j - 1}, W_{z, j}\rangle \quad \text{exists.}
    \end{equation}
    Summing \eqref{eq:ergodic-iterates-4} from $j = 2$ to $k$, dropping $-\cD_{z, k}$ and including the first summand separately, we obtain 
    \[
        \begin{aligned}
            \frac{1}{\chi_{k}}\sum_{j = 1}^{k} \varepsilon_{j} \langle x_{j} - z, g_{j}\rangle
            &\leq \frac{1}{\chi_{k}} \Biggl[ \varepsilon_{1} \langle x_{1} - z, g_{1}\rangle + \frac{\cD_{z, 1}}{(c - 1)\gamma} + \gamma \sum_{j = 2}^{k} \langle v_{j} - v_{j - 1}, W_{z, j}\rangle \Biggr] \\
            &\rph{\leq}{} + \frac{1}{\chi_{k}} \sum_{j = 2}^{k} \varepsilon_{j}\langle x_{j} - z, G(x_{j}) - G(w_{j - 1})\rangle.
        \end{aligned}
    \]
    By \eqref{eq:alg-facts-3}, the Lipschitz continuity of $G$, the boundedness of $(x_{k})_{k\geq 0}$ and \eqref{eq:lim-cD-summability-1}, we have
    \[
        \bigl|\langle x_{k} - z, G(x_{k}) - G(w_{k - 1})\rangle\bigr| \leq \gamma L_{G} \|x_{k} - z\| \|v_{k} - v_{k - 1}\| \to 0
    \]
    as $k\to +\infty$. Thus, by \eqref{eq:ergodic-iterates-5a} and the weighted Cesàro argument of Lemma \ref{lem:Cesaro-disc}, we get
    \begin{equation}\label{eq:ergodic-iterates-6}
        \limsup_{k\to +\infty} \frac{1}{\chi_{k}} \sum_{j = 1}^{k} \varepsilon_{j} \langle x_{j} - z, g_{j}\rangle \leq 0. 
    \end{equation}
    Now, let $(y, g) \in \graph(G + \hat{G})$. Monotonicity of $G + \hat{G}$ yields 
    \[
        \langle x_{j} - y, g\rangle \leq \langle x_{j} - y, g_{j}\rangle = \langle x_{j} - z, g_{j}\rangle + \langle z - y, g_{j}\rangle. 
    \]
    It follows that 
    \begin{equation*}
        \langle \bar{x}_{k} - y, g\rangle \leq \frac{1}{\chi_{k}} \sum_{j = 1}^{k} \varepsilon_{j} \langle x_{j} - z, g_{j}\rangle + \langle z - y, \bar{g}_{k} \rangle.
    \end{equation*}
    Passing to the limit along this common subsequence and using \eqref{eq:ergodic-iterates-6} yields 
    \begin{equation}\label{eq:ergodic-iterates-7}
        \langle x^{\diamond} - y, g\rangle \leq \langle z - y, g^{\diamond}\rangle.
    \end{equation} 
    The previous inequality holds for any $z\in \zer (F + \hat{F})$; in particular, since we already showed that $x^{\diamond}$ is feasible, it holds for $z = x^{\diamond}$, which gives 
    \[
        \langle x^{\diamond} - y, g^{\diamond} - g\rangle \geq 0
    \]
    for every $(y, g) \in \graph(G + \hat{G})$. Since $G + \hat{G}$ is maximally monotone, this gives $g^{\diamond} \in (G + \hat{G})(x^{\diamond})$. Now, choosing $(y, g) = (x^{\diamond}, g^{\diamond})$ in \eqref{eq:ergodic-iterates-7} gives
    \[
        0 \leq \langle z - x^{\diamond}, g^{\diamond} \rangle
    \]
    for every $z\in \zer (F + \hat{F})$, which finally shows that $x^{\diamond}$ is a solution to \eqref{eq:VI-problem-disc}. 
\end{proof}

When $\zer (F + \hat{F})$ is bounded, we can additionally produce a rate for the Minty gap associated to the outer level of \eqref{eq:VI-problem-disc}, as shown by the following proposition. 

\begin{proposition}\label{prop:Minty-disc}
    Define the \emph{Minty gap} function associated to the outer level of \eqref{eq:VI-problem-disc} by
    \[
        \Gamma^{G + \hat{G}, \zer (F + \hat{F})}(x) := \sup_{\substack{z\in \zer (F + \hat{F}) \\ g \in (G + \hat{G})(z)}} \langle x - z, g\rangle. 
    \]
    Let $(x_{k})_{k\geq 0}$ be the sequence generated by \ref{alg:VI-fast-rfb} and let $(\bar{x}_{k})_{k\geq 1}$ be the sequence defined in \eqref{eq:ergodic_iter}.  Assume that $F + \hat{F}$ satisfies Assumption \ref{ass:Attouch-Czarnecki-disc}, that $(x_{k})_{k\geq 0}$ is bounded, that $\hat{G}$ is bounded on $(x_{k})_{k\geq 1}$, and that $\zer (F + \hat{F})$ is bounded. Then, the following rates hold as $k\to +\infty$: 
    \[
        \bigl|\Gamma^{G + \hat{G}, \zer(F + \hat{F})}(\bar{x}_{k})\bigr| =
        \begin{dcases}
            \mathcal{O}\left(\frac{1}{k^{1 - \delta}}\right) &\text{if } 0 < \delta < 1, \\
            \mathcal{O}\left(\frac{1}{\ln k}\right) &\text{if } \delta = 1.
        \end{dcases}
    \]
\end{proposition}
\begin{proof}
    Let $z\in \zer(F + \hat{F})$ and $g\in G(z) + \hat{G}(z)$. Since $-F(z)\in \hat{F}(z)$ and $g - G(z)\in \hat{G}(z)$, we have, for every $k \geq 1$, 
    \[
        -\Phi_{k}(z) + \varepsilon_{k} g \in \Psi_{k}(z).
    \]
    Thus, by monotonicity of $\Psi_{k}$ and recalling that $\xi_{k}\in \Psi_{k}(x_{k})$, we obtain
    \begin{align*}
        \varepsilon_{k} \langle x_{k} - z, g\rangle
        &\leq \langle x_{k} - z, \xi_{k} + \Phi_{k}(z)\rangle \\
        &= \langle x_{k} - z, v_{k}\rangle - \langle x_{k} - z, \Phi_{k}(w_{k - 1}) - \Phi_{k}(z)\rangle.
    \end{align*}
    Just as we argued to deduce \eqref{eq:ergodic-iterates-8}, monotonicity of $\Phi_{k}$ yields for every $k\geq 2$
    \begin{equation*}
        - \langle x_{k} - z, \Phi_{k}(w_{k - 1}) - \Phi_{k}(z)\rangle \leq \gamma \langle v_{k} - v_{k - 1}, \Phi_{k}(w_{k - 1}) - \Phi_{k}(z)\rangle.
    \end{equation*}
    Consequently, setting $Q_{z, k} := \Phi_{k}(w_{k - 1}) - \Phi_{k}(z)$ for $k\geq 1$ and using Lemma \ref{lem:descent-cD}, we obtain for every $k\geq 2$
    \begin{equation}\label{eq:Minty-disc-1}
        \begin{split}
            (c - 1)\gamma\varepsilon_{k} \langle x_{k} - z, g\rangle
            &\leq (c - 1)\gamma \langle x_{k} - z, v_{k}\rangle + (c - 1)\gamma^{2} \langle v_{k} - v_{k - 1}, Q_{z, k}\rangle \\
            &\leq \cD_{z, k - 1} - \cD_{z, k} + (c - 1)\gamma^{2} \langle v_{k} - v_{k - 1}, Q_{z, k}\rangle.
        \end{split}
    \end{equation}
    The series $\sum_{k = 2}^{+\infty} \langle v_{k} - v_{k - 1}, Q_{z, k}\rangle$ converges by the same argument as in the proof of Proposition \ref{prop:ergodic-iterates-convergence}, replacing $W_{z, k}$ by $Q_{z, k}$. We only need to check that $(\| Q_{z, k + 1} - Q_{z, k}\|^{2})_{k\geq 1}$ is summable. Indeed, by the Lipschitz continuity of $F$ and $G$, we have
    \begin{equation}\label{eq:Minty-disc-2}
        \begin{split}
            \|Q_{z, k + 1} - Q_{z, k}\|^{2}
            &= \bigl\| \Phi_{k + 1}(w_{k}) - \Phi_{k + 1}(w_{k - 1}) + (\varepsilon_{k + 1} - \varepsilon_{k})(G(w_{k - 1}) - G(z))\bigr\|^{2} \\
            &\leq 2(L_{F} + \varepsilon_{k + 1}L_{G})^{2} \|w_{k} - w_{k - 1}\|^{2} + 2 L_{G}^{2}(\varepsilon_{k} - \varepsilon_{k + 1})^{2} \|w_{k - 1} - z\|^{2}.
        \end{split}
    \end{equation}
    The last line is summable on account of the summability of $(\| w_{k} - w_{k - 1}\|^{2})_{k\geq 1}$ (recall \eqref{eq:ergodic-iterates-9}) and of $((\varepsilon_{k} - \varepsilon_{k + 1})^{2})_{k\geq 1}$. Combining this with $\|Q_{z, k}\| \leq (L_{F} + \varepsilon_{k} L_{G}) \| w_{k - 1} - z\|$, we obtain  
    \begin{equation*}
        \sup_{\substack{k\geq 2 \\ z\in \zer (F + \hat{F})}}\|Q_{z, k}\| < +\infty \quad \text{and} \quad \sup_{z\in \zer (F + \hat{F})} \sum_{k = 2}^{+\infty} \| Q_{z, k + 1} - Q_{z, k}\|^{2} < +\infty
    \end{equation*}
    whenever $\zer (F + \hat{F})$ is bounded. Consequently, using a summation by parts argument like the one in \eqref{eq:ergodic-iterates-5}, together with \eqref{eq:lim-cD-summability-2}, we have
    \begin{equation}\label{eq:Minty-disc-3}
        \sup_{\substack{k\geq 2 \\ z\in \zer(F + \hat{F})}} \left| \sum_{j = 2}^{k} \langle v_{j} - v_{j - 1}, Q_{z, j}\rangle \right| < +\infty.
    \end{equation}
    Finally, summing \eqref{eq:Minty-disc-1} from $j = 2$ to $k$, dropping the nonpositive term $-\cD_{z, k}$, adding $(c - 1)\gamma\varepsilon_{1} \langle x_{1} - z, g\rangle$ and dividing by $(c - 1)\gamma\chi_{k}$, we obtain
    \begin{equation*}
        \langle \bar{x}_{k} - z, g\rangle \leq \frac{1}{\chi_{k}} \left[ \varepsilon_{1} \langle x_{1} - z, g\rangle + \frac{\cD_{z, 1}}{(c - 1)\gamma} + \gamma \sum_{j = 2}^{k} \langle v_{j} - v_{j - 1}, Q_{z, j}\rangle \right].
    \end{equation*}
    Since $\zer(F + \hat{F})$ is bounded, we have $\sup_{z\in \zer(F + \hat{F})} \cD_{z, 1} < +\infty$. Furthermore, by monotonicity of $G + \hat{G}$, we have $\langle x_{1} - z, g\rangle \leq \langle x_{1} - z, g_{1}\rangle$. Combining this with \eqref{eq:Minty-disc-3} and taking the supremum over $z\in \zer (F + \hat{F})$ and $g\in (G + \hat{G})(z)$ in the previous inequality yields
    \begin{equation}\label{eq:Minty-disc-4}
        \Gamma^{G + \hat{G}, \zer(F + \hat{F})}(\bar{x}_{k}) \leq \frac{C_{4}}{\chi_{k}} 
    \end{equation}
    for some constant $C_{4} \geq 0$ independent of $k$ and $z\in \zer(F + \hat{F})$. For the lower bound, let $x^{*}$ be an optimal solution to \eqref{eq:VI-problem-disc} and take $g^{*}\in (G + \hat{G})(x^{*})$ such that $p^{*} := -g^{*}\in N_{\zer(F + \hat{F})}(x^{*})$. Recalling that $z_{k} = x^{*} + \rho(x_{k} - x^{*})$ and that $2p^{*}\in N_{\zer(F + \hat{F})}(x^{*})$, by part (vi) of Lemma \ref{lem:assumptions-disc}, we have
    \[
        \bigl\langle x_{k} - x^{*}, F(z_{k}) + \xi_{\hat{F}, k} - 2\varepsilon_{k} p^{*}\bigr\rangle \geq -\frac{1}{\rho} \varphi_{x^{*}, 2p^{*}}(\varepsilon_{k}).
    \]
    On the other hand, by monotonicity of $G$ and $\hat{G}$, we have
    \[
        \bigl\langle x_{k} - x^{*}, G(z_{k}) + \xi_{\hat{G}, k} + p^{*}\bigr\rangle \geq 0.
    \]
    Multiplying the latter inequality by $\varepsilon_{k}$ and adding it to the former, and then proceeding as in \eqref{eq:descent-cL-2}, we obtain for $k\geq 2$
    \begin{align}
        -\varepsilon_{k} \langle x_{k} - x^{*}, g^{*}\rangle
        &= \varepsilon_{k} \langle x_{k} - x^{*}, p^{*}\rangle \nonumber\\
        &\leq \langle x_{k} - x^{*}, \Phi_{k}(z_{k}) + \xi_{k}\rangle + \frac{1}{\rho} \varphi_{x^{*}, 2p^{*}}(\varepsilon_{k}) \nonumber\\
        &= \langle x_{k} - x^{*}, v_{k}\rangle - \langle x_{k} - x^{*}, Q_{z_{k}, k}\rangle + \frac{1}{\rho} \varphi_{x^{*}, 2p^{*}}(\varepsilon_{k}) \nonumber\\
        &\leq \langle x_{k} - x^{*}, v_{k}\rangle + \frac{\gamma}{1 - \rho} \langle v_{k} - v_{k - 1}, Q_{z_{k}, k}\rangle + \frac{1}{\rho} \varphi_{x^{*}, 2p^{*}}(\varepsilon_{k}). \label{eq:Minty-disc-5}
    \end{align}
    Notice that $Q_{y, k}$ is actually well-defined for every $y\in \cH$. Since $(w_{k})_{k\geq 0}$ and $(z_{k})_{k\geq 1}$ are bounded and the operators $\Phi_{k}$ are uniformly Lipschitz continuous, $(Q_{z_{k}, k})_{k\geq 2}$ is bounded. Repeating \eqref{eq:Minty-disc-2}, we get 
    \begin{align*}
        \|Q_{z_{k + 1}, k + 1} - Q_{z_{k}, k}\| &\leq \| Q_{z_{k + 1}, k + 1} - Q_{z_{k + 1}, k}\| + \| Q_{z_{k + 1}, k} - Q_{z_{k}, k}\| \\
        &\leq (L_{F} + \varepsilon_{k + 1}L_{G}) \| w_{k} - w_{k - 1}\| + L_{G} (\varepsilon_{k} - \varepsilon_{k + 1}) \| w_{k - 1} - z_{k + 1}\| \\
        &\rph{\leq}{} + (L_{F} + \varepsilon_{k} L_{G}) \| z_{k + 1} - z_{k}\|.
    \end{align*}
    Since $z_{k + 1} - z_{k} = \rho(u_{k + 1} - \gamma v_{k + 1})$ (recall \eqref{eq:descent-cL-11}), according to \eqref{eq:lim-cD-summability-2}, we have $\sum_{k = 1}^{+\infty} \|z_{k + 1} - z_{k}\|^{2} < +\infty$. Thus, as before, we obtain
    \[
        \sum_{k = 2}^{+\infty} \|Q_{z_{k + 1}, k + 1} - Q_{z_{k}, k}\|^{2} < +\infty,
    \]
    so that another application of the summation by parts argument in \eqref{eq:ergodic-iterates-5} yields the existence of
    \[
        \lim_{k\to +\infty} \sum_{j = 2}^{k} \langle v_{j} - v_{j - 1}, Q_{z_{j}, j}\rangle.
    \]
    Consequently, summing \eqref{eq:Minty-disc-5} from $j = 2$ to $k$, using the preceding limit, \eqref{eq:lim-cD-1} and Assumption \ref{ass:Attouch-Czarnecki-disc}, and absorbing the term for $j = 1$ into $C_{5}$, we obtain
    \[
        -\sum_{j = 1}^{k} \varepsilon_{j} \langle x_{j} - x^{*}, g^{*}\rangle \leq C_{5}
    \]
    for some constant $C_{5} \geq 0$ independent of $k$ and $z\in \zer(F + \hat{F})$. Hence, by definition of the Minty gap function,
    \[
        \Gamma^{G + \hat{G}, \zer(F + \hat{F})}(\bar{x}_{k}) \geq \langle \bar{x}_{k} - x^{*}, g^{*}\rangle \geq -\frac{C_{5}}{\chi_{k}}.
    \]
    The stated convergence rates follow after noticing that 
    \[
        \chi_{k} \asymp
        \begin{dcases}
            k^{1 - \delta} & \text{if } 0 < \delta < 1, \\
            \ln k & \text{if } \delta = 1
        \end{dcases}
    \]
    as $k\to +\infty$. 
\end{proof}

We collect our previous statements in the following theorem. 
\begin{theorem}\label{thm:rates-disc}
    Let $(x_{k})_{k\geq 0}$ be the sequence generated by \ref{alg:VI-fast-rfb}. Assume that $F + \hat{F}$ satisfies Assumption \ref{ass:Attouch-Czarnecki-disc}, that $(x_{k})_{k\geq 0}$ is bounded (which in particular happens when $\gamma L_{F} < \frac{1}{6}$, according to Proposition \ref{prop:boundedness-iterates}), and that $\hat{G}$ is bounded on $(x_{k})_{k\geq 1}$. Then, 
    \[
        \dist(0, F(x_{k}) + \hat{F}(x_{k})) \leq \| f_{k}\| = 
        \begin{dcases}
            \mathcal{O}\left(\frac{1}{k^{\delta}}\right) & \text{if } 0 < \delta < 1, \\
            \mathcal{O}\left(\frac{\sqrt{\ln k}}{k}\right) & \text{if } \delta = 1
        \end{dcases}
    \]
    as $k\to +\infty$. Moreover, the ergodic sequence $(\bar{x}_{k})_{k\geq 1}$ defined in \eqref{eq:ergodic_iter} converges weakly to a solution to \eqref{eq:VI-problem-disc}. Furthermore, if $\zer (F + \hat{F})$ is bounded, then we have the following convergence rates for the outer Minty gap along the ergodic sequence: 
    \[
        \bigl| \Gamma^{G + \hat{G}, \zer(F + \hat{F})}(\bar{x}_{k}) \bigr| =
        \begin{dcases}
            \mathcal{O} \left(\frac{1}{k^{1 - \delta}}\right) & \text{if } 0 < \delta < 1, \\
            \mathcal{O} \left(\frac{1}{\ln k}\right) & \text{if } \delta = 1
        \end{dcases}
    \]
    as $k\to +\infty$.
\end{theorem}
\begin{proof}
    As claimed in the statement, the boundedness of $(x_{k})_{k\geq 0}$ follows, in particular, when $\gamma L_{F} < \frac{1}{6}$, according to Proposition \ref{prop:boundedness-iterates}. The rest of the statements follow in the general regime $\gamma L_{F} < \frac{1}{2}$, provided we assume $(x_{k})_{k\geq 0}$ to be bounded. The rate for $\| f_{k}\|$ is obtained in Proposition \ref{prop:rate-inner-discrete}. The weak convergence of $(\bar{x}_{k})_{k\geq 1}$ is obtained in Proposition \ref{prop:ergodic-iterates-convergence}, and the rate for the Minty gap is shown in Proposition \ref{prop:Minty-disc}. 
\end{proof}


\section{A bilevel structured optimization problem}\label{sec:structured}
We now illustrate how \eqref{eq:VI-problem-disc} encompasses bilevel optimization problems in which both the inner and outer levels are structured convex minimization problems. Let $\cX$ and $\cY$ be two additional real Hilbert spaces, and let $A : \cH \to \cX$ and $B : \cH \to \cY$ be bounded linear operators. Consider the bilevel optimization problem
\begin{equation}\label{eq:structured-bilevel}
    \begin{aligned}
        &\text{minimize} && \sG(x) := g(x) + \hat{g}_{1}(Bx) + \hat{g}_{2}(x) \\
        &\text{subject to} && x \in S := \argmin_{y\in\cH} \bigl\{ \sF(y) := f(y) + \hat{f}_{1}(Ay) + \hat{f}_{2}(y)\bigr\}
    \end{aligned}
\end{equation}
Here, $f, g : \cH \to \R$ are convex and Fréchet differentiable functions with $L_{\nabla f}$- and $L_{\nabla g}$-Lipschitz continuous gradients, respectively, and $\hat{f}_{1} : \cX \to \overline{\R}$, $\hat{g}_{1} : \cY \to \overline{\R}$ and $\hat{f}_{2}, \hat{g}_{2} : \cH \to \overline{\R}$ are proper, convex and lower semicontinuous functions. We assume that $S$ is nonempty and that \eqref{eq:structured-bilevel} admits an optimal solution, with both optimal values being finite. For later use, we also introduce the functions $\widetilde{\sF} : \cH \times \cX \to \overline{\R}$ and $\widetilde{\sG} : \cH \times \cY \to \overline{\R}$ defined by
\[
    \widetilde{\sF}(x,u) := f(x) + \hat{f}_{1}(u) + \hat{f}_{2}(x)
    \quad \text{and} \quad
    \widetilde{\sG}(x,v) := g(x) + \hat{g}_{1}(v) + \hat{g}_{2}(x),
\]
so that $\sF(x) = \widetilde{\sF}(x,Ax)$ and $\sG(x) = \widetilde{\sG}(x,Bx)$ for every $x\in\cH$.

\subsection{Problem reformulation and algorithm}
The following proposition shows how \eqref{eq:structured-bilevel} can be equivalently reformulated, under suitable qualification conditions, as a problem of the form \eqref{eq:VI-problem-disc} in a product space.

\begin{proposition}\label{prop:structured-reformulation}
    Let $\bH := \cH \times \cX \times \cY$ and consider the operators $\bF, \bG : \bH \to \bH$ and $\bhF, \bhG : \bH \to 2^{\bH}$ defined, for every $\bz = (x,\lambda,\mu) \in \bH$, by
    \begin{equation}\label{eq:structured-operators}
        \begin{aligned}
            \bF(\bz) &:=
            \begin{bmatrix}
                \nabla f(x) + A^{*}\lambda \\
                -Ax \\
                0
            \end{bmatrix},
            &\bhF(\bz) &:=
            \begin{bmatrix}
                \partial\hat{f}_{2}(x) \\
                \partial\hat{f}_{1}^{*}(\lambda) \\
                \{0\}
            \end{bmatrix}, \\[1ex]
            \bG(\bz) &:=
            \begin{bmatrix}
                \nabla g(x) + B^{*}\mu \\
                0 \\
                -Bx
            \end{bmatrix},
            &\bhG(\bz) &:=
            \begin{bmatrix}
                \partial\hat{g}_{2}(x) \\
                \{0\} \\
                \partial\hat{g}_{1}^{*}(\mu)
            \end{bmatrix}.
        \end{aligned}
    \end{equation}
    Then, $\bF$ and $\bG$ are monotone and Lipschitz continuous with Lipschitz constants $L_{\bF} = L_{\nabla f} + \|A\|$ and $L_{\bG} = L_{\nabla g} + \|B\|$, respectively, and $\bhF$ and $\bhG$ are maximally monotone. Furthermore, the following statements hold:
    \begin{enumerate}[\rm (i)]
        \item If $\bz^{*} = (x^{*},\lambda^{*},\mu^{*})$ is a solution to
        \begin{equation}\label{eq:structured-VI}
            \operatorname{VI}\bigl(\bG + \bhG, \zer(\bF + \bhF)\bigr),
        \end{equation}
        then $x^{*}$ is an optimal solution to \eqref{eq:structured-bilevel}.
        \item Conversely, let $x^{*}$ be an optimal solution to \eqref{eq:structured-bilevel} and assume that
        \begin{equation}\label{eq:structured-qualification}
            \begin{aligned}
                \partial\sF(x^{*})
                &= \nabla f(x^{*}) + A^{*}\partial\hat{f}_{1}(Ax^{*}) + \partial\hat{f}_{2}(x^{*}), \\
                \partial(\sG + \iota_{S})(x^{*})
                &= \nabla g(x^{*}) + B^{*}\partial\hat{g}_{1}(Bx^{*}) + \partial\hat{g}_{2}(x^{*}) + N_{S}(x^{*}).
            \end{aligned}
        \end{equation}
        Then, there exist Lagrange multipliers $\lambda^{*}\in\cX$ and $\mu^{*}\in\cY$ such that $\bz^{*} = (x^{*},\lambda^{*},\mu^{*})$ is a solution to \eqref{eq:structured-VI}.
    \end{enumerate}
\end{proposition}
\begin{proof}
    The monotonicity and Lipschitz continuity of $\bF$ and $\bG$ follow from the corresponding properties of $\nabla f$ and $\nabla g$, together with the fact that the linear operators
    \[
        (x,\lambda,\mu) \mapsto (A^{*}\lambda,-Ax,0)
        \quad \text{and} \quad
        (x,\lambda,\mu) \mapsto (B^{*}\mu,0,-Bx)
    \]
    are skew-adjoint and have norms $\|A\|$ and $\|B\|$, respectively. On the other hand, $\bhF$ and $\bhG$ are maximally monotone as Cartesian products of maximally monotone operators.

    (i) Let $\bz^{*} = (x^{*},\lambda^{*},\mu^{*})$ be a solution to \eqref{eq:structured-VI} and write $K := \zer(\bF + \bhF)$. Since $\bz^{*}\in K$, we have
    \begin{equation}\label{eq:structured-inner-optimality}
        -\nabla f(x^{*}) - A^{*}\lambda^{*} \in \partial\hat{f}_{2}(x^{*})
        \quad \text{and} \quad
        \lambda^{*} \in \partial\hat{f}_{1}(Ax^{*}),
    \end{equation}
    where we have used the equivalence $Ax^{*}\in\partial\hat{f}_{1}^{*}(\lambda^{*})$ if and only if $\lambda^{*}\in\partial\hat{f}_{1}(Ax^{*})$. Consequently, for every $x\in\cH$, the subgradient inequality yields
    \begin{align}
        f(x) + \hat{f}_{2}(x) - f(x^{*}) - \hat{f}_{2}(x^{*})
        &\geq -\langle Ax - Ax^{*},\lambda^{*}\rangle, \label{eq:structured-inner-1}\\
        \hat{f}_{1}(Ax) - \hat{f}_{1}(Ax^{*})
        &\geq \langle Ax - Ax^{*},\lambda^{*}\rangle. \label{eq:structured-inner-2}
    \end{align}
    Adding the previous two inequalities gives $\sF(x) \geq \sF(x^{*})$ for every $x\in\cH$, hence $x^{*}\in S$. We next claim that
    \begin{equation}\label{eq:structured-zero-set}
        (x,\lambda^{*},\mu) \in K
        \quad \forall x\in S,\ \forall\mu\in\cY.
    \end{equation}
    Indeed, let $x\in S$. Since $\sF(x) = \sF(x^{*})$, both \eqref{eq:structured-inner-1} and \eqref{eq:structured-inner-2} hold with equality. Thus,
    \[
        -A^{*}\lambda^{*} \in \partial(f + \hat{f}_{2})(x)
        \quad \text{and} \quad
        \lambda^{*} \in \partial\hat{f}_{1}(Ax).
    \]
    Recalling that $\partial(f + \hat{f}_{2}) = \nabla f + \partial\hat{f}_{2}$, and that neither $\bF$ nor $\bhF$ depends on the third component of its argument, we obtain \eqref{eq:structured-zero-set}. Now, since $\bz^{*}$ is a solution to \eqref{eq:structured-VI}, there exist $\xi_{\hat{g}_{2}}^{*}\in\partial\hat{g}_{2}(x^{*})$ and $\xi_{\hat{g}_{1}^{*}}^{*}\in\partial\hat{g}_{1}^{*}(\mu^{*})$ such that, for every $\bz = (x,\lambda,\mu)\in K$,
    \begin{equation}\label{eq:structured-outer-VI}
        \langle x - x^{*},\nabla g(x^{*}) + B^{*}\mu^{*} + \xi_{\hat{g}_{2}}^{*}\rangle
        + \langle\mu - \mu^{*},\xi_{\hat{g}_{1}^{*}}^{*} - Bx^{*}\rangle \geq 0.
    \end{equation}
    Taking $\bz = (x^{*},\lambda^{*},\mu)$ with arbitrary $\mu\in\cY$ gives
    \[
        \xi_{\hat{g}_{1}^{*}}^{*} = Bx^{*}
        \quad \text{and hence} \quad
        \mu^{*} \in \partial\hat{g}_{1}(Bx^{*}).
    \]
    Therefore, in light of \eqref{eq:structured-zero-set}, \eqref{eq:structured-outer-VI} reduces to
    \begin{equation}\label{eq:structured-outer-optimality}
        \langle x - x^{*},\nabla g(x^{*}) + B^{*}\mu^{*} + \xi_{\hat{g}_{2}}^{*}\rangle \geq 0
        \quad \forall x\in S.
    \end{equation}
    By convexity, for every $x\in S$ we conclude that
    \[
        \sG(x) - \sG(x^{*})
        \geq \langle x - x^{*},\nabla g(x^{*}) + B^{*}\mu^{*} + \xi_{\hat{g}_{2}}^{*}\rangle \geq 0,
    \]
    which shows that $x^{*}$ is an optimal solution to \eqref{eq:structured-bilevel}.

    (ii) Conversely, let $x^{*}$ be an optimal solution to \eqref{eq:structured-bilevel}. Since $x^{*}\in S$, we have
    \[
        0 \in \partial\sF(x^{*})
        \quad \text{and} \quad
        0 \in \partial(\sG + \iota_{S})(x^{*}).
    \]
    By \eqref{eq:structured-qualification}, there exist $\lambda^{*}\in\partial\hat{f}_{1}(Ax^{*})$, $\mu^{*}\in\partial\hat{g}_{1}(Bx^{*})$ and $\xi_{\hat{g}_{2}}^{*}\in\partial\hat{g}_{2}(x^{*})$ such that
    \begin{align*}
        0 &\in \nabla f(x^{*}) + A^{*}\lambda^{*} + \partial\hat{f}_{2}(x^{*}), \\
        0 &\in \nabla g(x^{*}) + B^{*}\mu^{*} + \xi_{\hat{g}_{2}}^{*} + N_{S}(x^{*}).
    \end{align*}
    The first inclusion implies that $\bz^{*} = (x^{*},\lambda^{*},\mu^{*}) \in K$. Furthermore, as shown in part (i), for every $\bz = (x,\lambda,\mu)\in K$ we have $x\in S$. Thus, the second inclusion gives
    \[
        \langle x - x^{*},\nabla g(x^{*}) + B^{*}\mu^{*} + \xi_{\hat{g}_{2}}^{*}\rangle \geq 0
        \quad \forall \bz = (x,\lambda,\mu)\in K.
    \]
    Since $Bx^{*}\in\partial\hat{g}_{1}^{*}(\mu^{*})$, this is precisely \eqref{eq:structured-outer-VI} with $\xi_{\hat{g}_{1}^{*}}^{*} = Bx^{*}$, which concludes the proof.
\end{proof}

\begin{remark}
    The qualification conditions in \eqref{eq:structured-qualification} hold, for instance, if
    \[
        \begin{aligned}
            0 &\in \operatorname{sqri}\bigl(\dom\hat{f}_{1} - A(\dom\hat{f}_{2})\bigr),\\
            (0,0) &\in \operatorname{sqri}\bigl((\dom\hat{g}_{1} \times \dom\hat{g}_{2}) - \{(Bx,x) : x\in S\}\bigr),
        \end{aligned}
    \]
    where $\operatorname{sqri}$ denotes the strong quasi-relative interior of a convex set. In particular, these conditions are automatically satisfied whenever $\hat{f}_{1}$, $\hat{g}_{1}$ and $\hat{g}_{2}$ have full domain.
\end{remark}

We now apply Algorithm \ref{alg:VI-fast-rfb-intro} (i.e., \ref{alg:VI-fast-rfb}) to \eqref{eq:structured-VI}. To this end, for every $k\geq 1$, set
\[
    \bPhi_{k} := \bF + \varepsilon_{k}\bG
    \quad \text{and} \quad
    \bPsi_{k} := \bhF + \varepsilon_{k}\bhG.
\]
By \eqref{eq:structured-operators}, for every $\bz = (x,\lambda,\mu)\in\bH$, we have
\begin{equation}\label{eq:structured-regularized-operators}
    \begin{aligned}
        \bPhi_{k}(\bz) &=
        \begin{bmatrix}
            \nabla f(x) + A^{*}\lambda + \varepsilon_{k}(\nabla g(x) + B^{*}\mu) \\
            -Ax \\
            -\varepsilon_{k}Bx
        \end{bmatrix}, \\
        \bPsi_{k}(\bz) &=
        \begin{bmatrix}
            \partial\hat{f}_{2}(x) + \varepsilon_{k}\partial\hat{g}_{2}(x) \\
            \partial\hat{f}_{1}^{*}(\lambda) \\
            \varepsilon_{k}\partial\hat{g}_{1}^{*}(\mu)
        \end{bmatrix}.
    \end{aligned}
\end{equation}
Assume, in addition, that
\begin{equation}\label{eq:structured-qualification-prox}
    0 \in \operatorname{sqri}\bigl(\dom\hat{f}_{2} - \dom\hat{g}_{2}\bigr),
\end{equation}
so that, for every $k\geq 1$,
\[
    \partial(\hat{f}_{2} + \varepsilon_{k}\hat{g}_{2})
    = \partial\hat{f}_{2} + \varepsilon_{k}\partial\hat{g}_{2}.
\]
Consequently, $\bPsi_{k}$ is maximally monotone and, for every $\gamma > 0$ and every $\bz = (x,\lambda,\mu)\in\bH$, its resolvent is given by
\begin{equation}\label{eq:structured-resolvent}
    J_{\gamma\bPsi_{k}}(\bz) =
    \begin{bmatrix}
        \prox_{\gamma(\hat{f}_{2} + \varepsilon_{k}\hat{g}_{2})}(x) \\
        \prox_{\gamma\hat{f}_{1}^{*}}(\lambda) \\
        \prox_{\gamma\varepsilon_{k}\hat{g}_{1}^{*}}(\mu)
    \end{bmatrix}.
\end{equation}
Writing
\[
    \bz_{k} = (x_{k},\lambda_{k},\mu_{k}), \quad
    \by_{k} = (y_{k}^{x},y_{k}^{\lambda},y_{k}^{\mu})
    \quad \text{and} \quad
    \bw_{k} = (w_{k}^{x},w_{k}^{\lambda},w_{k}^{\mu}),
\]
and recalling \eqref{eq:structured-regularized-operators} and \eqref{eq:structured-resolvent}, Algorithm \ref{alg:VI-fast-rfb-intro} applied to \eqref{eq:structured-VI} takes the following form.

\begin{algorithm}[t]
    \caption{Regularized Fast Reflected Forward-Backward for structured bilevel optimization}
    \label{alg:structured-reg-fast-rfb}
    \begin{algorithmic}[1]
        \Require Initial points $\bz_{0}, \by_{0}, \bw_{0} \in \bH$, $\bz_{1} = J_{\gamma\bPsi_{1}}(\by_{0} - \gamma\bPhi_{1}(\bw_{0}))$, parameters $\alpha > 2$, $1 < c < \alpha - 1$, stepsize $0 < \gamma(L_{\nabla f} + \|A\|) < \frac{1}{2}$, regularization parameter $\varepsilon_{k} = \frac{a}{(k + b)^{\delta}}$, $a > 0$, $b\in\N$, $b\geq 1$, $0 < \delta \leq 1$.
        \For{$k = 1,2,\dots$}
            \State $\by_{k} \gets \bz_{k} + \left(1 - \frac{\alpha}{k + \alpha}\right)(\bz_{k} - \bz_{k - 1}) + \left(1 - \frac{c}{k + \alpha}\right)(\by_{k - 1} - \bz_{k})$
            \State $\bw_{k} \gets \bz_{k} + (\by_{k} - \by_{k - 1})$
            \State $x_{k + 1} \gets \prox_{\gamma(\hat{f}_{2} + \varepsilon_{k + 1}\hat{g}_{2})}\bigl(y_{k}^{x} - \gamma(\nabla f(w_{k}^{x}) + A^{*}w_{k}^{\lambda} + \varepsilon_{k + 1}(\nabla g(w_{k}^{x}) + B^{*}w_{k}^{\mu}))\bigr)$
            \State $\lambda_{k + 1} \gets \prox_{\gamma\hat{f}_{1}^{*}}(y_{k}^{\lambda} + \gamma Aw_{k}^{x})$
            \State $\mu_{k + 1} \gets \prox_{\gamma\varepsilon_{k + 1}\hat{g}_{1}^{*}}(y_{k}^{\mu} + \gamma\varepsilon_{k + 1}Bw_{k}^{x})$
            \State $\bz_{k + 1} \gets (x_{k + 1},\lambda_{k + 1},\mu_{k + 1})$
        \EndFor
    \end{algorithmic}
\end{algorithm}

\subsection{Convergence statements}
We first specify the subgradients that enter the convergence rates. For every $k\geq 1$, write, according to \eqref{eq:alg-facts-1}, \eqref{eq:def-xi} and \eqref{eq:structured-regularized-operators},
\begin{equation}\label{eq:structured-subgradients}
    \bm{\xi}_{k} := \frac{1}{\gamma}(\by_{k - 1} - \bz_{k}) - \bPhi_{k}(\bw_{k - 1})
    = \begin{bmatrix}
        \xi_{\hat{f}_{2}, k} \\
        u_{k} \\
        0
    \end{bmatrix}
    + \varepsilon_{k}\begin{bmatrix}
        \xi_{\hat{g}_{2}, k} \\
        0 \\
        v_{k}
    \end{bmatrix},
\end{equation}
where
\[
    \begin{aligned}
        \xi_{\hat{f}_{2}, k} &\in \partial\hat{f}_{2}(x_{k}), & u_{k} &\in \partial\hat{f}_{1}^{*}(\lambda_{k}), \\
        \xi_{\hat{g}_{2}, k} &\in \partial\hat{g}_{2}(x_{k}), & v_{k} &\in \partial\hat{g}_{1}^{*}(\mu_{k}).
    \end{aligned}
\]
In particular, $\lambda_{k}\in\partial\hat{f}_{1}(u_{k})$ and $\mu_{k}\in\partial\hat{g}_{1}(v_{k})$. In what follows, we use $\bm{u}_{k}$ and $\bm{v}_{k}$ for the auxiliary quantities of the abstract convergence analysis in $\bH$, to distinguish them from $u_{k}\in\cX$ and $v_{k}\in\cY$.

\begin{theorem}\label{thm:structured-convergence}
    Let $(\bz_{k})_{k\geq 0}$, with $\bz_{k} = (x_{k},\lambda_{k},\mu_{k})$, be the sequence generated by Algorithm \ref{alg:structured-reg-fast-rfb} and let $\bz^{*} = (x^{*},\lambda^{*},\mu^{*})$ be a solution to \eqref{eq:structured-VI}. Assume that $\bF + \bhF$ satisfies Assumption \ref{ass:Attouch-Czarnecki-disc}, that $(\bz_{k})_{k\geq 0}$ is bounded (which in particular happens when $\gamma L_{\bF} < \frac{1}{6}$, according to Proposition \ref{prop:boundedness-iterates}), and that $\bhG$ is bounded on $(\bz_{k})_{k\geq 1}$ (which holds, for example, if $\partial \hat{g}_{2}$ and $\partial \hat{g}_{1}^{*}$ are bounded on $(x_{k})_{k\geq 1}$ and $(\mu_{k})_{k\geq 1}$, respectively). Then, the following statements hold:
    \begin{enumerate}[\rm (i)]
        \item For the inner level, we have
        \begin{equation}\label{eq:structured-inner-rates}
            \begin{aligned}
                &\rph{=}\|\nabla f(x_{k}) + A^{*}\lambda_{k} + \xi_{\hat{f}_{2}, k}\|
                + \|u_{k} - Ax_{k}\| + \bigl|\widetilde{\sF}(x_{k},u_{k}) - \sF(x^{*})\bigr| \\
                &=
                \begin{dcases}
                    \mathcal{O}\left(\frac{1}{k^{\delta}}\right) & \text{if } 0 < \delta < 1, \\
                    \mathcal{O}\left(\frac{\sqrt{\ln k}}{k}\right) & \text{if } \delta = 1
                \end{dcases}
            \end{aligned}
        \end{equation}
        as $k\to +\infty$. Furthermore, if $(\dist(0,\partial\hat{f}_{1}(Ax_{k})))_{k\geq 1}$ is bounded, then
        \[
            0 \leq \sF(x_{k}) - \sF(x^{*}) =
            \begin{dcases}
                \mathcal{O}\left(\frac{1}{k^{\delta}}\right) & \text{if } 0 < \delta < 1, \\
                \mathcal{O}\left(\frac{\sqrt{\ln k}}{k}\right) & \text{if } \delta = 1
            \end{dcases}
        \]
        as $k\to +\infty$;
        \item For the outer level, set
        \[
            \bar{x}_{k} := \frac{1}{\chi_{k}}\sum_{j = 1}^{k}\varepsilon_{j}x_{j},
            \quad \bar{v}_{k} := \frac{1}{\chi_{k}}\sum_{j = 1}^{k}\varepsilon_{j}v_{j},
            \quad \text{where} \quad \chi_{k} := \sum_{j = 1}^{k}\varepsilon_{j}.
        \]
        Then, $(\bar{x}_{k})_{k\geq 1}$ converges weakly to an optimal solution to \eqref{eq:structured-bilevel}. Moreover,
        \begin{equation}\label{eq:structured-outer-rates}
            \|\bar{v}_{k} - B\bar{x}_{k}\| + \bigl|\widetilde{\sG}(\bar{x}_{k},\bar{v}_{k}) - \sG(x^{*})\bigr| =
            \begin{dcases}
                \mathcal{O}\left(\frac{1}{k^{1 - \delta}}\right) & \text{if } 0 < \delta < 1, \\
                \mathcal{O}\left(\frac{1}{\ln k}\right) & \text{if } \delta = 1
            \end{dcases}
        \end{equation}
        as $k\to +\infty$. Furthermore, if $(\dist(0,\partial\hat{g}_{1}(B\bar{x}_{k})))_{k\geq 1}$ is bounded, then
        \[
            \bigl|\sG(\bar{x}_{k}) - \sG(x^{*})\bigr| =
            \begin{dcases}
                \mathcal{O}\left(\frac{1}{k^{1 - \delta}}\right) & \text{if } 0 < \delta < 1, \\
                \mathcal{O}\left(\frac{1}{\ln k}\right) & \text{if } \delta = 1
            \end{dcases}
        \]
        as $k\to +\infty$.
    \end{enumerate}
\end{theorem}
\begin{proof}
    (i) Set $p_{k} := \nabla f(x_{k}) + A^{*}\lambda_{k} + \xi_{\hat{f}_{2}, k}$ and $e_{k} := u_{k} - Ax_{k}$. By \eqref{eq:structured-operators} and \eqref{eq:structured-subgradients}, the inner residual in \eqref{eq:def-xi} is $\bm{f}_{k} = (p_{k},e_{k},0)$. Hence, by Proposition \ref{prop:rate-inner-discrete},
    \[
        \|p_{k}\| + \|e_{k}\| \leq \sqrt{2}\|\bm{f}_{k}\| =
        \begin{dcases}
            \mathcal{O}\left(\frac{1}{k^{\delta}}\right) & \text{if } 0 < \delta < 1, \\
            \mathcal{O}\left(\frac{\sqrt{\ln k}}{k}\right) & \text{if } \delta = 1
        \end{dcases}
    \]
    as $k\to +\infty$. In particular, $\|p_{k}\|$ and $\|e_{k}\|$ bound $\dist(0,\nabla f(x_{k}) + A^{*}\lambda_{k} + \partial\hat{f}_{2}(x_{k}))$ and $\dist(0,\partial\hat{f}_{1}^{*}(\lambda_{k}) - Ax_{k})$, respectively. Since $\lambda_{k}\in\partial\hat{f}_{1}(u_{k})$, the subgradient inequality gives
    \begin{align*}
        \widetilde{\sF}(x_{k},u_{k}) - \sF(x^{*})
        &\leq \langle x_{k} - x^{*},\nabla f(x_{k}) + \xi_{\hat{f}_{2}, k}\rangle
        + \langle u_{k} - Ax^{*},\lambda_{k}\rangle \\
        &= \langle x_{k} - x^{*},p_{k}\rangle + \langle e_{k},\lambda_{k}\rangle.
    \end{align*}
    On the other hand, by \eqref{eq:structured-inner-optimality},
    \begin{equation}\label{eq:structured-inner-lower}
        \widetilde{\sF}(x_{k},u_{k}) - \sF(x^{*})
        \geq -\langle Ax_{k} - Ax^{*},\lambda^{*}\rangle + \langle u_{k} - Ax^{*},\lambda^{*}\rangle
        = \langle e_{k},\lambda^{*}\rangle.
    \end{equation}
    Together with the boundedness of $(x_{k})_{k\geq 0}$ and $(\lambda_{k})_{k\geq 0}$, these estimates yield \eqref{eq:structured-inner-rates}. If $(\dist(0,\partial\hat{f}_{1}(Ax_{k})))_{k\geq 1}$ is bounded, choose a bounded sequence $(\xi_{\hat{f}_{1}, k})_{k\geq 1}$ with $\xi_{\hat{f}_{1}, k}\in\partial\hat{f}_{1}(Ax_{k})$. Since $x^{*}\in S$, we obtain
    \[
        0 \leq \sF(x_{k}) - \sF(x^{*})
        \leq \widetilde{\sF}(x_{k},u_{k}) - \sF(x^{*}) - \langle e_{k},\xi_{\hat{f}_{1}, k}\rangle,
    \]
    which proves the last assertion in (i).

    (ii) By Proposition \ref{prop:ergodic-iterates-convergence}, the sequence $(\chi_{k}^{-1}\sum_{j = 1}^{k}\varepsilon_{j}\bz_{j})_{k\geq 1}$ converges weakly to a solution of \eqref{eq:structured-VI}. Taking the first component and applying part (i) of Proposition \ref{prop:structured-reformulation} yields the asserted weak convergence of $(\bar{x}_{k})_{k\geq 1}$. To establish the rates, set $d_{k} := v_{k} - Bx_{k}$ and $\bar{d}_{k} := \bar{v}_{k} - B\bar{x}_{k}$. For $\mu\in\cY$, write $\bz_{\mu} := (x^{*},\lambda^{*},\mu)$. We first show that there exists $C_{1}\geq 0$ such that
    \begin{equation}\label{eq:structured-outer-test}
        \sum_{j = 1}^{k}\varepsilon_{j}\bigl[\widetilde{\sG}(x_{j},v_{j}) - \sG(x^{*}) - \langle d_{j},\mu\rangle\bigr]
        \leq C_{1}
        \quad \forall k\geq 1,\ \forall\mu\in\cY\ \text{with }\|\mu - \mu^{*}\|\leq 1.
    \end{equation}
    To this end, decompose $\bPhi_{j} = \nabla \phi_{j} + M_{j}$, where, for $\bz = (x,\lambda,\mu)\in\bH$,
    \[
        \phi_{j}(\bz) := f(x) + \varepsilon_{j}g(x), \qquad
        M_{j}\bz := (A^{*}\lambda + \varepsilon_{j}B^{*}\mu,-Ax,-\varepsilon_{j}Bx).
    \]
    Recall that $M_{j}$ is skew-adjoint. By \eqref{eq:structured-subgradients}, we have
    \begin{align*}
        \langle\bz_{j} - \bz_{\mu},\bm{\xi}_{j} + M_{j}\bz_{j}\rangle
        &= \langle x_{j} - x^{*},\xi_{\hat{f}_{2}, j}\rangle
        + \langle u_{j} - Ax^{*},\lambda_{j}\rangle - \langle e_{j},\lambda^{*}\rangle \\
        &\rph{=}{} + \varepsilon_{j}\bigl[\langle x_{j} - x^{*},\xi_{\hat{g}_{2}, j}\rangle
        + \langle v_{j} - Bx^{*},\mu_{j}\rangle - \langle d_{j},\mu\rangle\bigr].
    \end{align*}
    Applying the subgradient inequality to the four nonsmooth functions and using \eqref{eq:structured-inner-lower}, we obtain
    \begin{equation}\label{eq:structured-outer-comparison}
        \varepsilon_{j}\bigl[\widetilde{\sG}(x_{j},v_{j}) - \sG(x^{*}) - \langle d_{j},\mu\rangle\bigr] \leq \phi_{j}(\bz_{j}) - \phi_{j}(\bz_{\mu}) + \langle\bz_{j} - \bz_{\mu},\bm{\xi}_{j} + M_{j}\bz_{j}\rangle.
    \end{equation}
    Set $L := L_{\nabla f} + \varepsilon_{1}L_{\nabla g}$. By convexity of $\phi_{j}$ and the descent lemma at $\bw_{j - 1}$,
    \[
        \phi_{j}(\bz_{j}) - \phi_{j}(\bz_{\mu})
        \leq \langle\bz_{j} - \bz_{\mu},\nabla \phi_{j}(\bw_{j - 1})\rangle
        + \frac{L}{2}\|\bz_{j} - \bw_{j - 1}\|^{2}.
    \]
    Recalling that $\bm{v}_{j} = \bPhi_{j}(\bw_{j - 1}) + \bm{\xi}_{j}$ and $\bz_{j} - \bw_{j - 1} = -\gamma(\bm{v}_{j} - \bm{v}_{j - 1})$ for $j\geq 2$, we deduce from \eqref{eq:structured-outer-comparison} and the skew-adjointness of $M_{j}$ that
    \[
        \varepsilon_{j}\bigl[\widetilde{\sG}(x_{j},v_{j}) - \sG(x^{*}) - \langle d_{j},\mu\rangle\bigr]\leq \langle\bz_{j} - \bz_{\mu},\bm{v}_{j}\rangle
        + \gamma\langle\bm{v}_{j} - \bm{v}_{j - 1},M_{j}(\bz_{j} - \bz_{\mu})\rangle
        + \frac{L\gamma^{2}}{2}\|\bm{v}_{j} - \bm{v}_{j - 1}\|^{2}.
    \]
    We sum this inequality from $j = 2$ to $k$. By Lemma \ref{lem:descent-cD},
    \[
        \sum_{j = 2}^{k}\langle\bz_{j} - \bz_{\mu},\bm{v}_{j}\rangle
        \leq \frac{\cD_{\bz_{\mu},1}}{(c - 1)\gamma},
    \]
    which is bounded above uniformly for $\|\mu - \mu^{*}\|\leq 1$. The last term is summable by \eqref{eq:lim-cD-summability-1}. For the middle term, set $R_{\mu,j} := M_{j}(\bz_{j} - \bz_{\mu})$. By boundedness of the iterates and the definition of $M_{j}$, there exists $C_{2}>0$ such that, uniformly for $\|\mu - \mu^{*}\|\leq 1$,
    \[
        \|R_{\mu,j}\|\leq C_{2},\qquad
        \|R_{\mu,j + 1} - R_{\mu,j}\|
        \leq C_{2}\bigl(\|\bz_{j + 1} - \bz_{j}\| + \varepsilon_{j} - \varepsilon_{j + 1}\bigr).
    \]
    Since $\bz_{j + 1} - \bz_{j} = \bm{u}_{j + 1} - \gamma\bm{v}_{j + 1}$, the right-hand side is square summable by \eqref{eq:lim-cD-summability-2}. Thus, summation by parts as in \eqref{eq:ergodic-iterates-5} gives
    \begin{equation*}
        \sum_{j = 2}^{k}\langle\bm{v}_{j} - \bm{v}_{j - 1},R_{\mu,j}\rangle
        = \langle\bm{v}_{k},R_{\mu,k}\rangle - \langle\bm{v}_{1},R_{\mu,2}\rangle - \sum_{j = 2}^{k - 1}\langle\bm{v}_{j},R_{\mu,j + 1} - R_{\mu,j}\rangle.
    \end{equation*}
    The right-hand side is uniformly bounded by the Cauchy--Schwarz inequality and \eqref{eq:lim-cD-summability-2}. Adding the term corresponding to $j = 1$, which is also uniformly bounded, proves \eqref{eq:structured-outer-test}.

    We next derive a lower bound. Take $\xi_{\hat{g}_{2}}^{*}\in\partial\hat{g}_{2}(x^{*})$ as in \eqref{eq:structured-outer-optimality} and set $q^{*} := \nabla g(x^{*}) + B^{*}\mu^{*} + \xi_{\hat{g}_{2}}^{*}$. Since $\mu^{*}\in\partial\hat{g}_{1}(Bx^{*})$, we have 
    \[
        \bm{g}^{*} := (q^{*},0,0)\in(\bG + \bhG)(\bz^{*})
        \quad\text{and}\quad -\bm{g}^{*}\in N_{\zer(\bF + \bhF)}(\bz^{*}).
    \]
    The estimate obtained by summing \eqref{eq:Minty-disc-5} in the proof of Proposition \ref{prop:Minty-disc} only involves the fixed solution $\bz^{*}$ and does not require boundedness of $\zer(\bF + \bhF)$. It yields, for some $C_{3}\geq 0$,
    \begin{equation}\label{eq:structured-outer-lower}
        \langle\bar{x}_{k} - x^{*},q^{*}\rangle
        = \frac{1}{\chi_{k}}\sum_{j = 1}^{k}\varepsilon_{j}\langle\bz_{j} - \bz^{*},\bm{g}^{*}\rangle
        \geq -\frac{C_{3}}{\chi_{k}}.
    \end{equation}
    On the other hand, dividing \eqref{eq:structured-outer-test} by $\chi_{k}$, applying Jensen's inequality and taking the supremum over $\|\mu - \mu^{*}\|\leq 1$ gives
    \[
        \widetilde{\sG}(\bar{x}_{k},\bar{v}_{k}) - \sG(x^{*})
        - \langle\bar{d}_{k},\mu^{*}\rangle + \|\bar{d}_{k}\| \leq \frac{C_{1}}{\chi_{k}}.
    \]
    By the subgradient inequality at $(x^{*},Bx^{*})$ and \eqref{eq:structured-outer-lower},
    \[
        \widetilde{\sG}(\bar{x}_{k},\bar{v}_{k}) - \sG(x^{*}) - \langle\bar{d}_{k},\mu^{*}\rangle
        \geq \langle\bar{x}_{k} - x^{*},q^{*}\rangle \geq -\frac{C_{3}}{\chi_{k}}.
    \]
    Combining the last two inequalities gives $\|\bar{d}_{k}\|\leq (C_{1} + C_{3})/\chi_{k}$ and, in turn, $\bigl|\widetilde{\sG}(\bar{x}_{k},\bar{v}_{k}) - \sG(x^{*})\bigr| = \mathcal{O}\left(\frac{1}{\chi_{k}} \right)$ as $k\to +\infty$. Finally, if $(\dist(0,\partial\hat{g}_{1}(B\bar{x}_{k})))_{k\geq 1}$ is bounded, choose a bounded sequence $(\xi_{\hat{g}_{1}, k})_{k\geq 1}$ with $\xi_{\hat{g}_{1}, k}\in\partial\hat{g}_{1}(B\bar{x}_{k})$. Since $q^{*}\in\partial\sG(x^{*})$, we obtain
    \[
        -\frac{C_{3}}{\chi_{k}} \leq \langle\bar{x}_{k} - x^{*},q^{*}\rangle
        \leq \sG(\bar{x}_{k}) - \sG(x^{*})
        \leq \widetilde{\sG}(\bar{x}_{k},\bar{v}_{k}) - \sG(x^{*}) - \langle\bar{d}_{k},\xi_{\hat{g}_{1}, k}\rangle.
    \]
    The stated rates follow from $\chi_{k}\asymp k^{1 - \delta}$ if $0<\delta<1$ and $\chi_{k}\asymp\ln k$ if $\delta=1$ as $k\to +\infty$. 
\end{proof}

\subsection{Discussion on the geometric condition on the lifted \texorpdfstring{$\bF + \bhF$}{}}
We conclude this section by providing an equivalent characterization of Assumption \ref{ass:Attouch-Czarnecki-disc} for the operator $\bF + \bhF$ in terms of summability conditions involving the functions defining the inner level of \eqref{eq:structured-bilevel}. To this end, denote by
\[
    D := \argmin_{\lambda\in\cX}
    \bigl\{(f + \hat{f}_{2})^{*}(-A^{*}\lambda) + \hat{f}_{1}^{*}(\lambda)\bigr\}
\]
the solution set of the Fenchel dual problem associated with the inner-level minimization problem in \eqref{eq:structured-bilevel}.

\begin{proposition}\label{prop:structured-AC}
    Assume that \eqref{eq:structured-VI} admits a solution. Then, $\bF + \bhF$ satisfies Assumption \ref{ass:Attouch-Czarnecki-disc} if and only if, for every solution $\bz^{*} = (x^{*},\lambda^{*},\mu^{*})$ to \eqref{eq:structured-VI}, the following two conditions hold:
    \begin{align}
        &\sum_{k = 0}^{+\infty} \Bigl[
        (f + \hat{f}_{2})^{*}(\varepsilon_{k}p - A^{*}\lambda^{*})
        - (f + \hat{f}_{2})^{*}(-A^{*}\lambda^{*})
        - \sigma_{S}(\varepsilon_{k}p)
        \Bigr] < +\infty
        \quad \forall p\in N_{S}(x^{*}), \label{eq:structured-AC-1}\\
        &\sum_{k = 0}^{+\infty} \Bigl[
        \hat{f}_{1}(\varepsilon_{k}q + Ax^{*})
        - \hat{f}_{1}(Ax^{*})
        - \sigma_{D}(\varepsilon_{k}q)
        \Bigr] < +\infty
        \quad \forall q\in N_{D}(\lambda^{*}). \label{eq:structured-AC-2}
    \end{align}
\end{proposition}
\begin{proof}
    Set $K := \zer(\bF + \bhF)$. We first show that
    \begin{equation}\label{eq:structured-AC-zero-set}
        K = S \times D \times \cY.
    \end{equation}
    Indeed, by the Fenchel--Young inequality, for every $x\in\cH$ and every $\lambda\in\cX$, we have
    \begin{align*}
        (f + \hat{f}_{2})(x) + (f + \hat{f}_{2})^{*}(-A^{*}\lambda)
        &\geq -\langle Ax,\lambda\rangle, \\
        \hat{f}_{1}(Ax) + \hat{f}_{1}^{*}(\lambda)
        &\geq \langle Ax,\lambda\rangle.
    \end{align*}
    Adding the previous two inequalities gives
    \begin{equation}\label{eq:structured-AC-duality}
        \sF(x) + (f + \hat{f}_{2})^{*}(-A^{*}\lambda) + \hat{f}_{1}^{*}(\lambda) \geq 0,
    \end{equation}
    with equality if and only if
    \[
        -A^{*}\lambda\in\partial(f + \hat{f}_{2})(x)
        \quad \text{and} \quad
        \lambda\in\partial\hat{f}_{1}(Ax),
    \]
    or, equivalently, if and only if $(x,\lambda,\mu)\in K$ for every $\mu\in\cY$. Since $K$ is nonempty, equality is attained in \eqref{eq:structured-AC-duality}, and hence
    \[
        \min_{x\in\cH}\sF(x)
        = -\min_{\lambda\in\cX}
        \bigl\{(f + \hat{f}_{2})^{*}(-A^{*}\lambda) + \hat{f}_{1}^{*}(\lambda)\bigr\}.
    \]
    Consequently, equality in \eqref{eq:structured-AC-duality} holds precisely when $x\in S$ and $\lambda\in D$, which proves \eqref{eq:structured-AC-zero-set}. Let $\bz^{*} = (x^{*},\lambda^{*},\mu^{*})$ be a solution to \eqref{eq:structured-VI}. In light of \eqref{eq:structured-AC-zero-set}, we have
    \begin{equation}\label{eq:structured-AC-normal}
        N_{K}(\bz^{*}) = N_{S}(x^{*}) \times N_{D}(\lambda^{*}) \times \{0\}.
    \end{equation}
    In particular, for every $\bm{p} = (p,q,0)\in N_{K}(\bz^{*})$ and every $s\geq 0$,
    \begin{equation}\label{eq:structured-AC-support}
        \sigma_{K}(s\bm{p})
        = \sigma_{S}(sp) + \sigma_{D}(sq)
        = \langle x^{*},sp\rangle + \langle\lambda^{*},sq\rangle.
    \end{equation}
    We next establish an auxiliary inequality. Let $\mathcal{K}$ be a real Hilbert space and let $h : \mathcal{K}\to\overline{\R}$ be a proper, convex and lower semicontinuous function such that $\min h = h(0) = 0$. We claim that
    \begin{equation}\label{eq:structured-AC-Fitzpatrick}
        \mathcal{F}_{\partial h}(0,r)
        \leq h^{*}(r)
        \leq \mathcal{F}_{\partial h}(0,2r)
        \quad \forall r\in\mathcal{K}.
    \end{equation}
    The first inequality follows immediately from the subgradient inequality, since
    \begin{equation*}
        \mathcal{F}_{\partial h}(0,r)
        = \sup_{(y,\mathsf{a})\in\graph\partial h}\langle y,r-\mathsf{a}\rangle \leq \sup_{y\in\mathcal{K}}\bigl\{\langle y,r\rangle - h(y)\bigr\}
        = h^{*}(r).
    \end{equation*}
    To prove the second inequality, let $x\in\dom h$ and set
    \[
        y := \prox_{h}\left(\frac{x}{2} + r\right)
        \quad \text{and} \quad
        \mathsf{a} := \frac{x}{2} + r - y \in \partial h(y).
    \]
    Since $2y - x = 2(r - \mathsf{a})$, by the subgradient inequality and the nonnegativity of $h$, we obtain
    \begin{align*}
        \langle y,2r - \mathsf{a}\rangle - \langle x,r\rangle + h(x)
        &\geq \langle y,2r - \mathsf{a}\rangle - \langle x,r\rangle + h(y) + \langle x - y,\mathsf{a}\rangle \\
        &= \langle 2y - x,r - \mathsf{a}\rangle + h(y) \\
        &= 2\|r - \mathsf{a}\|^{2} + h(y) \geq 0.
    \end{align*}
    Consequently,
    \[
        \langle x,r\rangle - h(x)
        \leq \langle y,2r - \mathsf{a}\rangle
        \leq \mathcal{F}_{\partial h}(0,2r),
    \]
    and taking the supremum over $x\in\dom h$ gives the second inequality in \eqref{eq:structured-AC-Fitzpatrick}. Now, define $h_{1} : \cH\to\overline{\R}$ and $h_{2} : \cX\to\overline{\R}$ by
    \begin{align*}
        h_{1}(x)
        &:= (f + \hat{f}_{2})(x^{*} + x) - (f + \hat{f}_{2})(x^{*}) + \langle Ax,\lambda^{*}\rangle, \\
        h_{2}(\lambda)
        &:= \hat{f}_{1}^{*}(\lambda^{*} + \lambda) - \hat{f}_{1}^{*}(\lambda^{*}) - \langle Ax^{*},\lambda\rangle.
    \end{align*}
    Both functions are proper, convex and lower semicontinuous. Moreover, since $-A^{*}\lambda^{*}\in\partial(f + \hat{f}_{2})(x^{*})$ and $Ax^{*}\in\partial\hat{f}_{1}^{*}(\lambda^{*})$, we have
    \[
        \min h_{1} = h_{1}(0) = 0
        \quad \text{and} \quad
        \min h_{2} = h_{2}(0) = 0.
    \]
    Let $\bm{p} = (p,q,0)\in N_{K}(\bz^{*})$ and $s\geq 0$. By definition of the Fitzpatrick function, \eqref{eq:structured-AC-support} and \eqref{eq:structured-operators}, we obtain
    \begin{align*}
        &\rph{=}\mathcal{F}_{\bF + \bhF}(\bz^{*},s\bm{p}) - \sigma_{K}(s\bm{p}) \\
        &= \sup_{(\bz,\bm{w})\in\graph(\bF + \bhF)}
        \langle\bz - \bz^{*},s\bm{p} - \bm{w}\rangle \\
        &= \sup_{\substack{(x,\mathsf{a})\in\graph\partial(f + \hat{f}_{2}) \\
                            (\lambda,\mathsf{b})\in\graph\partial\hat{f}_{1}^{*}}}
        \Bigl\{\langle x - x^{*},sp - \mathsf{a} - A^{*}\lambda\rangle
        + \langle\lambda - \lambda^{*},sq - \mathsf{b} + Ax\rangle\Bigr\} \\
        &= \sup_{\substack{(x,\mathsf{a})\in\graph\partial(f + \hat{f}_{2}) \\
                            (\lambda,\mathsf{b})\in\graph\partial\hat{f}_{1}^{*}}}
        \Bigl\{\langle x - x^{*},sp - \mathsf{a} - A^{*}\lambda^{*}\rangle
        + \langle\lambda - \lambda^{*},sq - \mathsf{b} + Ax^{*}\rangle\Bigr\} \\
        &= \mathcal{F}_{\partial h_{1}}(0,sp)
        + \mathcal{F}_{\partial h_{2}}(0,sq).
    \end{align*}
    Therefore, applying \eqref{eq:structured-AC-Fitzpatrick} to $h_{1}$ and $h_{2}$ yields
    \begin{equation}\label{eq:structured-AC-sandwich}
        \begin{aligned}
            \mathcal{F}_{\bF + \bhF}(\bz^{*},s\bm{p}) - \sigma_{K}(s\bm{p})
            &\leq h_{1}^{*}(sp) + h_{2}^{*}(sq) \\
            &\leq \mathcal{F}_{\bF + \bhF}(\bz^{*},2s\bm{p}) - \sigma_{K}(2s\bm{p}).
        \end{aligned}
    \end{equation}
    On the other hand, a direct computation of the Fenchel conjugates of $h_{1}$ and $h_{2}$, together with the Fenchel--Young identities at $(x^{*},-A^{*}\lambda^{*})$ and $(Ax^{*},\lambda^{*})$, gives
    \begin{align*}
        h_{1}^{*}(sp)
        &= (f + \hat{f}_{2})^{*}(sp - A^{*}\lambda^{*})
        - (f + \hat{f}_{2})^{*}(-A^{*}\lambda^{*}) - \sigma_{S}(sp), \\
        h_{2}^{*}(sq)
        &= \hat{f}_{1}(sq + Ax^{*})
        - \hat{f}_{1}(Ax^{*}) - \sigma_{D}(sq).
    \end{align*}
    Finally, setting $s = \varepsilon_{k}$ in \eqref{eq:structured-AC-sandwich} and summing over $k\geq 0$, the desired equivalence follows from \eqref{eq:structured-AC-normal}, the nonnegativity of $h_{1}^{*}$ and $h_{2}^{*}$, and the fact that $\bm{p}\in N_{K}(\bz^{*})$ if and only if $2\bm{p}\in N_{K}(\bz^{*})$.
\end{proof}

\section*{AI usage statement}
The authors wrote most of the manuscript, which draws on existing literature, particularly \cite{BotCsetnekNguyen2025} for the continuous-time analysis and \cite{BotNguyenZong2025} for the discrete-time analysis. AI tools, specifically GPT-6.3 Astra with High reasoning effort, were primarily used to identify typographical errors and assess the soundness of mathematical arguments, especially the convergence analysis of the proposed algorithm. Notably, AI suggested that our general Fitzpatrick-gap integrability/summability assumption is a sufficient condition for establishing the whole suite of convergence results, thereby avoiding the sharpness arguments employed in an earlier draft of the manuscript. All AI-assisted suggestions and mathematical arguments were independently verified by the authors, who take full responsibility for the accuracy and integrity of the manuscript.

\appendix

\section{Proofs for Section \ref{sec:discrete}}\label{sec:missing-proofs}
\addtocontents{toc}{\protect\setcounter{tocdepth}{1}}

\subsection{Proof of Lemma \ref{lem:assumptions-disc}}\label{subsec:proof-lem:assumptions-disc}
\begin{proof}
    (i) Since for $x, u \in \cH$ we have
    \[
        \mathcal{F}_{F + \hat{F}}(x, u) \geq \sup_{y\in \zer(F + \hat{F})} \bigl\{ \langle y, u\rangle + \langle x, 0\rangle - \langle y, 0\rangle\bigr\} = \sup_{y\in \zer(F + \hat{F})} \langle y, u\rangle = \sigma_{\zer(F + \hat{F})}(u),
    \]
    it holds $\varphi_{x^{*}, p}(s) \geq 0$ for every $s\geq 0$. Furthermore, noting that $\sigma_{\zer(F + \hat{F})}(sp) = \langle x^{*}, s p\rangle$ (on account of $p \in N_{\zer(F + \hat{F})}(x^{*})$), we have
    \[
        \varphi_{x^{*}, p}(0) = \sup_{(y,v)\in \graph(F + \hat{F})} \bigl\{ \langle x^{*}, v\rangle - \langle y, v\rangle\bigr\} = \sup_{(y,v)\in \graph(F + \hat{F})} - \langle y - x^{*}, v\rangle = 0,
    \]
    since $\langle y - x^{*}, v\rangle \geq 0$ for every $(y,v)\in \graph(F + \hat{F})$ and the inequality is saturated when $(y,v) = (x^{*},0)$.

    (ii) We write
    \[
        \begin{aligned}
            \varphi_{x^{*}, p}(s) &= \sup_{(y,v)\in \graph(F + \hat{F})} \bigl\{ \langle y, sp\rangle + \langle x^{*}, v\rangle - \langle y, v\rangle\bigr\} - \langle x^{*}, sp\rangle \\
            &= \sup_{(y,v)\in \graph(F + \hat{F})} \bigl\{ s \langle y - x^{*}, p\rangle + \langle x^{*} - y, v\rangle\bigr\},
        \end{aligned}
    \]
    i.e., $\varphi_{x^{*}, p}$ is a pointwise supremum of affine functions in $s$, thus convex.

    (iii) The proof is the same as that of part (iii) of Lemma \ref{lem:assumptions}.

    (iv) Since $p^{*} \in N_{\zer(F + \hat{F})}(x^{*})$, it holds $\sigma_{\zer(F + \hat{F})}(s p^{*}) = \langle x^{*}, sp^{*}\rangle$; moreover, using that $p^{*} \in -(G(x^{*}) + \hat{G}(x^{*}))$ together with the monotonicity of $G + \hat{G}$ gives, for every $x \in \cH$, every $f \in F(x) + \hat{F}(x)$ and every $g \in G(x) + \hat{G}(x)$, 
    \begin{align*}
        -\langle x - x^{*}, f\rangle - s \langle x - x^{*}, g\rangle &\leq - \langle x - x^{*}, f\rangle - s \langle x - x^{*}, - p^{*}\rangle \\
        &= \langle x, s p^{*}\rangle + \langle x^{*}, f\rangle - \langle x, f\rangle - \langle x^{*}, s p^{*}\rangle \\
        &= \langle x, s p^{*}\rangle + \langle x^{*}, f\rangle - \langle x, f\rangle - \sigma_{\zer(F + \hat{F})}(s p^{*}) \\
        &\leq \sup_{(y,v)\in \graph(F + \hat{F})} \Bigl\{ \langle y, s p^{*}\rangle + \langle x^{*}, v\rangle - \langle y, v\rangle\Bigr\} - \sigma_{\zer(F + \hat{F})}(s p^{*}) \\
        &= \mathcal{F}_{F + \hat{F}}(x^{*}, s p^{*}) - \sigma_{\zer(F + \hat{F})}(s p^{*}).
    \end{align*}

    (v) Assumption \ref{ass:Attouch-Czarnecki-disc} means that $\sum_{k = 0}^{+\infty} \varphi_{x^{*}, p}(\varepsilon_{k}) < +\infty$. For $k \geq 2$, we focus on the indices $\ell \in \{\lfloor k/2 \rfloor + 1, \ldots, k\}$. Since $(\varepsilon_{k})_{k\geq 1}$ is decreasing, we have $\varepsilon_{k} \leq \varepsilon_{\ell}$ for all such indices. Since $\varphi_{x^{*}, p}$ is monotonically increasing, this gives $\varphi_{x^{*}, p}(\varepsilon_{k}) \leq \varphi_{x^{*}, p}(\varepsilon_{\ell})$ for every $\ell \in \{\lfloor k/2 \rfloor + 1, \ldots, k\}$, which entails
    \[
        \left(k - \left\lfloor \frac{k}{2} \right\rfloor\right) \varphi_{x^{*}, p}(\varepsilon_{k}) \leq \sum_{\ell = \lfloor k/2 \rfloor + 1}^{k} \varphi_{x^{*}, p}(\varepsilon_{\ell}) \leq \sum_{\ell = \lfloor k/2 \rfloor + 1}^{+\infty} \varphi_{x^{*}, p}(\varepsilon_{\ell}) \to 0
    \]
    as $k\to +\infty$. Since $k - \lfloor k/2 \rfloor \geq k/2$, this gives
    \[
        0 \leq k\varphi_{x^{*}, p}(\varepsilon_{k}) \leq 2 \sum_{\ell = \lfloor k/2 \rfloor + 1}^{+\infty} \varphi_{x^{*}, p}(\varepsilon_{\ell}) \to 0
    \]
    as $k\to +\infty$, which finishes the proof.

    (vi) The inequality is trivially true if $\varphi_{x^{*}, p}(s) = +\infty$, so we assume $\varphi_{x^{*}, p}(s) < +\infty$. For $t > 0$, set 
    \[
        y_{t} := J_{t \hat{F}}(z + t \xi_{\hat{F}}), \quad d_{t} := z - y_{t}.
    \]
    According to the definition of the resolvent, we have 
    \begin{equation}\label{eq:ass-disc-4}
        \xi_{\hat{F}} + \frac{1}{t} d_{t} \in \hat{F}(y_{t}), \quad x = J_{t \hat{F}}(x + t \xi_{\hat{F}}). 
    \end{equation}
    Since $\left( y_{t}, \xi_{\hat{F}} + \frac{1}{t}d_{t}\right), (x, \xi_{\hat{F}}) \in \graph \hat{F}$, the monotonicity of $\hat{F}$ yields $\langle y_{t} - x, d_{t}\rangle \geq 0$. Since $z = (1 - \rho)x^{*} + \rho x$, we immediately get 
    \begin{equation}\label{eq:ass-disc-2}
        \begin{split}
            (1 - \rho) \langle y_{t} - x^{*}, d_{t}\rangle &= \langle y_{t} - z, d_{t}\rangle - \rho \langle y_{t} - x, d_{t}\rangle \\
            &\leq \langle y_{t} - z, d_{t}\rangle = - \| d_{t}\|^{2}.
        \end{split}
    \end{equation}
    Now, we use the equivalent definition 
    \[
        \varphi_{x^{*}, p}(s) = \sup_{(y, f)\in \graph (F + \hat{F})} \langle y - x^{*}, sp - f\rangle
    \]
    and plug into this definition the point $\left( y_{t}, F(y_{t}) + \xi_{\hat{F}} + \frac{1}{t}d_{t}\right) \in \graph (F + \hat{F})$ to obtain 
    \[
        \left\langle y_{t} - x^{*}, sp - \left( F(y_{t}) + \xi_{\hat{F}} + \frac{1}{t}d_{t}\right)\right\rangle \leq \varphi_{x^{*}, p}(s). 
    \]  
    After rearranging terms and using \eqref{eq:ass-disc-2} we come to 
    \begin{equation}\label{eq:ass-disc-3}
        \begin{split}
            - \varphi_{x^{*}, p}(s) &\leq \bigl\langle y_{t} - x^{*}, F(y_{t}) + \xi_{\hat{F}} - sp\bigr\rangle + \left\langle y_{t} - x^{*}, \frac{1}{t}d_{t}\right\rangle \\
            &\leq \bigl\langle y_{t} - x^{*}, F(y_{t}) + \xi_{\hat{F}} - sp\bigr\rangle - \frac{\| d_{t}\|^{2}}{ t (1 - \rho)}.
        \end{split}
    \end{equation}
    The definition of $y_{t}$, together with \eqref{eq:ass-disc-4} and the nonexpansiveness of the resolvent, gives 
    \[
        \| y_{t} - x\| = \Bigl\| J_{t \hat{F}}(z + t \xi_{\hat{F}}) - J_{t \hat{F}}(x + t \xi_{\hat{F}})\Bigr\| \leq \| z - x\|. 
    \]
    Rearranging \eqref{eq:ass-disc-3} once again and applying the previous inequality yields 
    \begin{align*}
        0 \leq \frac{\| d_{t}\|^{2}}{t (1 - \rho)} &\leq \varphi_{x^{*}, p}(s) + \bigl\langle y_{t} - x^{*}, F(y_{t}) + \xi_{\hat{F}} - sp\bigr\rangle \\
        &\leq \varphi_{x^{*}, p}(s) + \| y_{t} - x^{*}\| \bigl\| F(y_{t}) + \xi_{\hat{F}} - sp\bigr\| \\
        &\leq \varphi_{x^{*}, p}(s) + \bigl( \| y_{t} - x\| + \| x - x^{*}\|\bigr) \Bigl( L_{F} \| y_{t} - x\| + \| F(x)\| + \| \xi_{\hat{F}} - sp\|\Bigr) \\
        &\leq \varphi_{x^{*}, p}(s) + \bigl( \| z - x\| + \| x - x^{*}\|\bigr) \Bigl( L_{F} \| z - x\| + \| F(x)\| + \| \xi_{\hat{F}} - sp\|\Bigr).
    \end{align*}
    The last line of the previous chain of inequalities is independent of $t$. Multiplying both sides by $t$ then yields $\| d_{t}\| \to 0$ as $t\downarrow 0$, i.e., $y_{t} \to z$ as $t\downarrow 0$. Now, dropping the last norm-squared term in \eqref{eq:ass-disc-3} gives
    \[
        - \varphi_{x^{*}, p}(s) \leq \bigl\langle y_{t} - x^{*}, F(y_{t}) + \xi_{\hat{F}} - sp\bigr\rangle, 
    \]
    and passing to the limit as $t\downarrow 0$ gives the desired statement \eqref{eq:ass-disc-1}, since $z - x^{*} = \rho(x - x^{*})$. 
\end{proof}

\subsection{Proof of Lemma \ref{lem:coercive-descent-cL}}\label{subsec:proof-lem:coercive-descent-cL}
\begin{proof} 
    (i) First of all, notice that from the definition of $\cD_{x^{*}, k}$ and the fact that, for every $k \geq 1$,
    \[
        U_{x^{*}, k} = (k + \alpha) u_{k + 1} + (\alpha - c) (x_{k} - x^{*}), 
    \]
    we have 
    \begin{equation}\label{eq:coercive-cL-2}
        \| u_{k + 1} \| \leq \frac{C_{0}}{k + \alpha} \sqrt{\frac{\cD_{x^{*}, k}}{c - 1}} \quad \text{and} \quad \| x_{k} - x^{*}\| \leq \sqrt{\frac{2 \cD_{x^{*}, k}}{c - 1}}
    \end{equation}
    for some constant $C_{0} > 0$ which only depends on $\alpha$ and $c$. Now, let $k$ be large enough such that $\gamma (L_{F} + \varepsilon_{k} L_{G}) < \varrho$. From \eqref{eq:alg-facts-3}, we have $w_{k} = x_{k} + u_{k + 1} - \gamma v_{k}$, equivalently $ w_{k} - (x_{k} + u_{k + 1}) = -\gamma v_{k}$. Thus, monotonicity of $\Phi_{k}$ yields $ - \gamma \langle v_{k}, \Phi_{k}(w_{k}) - \Phi_{k}(x_{k} + u_{k + 1})\rangle \geq 0$. Using \eqref{eq:coercive-cL-2}, it follows that, for every $k \geq 1$,
    \begin{align*}
        \langle v_{k}, \Phi_{k}(w_{k}) - \Phi_{k}(z_{k})\rangle &= \langle v_{k}, \Phi_{k}(w_{k}) - \Phi_{k}(x_{k} + u_{k + 1})\rangle + \langle v_{k}, \Phi_{k}(x_{k} + u_{k + 1}) - \Phi_{k}(z_{k})\rangle \\
        &\leq \langle v_{k}, \Phi_{k}(x_{k} + u_{k + 1}) - \Phi_{k}(z_{k})\rangle \\
        &\leq \| v_{k}\| (L_{F} + \varepsilon_{k} L_{G}) \|x_{k} + u_{k + 1} - z_{k}\| \\
        &= \| v_{k}\| (L_{F} + \varepsilon_{k} L_{G}) \bigl\| u_{k + 1} + (1 - \rho) (x_{k} - x^{*}) \bigr\| \\
        &\leq \| v_{k}\| (L_{F} + \varepsilon_{k} L_{G}) \left( \frac{C_{0}}{k + \alpha} + \sqrt{2}(1 - \rho)\right) \sqrt{\frac{\cD_{x^{*}, k}}{c - 1}}, 
    \end{align*}
    which gives
    \begin{align*}
        \frac{\gamma^{2}}{1 - \rho} \langle v_{k}, \Phi_{k}(w_{k}) - \Phi_{k}(z_{k}) \rangle &\leq \left( \frac{\varrho C_{0}}{(1 - \rho) (k + \alpha)} + \sqrt{2} \varrho\right) \gamma \| v_{k}\| \sqrt{\frac{\cD_{x^{*}, k}}{c - 1}} \leq (1 - \kappa_{1}) \sqrt{2\varrho} \ \gamma \| v_{k}\| \sqrt{\frac{\cD_{x^{*}, k}}{c - 1}} \\
        &\leq (1 - \kappa_{1}) \left( \frac{\cD_{x^{*}, k}}{c - 1} + \frac{\varrho \gamma^{2} \| v_{k}\|^{2}}{2}\right)
    \end{align*}
    for $k$ large enough, for some $\kappa_{1} \in (0, 1)$, since $\varrho < \sqrt{\varrho}$. Multiplying the previous inequality by $c - 1$ and subtracting it from the other summands in $\cL_{k}$ gives $\cL_{k} \geq \kappa_{1}\bigl(\cD_{x^{*}, k} + (c - 1)\varrho\gamma^{2}\|v_{k}\|^{2}/2\bigr)$. Thus, \eqref{eq:coercive-cL-1} follows after replacing $\kappa_{1}$ by $\kappa_{1}/2$. 

    (ii) From Lemma \ref{lem:descent-cD}, we have, for every $k \geq 1$, 
    \begin{equation}\label{eq:descent-cL-1}
        \frac{1}{c - 1} (\cD_{x^{*}, k + 1} - \cD_{x^{*}, k}) = - \frac{2k + \alpha + 1}{2(\alpha - c)} \| u_{k + 1}\|^{2} - \frac{\gamma^{2}}{2} \| v_{k + 1}\|^{2} - \gamma \langle x_{k + 1} - x^{*}, v_{k + 1}\rangle.
    \end{equation}
    We focus on the last inner product term. As in Lemma \ref{lem:assumptions-disc}, let $p^{*} \in -(G(x^{*}) + \hat{G}(x^{*})) \cap N_{\zer (F + \hat{F})}(x^{*})$. Take $\xi_{\hat{G}}^{*} \in \hat{G}(x^{*})$ such that $-p^{*} = G(x^{*}) + \xi_{\hat{G}}^{*}$. Using monotonicity of $\hat{G}$ and $G$ and the definition of $z_{k + 1}$, we obtain
    \[
        \langle x_{k + 1} - x^{*}, \xi_{\hat{G}, k + 1} - \xi_{\hat{G}}^{*}\rangle \geq 0 \quad \text{and} \quad \langle x_{k + 1} - x^{*}, G(z_{k + 1}) - G(x^{*})\rangle = \frac{1}{\rho} \langle z_{k + 1} - x^{*}, G(z_{k + 1}) - G(x^{*})\rangle \geq 0, 
    \]
    so after summing both inequalities we come to 
    \[
        \bigl\langle x_{k + 1} - x^{*}, G(z_{k + 1}) + \xi_{\hat{G}, k + 1} + p^{*}\bigr\rangle \geq 0.
    \]
    Now, we multiply the previous inequality by $\varepsilon_{k + 1}$ and add it to the one obtained in part (vi) of Lemma \ref{lem:assumptions-disc}, for the choices $\xi_{\hat{F}} = \xi_{\hat{F}, k + 1}$, $s = \varepsilon_{k + 1}$, $z = z_{k + 1}$, and obtain 
    \begin{align*}
        - \frac{1}{\rho} \varphi_{x^{*}, p^{*}}(\varepsilon_{k + 1}) &\leq \bigl\langle x_{k + 1} - x^{*}, \Phi_{k + 1}(z_{k + 1}) + \xi_{\hat{F}, k + 1} + \varepsilon_{k + 1} \xi_{\hat{G}, k + 1}\bigr\rangle \\
        &= \bigl\langle x_{k + 1} - x^{*}, \Phi_{k + 1}(w_{k}) + \xi_{\hat{F}, k + 1} + \varepsilon_{k + 1} \xi_{\hat{G}, k + 1}\bigr\rangle + \langle x_{k + 1} - x^{*}, \Phi_{k + 1}(z_{k + 1}) - \Phi_{k + 1}(w_{k})\rangle \\
        &= \langle x_{k + 1} - x^{*}, v_{k + 1}\rangle + \langle x_{k + 1} - x^{*}, \Phi_{k + 1}(z_{k + 1}) - \Phi_{k + 1}(w_{k})\rangle, 
    \end{align*}
    where the last line comes from the definition of $v_{k}$ \eqref{eq:alg-facts-5} and $\xi_{k}$ \eqref{eq:def-xi}. By multiplying by $\gamma$ and reordering, and then using the monotonicity of $\Phi_{k + 1}$ and the fact that $w_{k} - z_{k + 1} = (1 - \rho)(x_{k + 1} - x^{*}) + \gamma (v_{k + 1} - v_{k})$ (recall \eqref{eq:alg-facts-3}), we obtain 
    \begin{equation}\label{eq:descent-cL-2}
        \begin{split}
            - \gamma \langle x_{k + 1} - x^{*}, v_{k + 1}\rangle &\leq \frac{\gamma}{\rho} \varphi_{x^{*}, p^{*}}(\varepsilon_{k + 1}) - \gamma \langle x_{k + 1} - x^{*}, \Phi_{k + 1}(w_{k}) - \Phi_{k + 1}(z_{k + 1})\rangle \\
            &\leq \frac{\gamma}{\rho} \varphi_{x^{*}, p^{*}}(\varepsilon_{k + 1}) + \frac{\gamma^{2}}{1 - \rho} \langle v_{k + 1} - v_{k}, \Phi_{k + 1}(w_{k}) - \Phi_{k + 1}(z_{k + 1})\rangle.
        \end{split}
    \end{equation}
    From \eqref{eq:descent-cL-1} and \eqref{eq:descent-cL-2}, we obtain, for every $k \geq 1$, 
    \begin{align}
        &\rph{\leq}\frac{1}{c - 1}(\cL_{k + 1} - \cL_{k}) \nonumber\\
        &\leq - \frac{2k + \alpha + 1}{2(\alpha - c)} \|u_{k + 1}\|^{2} - \frac{\gamma^{2}}{2} \| v_{k + 1}\|^{2} + \frac{\gamma}{\rho} \varphi_{x^{*}, p^{*}}(\varepsilon_{k + 1}) + \frac{\gamma^{2}}{1 - \rho} \langle v_{k + 1} - v_{k}, \Phi_{k + 1}(w_{k}) - \Phi_{k + 1}(z_{k + 1})\rangle \nonumber \\
        &\rph{\leq}{} - \frac{\gamma^{2}}{1 - \rho} \Bigl[ \langle v_{k + 1}, \Phi_{k + 1}(w_{k + 1}) - \Phi_{k + 1}(z_{k + 1})\rangle - \langle v_{k}, \Phi_{k}(w_{k}) - \Phi_{k}(z_{k})\rangle\Bigr] + \frac{\varrho \gamma^{2}}{2}\bigl( \| v_{k + 1}\|^{2} - \| v_{k}\|^{2}\bigr) \nonumber\\
        &= - \frac{2k + \alpha + 1}{2(\alpha - c)} \|u_{k + 1}\|^{2} - \frac{\gamma^{2}}{2} \| v_{k + 1}\|^{2} + \frac{\gamma}{\rho} \varphi_{x^{*}, p^{*}}(\varepsilon_{k + 1}) \nonumber \\
        &\rph{=}{} + \frac{\gamma^{2}}{1 - \rho} \Bigl[ \langle v_{k + 1}, \Phi_{k + 1}(w_{k}) - \Phi_{k + 1}(w_{k + 1})\rangle + \langle v_{k}, \Phi_{k + 1}(z_{k + 1}) - \Phi_{k + 1}(z_{k})\rangle \Bigr]\nonumber\\
        &\rph{=}{} + \frac{\gamma^{2} (\varepsilon_{k} - \varepsilon_{k + 1})}{1 - \rho} \langle v_{k}, G(w_{k}) - G(z_{k})\rangle + \frac{\varrho\gamma^{2}}{2} \bigl( \| v_{k + 1}\|^{2} - \| v_{k}\|^{2}\bigr). \label{eq:descent-cL-3}
    \end{align}
    From the previous inequality, we first estimate the term corresponding to $\langle v_{k}, G(w_{k}) - G(z_{k})\rangle$. Since $w_{k} - z_{k} = (1 - \rho)(x_{k} - x^{*}) + u_{k + 1} - \gamma v_{k}$, by the Lipschitz continuity of $G$, Young's inequality, \eqref{eq:coercive-cL-2}, and part (i) of this lemma, for $k$ large enough we have
    \begin{align}
        \frac{\gamma^{2}}{1 - \rho} \langle v_{k}, G(w_{k}) - G(z_{k})\rangle
        &\leq \frac{\gamma^{2} L_{G}}{1 - \rho} \|v_{k}\| \Bigl[ (1 - \rho)\|x_{k} - x^{*}\| + \|u_{k + 1}\| + \gamma\|v_{k}\|\Bigr] \nonumber\\
        &\leq \frac{\gamma^{2} L_{G}}{1 - \rho} \Bigl[ \| v_{k}\|^{2} + 3 (1 - \rho)^{2} \| x_{k} - x^{*}\|^{2} + 3 \| u_{k + 1}\|^{2} + 3 \gamma^{2} \| v_{k}\|^{2}\Bigr] \nonumber\\
        &\leq C_{2} \kappa_{1} \Bigl( \cD_{x^{*}, k} + (c - 1) \varrho \gamma^{2} \| v_{k}\|^{2}\Bigr) \nonumber\\
        &\leq C_{2} \cL_{k} \label{eq:descent-cL-4}
    \end{align}
    for some sufficiently large constant $C_{2} > 0$. On the other hand, from \eqref{eq:alg-facts-3} and the definitions of $u_{k}$ and $z_{k}$, we have
    \begin{equation}\label{eq:descent-cL-11}
        \begin{split}
            w_{k} - w_{k + 1}
            &= x_{k + 1} + \gamma(v_{k + 1} - v_{k}) - (x_{k + 1} + u_{k + 2} - \gamma v_{k + 1}) = \gamma(2v_{k + 1} - v_{k}) - u_{k + 2}, \\
            z_{k + 1} - z_{k} &= \rho(x_{k + 1} - x_{k}) = \rho(u_{k + 1} - \gamma v_{k + 1}).
        \end{split}
    \end{equation}
    By our choice of $\rho$, we have $\gamma L_{F}(1 + \rho)/(1 - \rho) < \varrho$. Since $\varepsilon_{k} \to 0$ as $k \to +\infty$, for $k$ large enough we have
    \[
        \frac{\gamma(L_{F} + \varepsilon_{k + 1} L_{G})}{1 - \rho} \leq \frac{\varrho}{1 + \rho}.
    \]
    Consequently, by the Lipschitz continuity of $\Phi_{k + 1}$, we obtain
    \begin{align}
        &\rph{\leq} \frac{\gamma^{2}}{1 - \rho} \Bigl( \langle v_{k + 1}, \Phi_{k + 1}(w_{k}) - \Phi_{k + 1}(w_{k + 1}) \rangle 
        + \langle v_{k}, \Phi_{k + 1}(z_{k + 1}) - \Phi_{k + 1}(z_{k}) \rangle \Bigr) \nonumber\\
        &\leq \frac{\varrho\gamma}{1 + \rho} \Bigl( \|v_{k + 1}\| \|w_{k} - w_{k + 1}\| + \|v_{k}\| \|z_{k + 1} - z_{k}\| \Bigr) \nonumber\\
        &\leq \frac{\varrho\gamma}{1 + \rho} \Bigl[ \|v_{k + 1}\| \bigl( \gamma\|2v_{k + 1} - v_{k}\| + \|u_{k + 2}\|\bigr) + \rho\|v_{k}\| \bigl( \|u_{k + 1}\| + \gamma\|v_{k + 1}\|\bigr)\Bigr] \nonumber\\
        &\leq \frac{\varrho\gamma^{2}}{1 + \rho} \|v_{k + 1}\| \bigl( \|2v_{k + 1} - v_{k}\| + \rho\|v_{k}\|\bigr) + \varrho\gamma \bigl( \|v_{k + 1}\| \|u_{k + 2}\| + \|v_{k}\| \|u_{k + 1}\|\bigr), \label{eq:descent-cL-5}
    \end{align}
    where we used $\frac{1}{1 + \rho} \leq 1$ and $\frac{\rho}{1 + \rho} \leq 1$ for deriving the last line. Next, using Young's inequality, we obtain
    \begin{align}
        &\rph{\leq} \frac{\varrho\gamma^{2}}{2} \bigl( \|v_{k + 1}\|^{2} - \|v_{k}\|^{2}\bigr) + \varrho\gamma\|v_{k}\| \|u_{k + 1}\| \nonumber\\
        &\leq \frac{\varrho\gamma^{2}}{2} \bigl( \|v_{k + 1}\|^{2} - \|v_{k}\|^{2}\bigr) + \varrho\gamma\|v_{k + 1}\| \|u_{k + 1}\| + \frac{\varrho\gamma^{2}}{2} \bigl( \|v_{k + 1}\| - \|v_{k}\|\bigr)^{2} + \frac{\varrho}{2} \|u_{k + 1}\|^{2} \nonumber\\
        &= \varrho\gamma^{2}\|v_{k + 1}\| \bigl( \|v_{k + 1}\| - \|v_{k}\|\bigr) + \varrho\gamma\|v_{k + 1}\| \|u_{k + 1}\| + \frac{\varrho}{2} \|u_{k + 1}\|^{2}. \label{eq:descent-cL-6}
    \end{align}
    Starting from \eqref{eq:descent-cL-3} and then applying \eqref{eq:descent-cL-4}, \eqref{eq:descent-cL-5} and \eqref{eq:descent-cL-6} and rearranging terms yields
    \begin{align}
        &\rph{\leq} \frac{1}{c - 1} (\cL_{k + 1} - \cL_{k}) + \frac{2k + \alpha + 1}{2(\alpha - c)} \| u_{k + 1}\|^{2} \nonumber\\
        &\leq - \frac{\gamma^{2}}{2} \| v_{k + 1}\|^{2} + \frac{\gamma}{\rho} \varphi_{x^{*}, p^{*}} (\varepsilon_{k + 1}) + \frac{\varrho \gamma^{2}}{1 + \rho} \| v_{k + 1}\| \bigl( \| 2v_{k + 1} - v_{k}\| + \rho \| v_{k}\|\bigr) + \varrho \gamma \| v_{k + 1}\| \| u_{k + 2}\| \nonumber \\
        &\rph{\leq}{} + \left[ \varrho \gamma \| v_{k}\| \| u_{k + 1}\| + \frac{\varrho \gamma^{2}}{2} \bigl( \| v_{k + 1}\|^{2} - \| v_{k}\|^{2}\bigr)\right] + C_{2} (\varepsilon_{k} - \varepsilon_{k + 1}) \cL_{k} \nonumber \\
        &\leq - \frac{\gamma^{2}}{2} \| v_{k + 1}\|^{2} + \frac{\gamma}{\rho} \varphi_{x^{*}, p^{*}} (\varepsilon_{k + 1}) + \frac{\varrho \gamma^{2}}{1 + \rho} \| v_{k + 1}\| \bigl( \| 2v_{k + 1} - v_{k}\| + \rho \| v_{k}\|\bigr) + \varrho \gamma \| v_{k + 1}\| \| u_{k + 2}\| \nonumber \\
        &\rph{\leq}{} + \varrho\gamma^{2} \| v_{k + 1}\| \bigl(\| v_{k + 1}\| - \| v_{k}\|\bigr) + \varrho\gamma \| v_{k + 1}\| \| u_{k + 1}\| + \frac{\varrho}{2} \| u_{k + 1}\|^{2} + C_{2} (\varepsilon_{k} - \varepsilon_{k + 1}) \cL_{k} \nonumber\\
        &\leq - \left( \frac{1}{2} - \varrho\right) \gamma^{2} \| v_{k + 1}\|^{2} + \frac{\gamma}{\rho} \varphi_{x^{*}, p^{*}}(\varepsilon_{k + 1}) + \frac{\varrho \gamma^{2}}{1 + \rho}\| v_{k + 1}\| \bigl( \| 2v_{k + 1} - v_{k}\| - \| v_{k}\|\bigr) \nonumber\\
        &\rph{\leq}{} + \varrho\gamma \| v_{k + 1}\| \bigl( \| u_{k + 1}\| + \| u_{k + 2}\|\bigr) + \frac{\varrho}{2} \|u_{k + 1}\|^{2} + C_{2} (\varepsilon_{k} - \varepsilon_{k + 1}) \cL_{k}. \label{eq:descent-cL-7}
    \end{align}
    Finally, notice that, by the triangle inequality,
    \begin{equation}\label{eq:descent-cL-8}
        \|2v_{k + 1} - v_{k}\| - \|v_{k}\| \leq 2 \min\bigl\{ \|v_{k + 1}\|, \|v_{k + 1} - v_{k}\| \bigr\}.
    \end{equation}
    Suppose first that $\gamma L_{F} < 1/6$, in which case we have $\gamma L_{F} < \varrho < 1/6$. Using \eqref{eq:descent-cL-8}, we have
    \begin{equation}\label{eq:descent-cL-9}
        \begin{split}
            - \left( \frac{1}{2} - \varrho\right) \gamma^{2}\|v_{k + 1}\|^{2}
            + \frac{\varrho\gamma^{2}}{1 + \rho} \|v_{k + 1}\| \bigl( \|2v_{k + 1} - v_{k}\| - \|v_{k}\|\bigr) &\leq - \left( \frac{1}{2} - \varrho - \frac{2\varrho}{1 + \rho}\right) \gamma^{2}\|v_{k + 1}\|^{2} \\
            &\leq - \left( \frac{1}{2} - 3\varrho\right) \gamma^{2}\|v_{k + 1}\|^{2}.
        \end{split}
    \end{equation}
    Since $1/2 - 3\varrho > 0$, by Young's inequality,
    \begin{equation}\label{eq:descent-cL-10}
        \varrho\gamma\|v_{k + 1}\| \bigl( \|u_{k + 1}\| + \|u_{k + 2}\|\bigr) + \frac{\varrho}{2}\| u_{k + 1}\|^{2} \leq \frac{1}{2} \left( \frac{1}{2} - 3\varrho\right) \gamma^{2}\|v_{k + 1}\|^{2} + C_{2} \bigl( \|u_{k + 1}\|^{2} + \|u_{k + 2}\|^{2}\bigr),
    \end{equation}
    where we enlarge $C_{2}$ if necessary. Inserting \eqref{eq:descent-cL-9} and \eqref{eq:descent-cL-10} into \eqref{eq:descent-cL-7} and multiplying everything by $c - 1$ yields \eqref{eq:descent-cL}, with $C_{1} = \frac{c - 1}{2} \left(\frac{1}{2} - 3\varrho\right)$ and $R_{k + 1} = 0$, after possibly enlarging $C_{2}$ once more.

    Suppose now that $1/6 \leq \gamma L_{F} < 1/2$. Using \eqref{eq:descent-cL-8} again and Young's inequality, in view of $\varrho < 1/2$, we obtain
    \begin{align*}
        &\rph{\leq} \frac{\varrho\gamma^{2}}{1 + \rho} \|v_{k + 1}\| \bigl( \|2v_{k + 1} - v_{k}\| - \|v_{k}\|\bigr) + \varrho\gamma\|v_{k + 1}\| \bigl( \|u_{k + 1}\| + \|u_{k + 2}\|\bigr) \\
        &\leq \varrho\gamma\|v_{k + 1}\| \bigl( 2\gamma\|v_{k + 1} - v_{k}\| + \|u_{k + 1}\| + \|u_{k + 2}\|\bigr) \\
        &\leq \frac{1}{2} \left( \frac{1}{2} - \varrho\right) \gamma^{2}\|v_{k + 1}\|^{2}
        + C_{2} \bigl( \gamma^{2}\|v_{k + 1} - v_{k}\|^{2} + \|u_{k + 1}\|^{2} + \|u_{k + 2}\|^{2}\bigr).
    \end{align*}
    Inserting this estimate into \eqref{eq:descent-cL-7} and multiplying by $c - 1$ yields \eqref{eq:descent-cL} with $R_{k + 1} = \gamma^{2}\|v_{k + 1} - v_{k}\|^{2}$ (again, after possibly enlarging $C_{2}$), which completes the proof.
\end{proof}

\subsection{Proof of Lemma \ref{lem:preliminary-descent-cE}}\label{subsec:proof-lem:preliminary-descent-cE}
\begin{proof}
    Using the definition of $\cE_{k}$ yields 
	\begin{align}
		&\rph{=}{}\cE_{k + 1} - \cE_{k} \nonumber\\
		&= \cA_{k + 1} - \cA_{k} \nonumber\\
		&\rph{=}{} - 2\gamma \Bigl[ \Omega_{k + 1}(k + 1) \langle x_{k + 1} - x_{k}, \Phi_{k + 1}(x_{k + 1}) - \Phi_{k + 1}(w_{k})\rangle - \Omega_{k} k\langle x_{k} - x_{k - 1}, \Phi_{k}(x_{k}) - \Phi_{k}(w_{k - 1})\rangle\Bigr] \nonumber \\
		&\rph{=}{} + \gamma^{4} \bar{L}^{2} c \Bigl[ \Omega_{k + 1}^{\frac{3}{2}} \| v_{k + 1} - v_{k}\|^{2} - \Omega_{k}^{\frac{3}{2}} \| v_{k} - v_{k - 1}\|^{2}\Bigr] \nonumber \\
		&\rph{=}{} + \gamma^{3} \bar{L} \Bigl[ \Omega_{k + 1} (k + 1 + \alpha - c) \| v_{k + 1} - v_{k}\|^{2} - \Omega_{k} (k + \alpha - c) \| v_{k} - v_{k - 1}\|^{2}\Bigr]. \label{eq:descent-cG-1}
	\end{align}
	From Lemma \ref{lem:descent-cA}, and using the notation we introduced at the beginning, 
	\begin{align}
		&\rph{=}{} \cA_{k + 1} - \cA_{k} \nonumber\\
		&= -4 (c - 1) \lambda \gamma \langle x_{k + 1} - x^{*}, v_{k + 1}\rangle + 2 \Bigl[ \omega_{3} k + (\lambda + 1 - \alpha)(\alpha + 1)\Bigr] \| x_{k + 1} - x_{k}\|^{2} \nonumber \\
		&\rph{=}{} + 2\gamma (\omega_{1} k + \omega_{2}) \langle x_{k + 1} - x_{k}, v_{k + 1}\rangle - \gamma^{2} (k + \alpha) \Omega_{k} \| v_{k + 1} - v_{k}\|^{2} - 2\gamma (k + \alpha) \Omega_{k} \langle x_{k + 1} - x_{k}, v_{k + 1} - v_{k}\rangle \nonumber \\
		&\rph{=}{} + \gamma^{2} \Bigl[ \omega_{4} k + (1 - c)(2c + s) + s\omega_{6}\Bigr] \| v_{k + 1}\|^{2} \nonumber \\
		&\leq - 4(c - 1) \lambda \gamma \langle x_{k + 1} - x^{*}, v_{k + 1}\rangle + 2\omega_{3} k \| x_{k + 1} - x_{k}\|^{2} + \gamma^{2} (\omega_{4} k + s \omega_{6}) \| v_{k + 1}\|^{2} \nonumber\\
		&\rph{\leq}{} + 2\gamma (\omega_{1} k + \omega_{2}) \langle x_{k + 1} - x_{k}, v_{k + 1}\rangle - \gamma^{2}(k + \alpha) \Omega_{k} \| v_{k + 1} - v_{k}\|^{2} - 2\gamma (k + \alpha) \Omega_{k} \langle x_{k + 1} - x_{k}, v_{k + 1} - v_{k}\rangle, \label{eq:descent-cG-2} 
	\end{align}
	where the inequality is due to $0 < \lambda < \alpha - 1$ and $1 < c$. Plugging \eqref{eq:descent-cG-2} back into \eqref{eq:descent-cG-1} gives 
	\begin{align}
		&\rph{\leq}{}\cE_{k + 1} - \cE_{k} \nonumber\\
		&\leq -4 (c - 1) \lambda\gamma \langle x_{k + 1} - x^{*}, v_{k + 1}\rangle - 2\gamma (k + \alpha) \Omega_{k} \langle x_{k + 1} - x_{k}, v_{k + 1} - v_{k}\rangle \nonumber \\
		&\rph{\leq}{} - 2\gamma \Bigl[ \Omega_{k + 1} (k + 1) \langle x_{k + 1} - x_{k}, \Phi_{k + 1}(x_{k + 1}) - \Phi_{k + 1}(w_{k})\rangle - \Omega_{k} k\langle x_{k} - x_{k - 1}, \Phi_{k}(x_{k}) - \Phi_{k}(w_{k - 1})\rangle\Bigr] \nonumber \\
		&\rph{\leq}{} + \gamma^{4} \bar{L}^{2} c \Bigl[ \Omega_{k + 1}^{\frac{3}{2}} \| v_{k + 1} - v_{k}\|^{2} - \Omega_{k}^{\frac{3}{2}} \| v_{k} - v_{k - 1}\|^{2}\Bigr] \nonumber \\
		&\rph{\leq}{} + \gamma^{3} \bar{L} \Bigl[ \Omega_{k + 1} (k + 1 + \alpha - c) \| v_{k + 1} - v_{k}\|^{2} - \Omega_{k} (k + \alpha - c) \| v_{k} - v_{k - 1}\|^{2}\Bigr] \nonumber \\
		&\rph{\leq}{} + 2\gamma (\omega_{1}k + \omega_{2}) \langle x_{k + 1} - x_{k}, v_{k + 1}\rangle + 2\omega_{3} k \| x_{k + 1} - x_{k}\|^{2} + \gamma^{2} (\omega_{4}k + s\omega_{6}) \| v_{k + 1}\|^{2} \nonumber\\
		&\rph{\leq}{} - \gamma^{2} (k + \alpha) \Omega_{k} \| v_{k + 1} - v_{k}\|^{2}. \label{eq:descent-cG-3}
	\end{align}
	We focus on the first two inner product terms of \eqref{eq:descent-cG-3}. First, from the Cauchy--Schwarz and Young's inequalities and \eqref{eq:alg-facts-6}, we obtain
	\begin{align}
		&\rph{=}{} {-}4 (c - 1) \lambda\gamma \langle x_{k + 1} - x^{*}, v_{k + 1} \rangle = - 4 (c - 1) \lambda\gamma \langle x_{k + 1} - x^{*}, \Phi_{k + 1}(w_{k}) + \xi_{k + 1}\rangle \nonumber\\
		&= - 4 (c - 1) \lambda\gamma \langle x_{k + 1} - x^{*}, \Phi_{k + 1}(x_{k + 1}) + \xi_{k + 1}\rangle + 4 (c - 1) \lambda\gamma \langle x_{k + 1} - x^{*}, \Phi_{k + 1}(x_{k + 1}) - \Phi_{k + 1}(w_{k})\rangle \nonumber \\
		&\leq - 4 (c - 1) \lambda\gamma \langle x_{k + 1} - x^{*}, \Phi_{k + 1}(x_{k + 1}) + \xi_{k + 1}\rangle + 4 (c - 1) \lambda\gamma \| x_{k + 1} - x^{*}\| \| v_{k + 1} - v_{k}\| \nonumber\\
		&\leq - 4 (c - 1) \lambda\gamma \langle x_{k + 1} - x^{*}, \Phi_{k + 1}(x_{k + 1}) + \xi_{k + 1}\rangle + \frac{4 (c - 1)^{2}}{(k + 1)^{\frac{3}{2}}} \lambda^{2} \| x_{k + 1} - x^{*}\|^{2} \nonumber\\
		&\rph{\leq}{} + \gamma^{2} (k + 1)^{\frac{3}{2}} \| v_{k + 1} - v_{k}\|^{2}. \label{eq:descent-cG-4}
	\end{align}
    Recall the decomposition $\xi_{k} = \xi_{\hat{F}, k} + \varepsilon_{k} \xi_{\hat{G}, k}$ given in \eqref{eq:def-xi}. Define  
	\[
		\tilde{\xi}_{k} := \xi_{\hat{F}, k} + \varepsilon_{k + 1} \xi_{\hat{G}, k} \in \Psi_{k + 1}(x_{k}).
	\]
	We use the monotonicity of $\Phi_{k + 1} + \Psi_{k + 1}$, add and subtract $\Phi_{k}(x_{k}) + \xi_{k}$ and take into account that 
	\[
		\Phi_{k}(x_{k}) + \xi_{k} - (\Phi_{k + 1}(x_{k}) + \tilde{\xi}_{k}) = (\varepsilon_{k} - \varepsilon_{k + 1}) (G(x_{k}) + \xi_{\hat{G}, k}) = (\varepsilon_{k} - \varepsilon_{k + 1}) g_{k}
	\]
	and write, recalling the definition for $v_{k}$ and \eqref{eq:alg-facts-4}, 
	\begin{align}
		&\rph{\leq}{} {-}2\gamma (k + \alpha) \Omega_{k} \langle x_{k + 1} - x_{k}, v_{k + 1} - v_{k}\rangle = - 2\gamma (k + \alpha) \Omega_{k} \langle x_{k + 1} - x_{k}, \Phi_{k + 1}(w_{k}) + \xi_{k + 1} - \Phi_{k}(w_{k - 1}) - \xi_{k}\rangle\nonumber \\
		&\leq - 2\gamma (k + \alpha) \Omega_{k} \langle x_{k + 1} - x_{k}, \Phi_{k + 1}(w_{k}) + \xi_{k + 1} - \Phi_{k}(w_{k - 1}) - \xi_{k}\rangle \nonumber\\
		&\rph{\leq}{} + 2\gamma (k + \alpha) \Omega_{k} \langle x_{k + 1} - x_{k}, \Phi_{k + 1}(x_{k + 1}) + \xi_{k + 1} - \Phi_{k + 1}(x_{k}) - \tilde{\xi}_{k}\rangle \nonumber \\
		&= - 2\gamma (k + \alpha) \Omega_{k} \langle x_{k + 1} - x_{k}, \Phi_{k + 1}(w_{k}) + \xi_{k + 1} - \Phi_{k}(w_{k - 1}) - \xi_{k}\rangle \nonumber\\
		&\rph{=}{} + 2\gamma (k + \alpha) \Omega_{k} \langle x_{k + 1} - x_{k}, \Phi_{k + 1}(x_{k + 1}) + \xi_{k + 1} - \Phi_{k}(x_{k}) - \xi_{k}\rangle \nonumber \\
		&\rph{=}{} + 2\gamma (k + \alpha) \Omega_{k} (\varepsilon_{k} - \varepsilon_{k + 1}) \langle x_{k + 1} - x_{k}, g_{k}\rangle \nonumber\\
		&= 2\gamma (k + \alpha) \Omega_{k} \langle x_{k + 1} - x_{k}, \Phi_{k + 1}(x_{k + 1}) - \Phi_{k + 1}(w_{k})\rangle - 2\gamma (k + \alpha) \Omega_{k} \langle x_{k + 1} - x_{k}, \Phi_{k}(x_{k}) - \Phi_{k}(w_{k - 1})\rangle\nonumber \\
		&\rph{=}{} + 2\gamma (k + \alpha) \Omega_{k} (\varepsilon_{k} - \varepsilon_{k + 1}) \langle x_{k + 1} - x_{k}, g_{k}\rangle \nonumber \\
		&= 2\gamma (k + \alpha) \Omega_{k} \langle x_{k + 1} - x_{k}, \Phi_{k + 1}(x_{k + 1}) - \Phi_{k + 1}(w_{k})\rangle - 2\gamma \Omega_{k} k \langle x_{k} - x_{k - 1}, \Phi_{k}(x_{k}) - \Phi_{k}(w_{k - 1})\rangle \nonumber \\
		&\rph{=}{} + 2\gamma^{2} c \Omega_{k} \langle v_{k + 1}, \Phi_{k}(x_{k}) - \Phi_{k}(w_{k - 1})\rangle + 2\gamma^{2} (k + \alpha - c) \Omega_{k} \langle v_{k + 1} - v_{k}, \Phi_{k}(x_{k}) - \Phi_{k}(w_{k - 1})\rangle\nonumber \\
		&\rph{=}{} + 2\gamma (k + \alpha) \Omega_{k} (\varepsilon_{k} - \varepsilon_{k + 1})\langle x_{k + 1} - x_{k}, g_{k}\rangle \nonumber \\
		&= 2\gamma \Bigl[ \Omega_{k + 1} (k + 1) \langle x_{k + 1} - x_{k}, \Phi_{k + 1}(x_{k + 1}) - \Phi_{k + 1}(w_{k})\rangle - \Omega_{k} k \langle x_{k} - x_{k - 1}, \Phi_{k}(x_{k}) - \Phi_{k}(w_{k - 1})\rangle\Bigr] \nonumber \\
		&\rph{=}{} + 2\gamma (\omega_{5}(k + 1) + \omega_{7}) \langle x_{k + 1} - x_{k}, \Phi_{k + 1}(x_{k + 1}) - \Phi_{k + 1}(w_{k})\rangle + 2\gamma^{2} c \Omega_{k} \langle v_{k + 1}, \Phi_{k}(x_{k}) - \Phi_{k}(w_{k - 1})\rangle \nonumber \\
		&\rph{=}{} + 2\gamma^{2} (k + \alpha - c) \Omega_{k} \langle v_{k + 1} - v_{k}, \Phi_{k}(x_{k}) - \Phi_{k}(w_{k - 1})\rangle + 2\gamma (k + \alpha) \Omega_{k} (\varepsilon_{k} - \varepsilon_{k + 1})\langle x_{k + 1} - x_{k}, g_{k}\rangle. \label{eq:descent-cG-5}
	\end{align}
	By using Young's inequality, \eqref{eq:alg-facts-6} and the fact that $\omega_{5}, \omega_{7} > 0$, we get 
	\begin{align}
		&\rph{\leq}{} 2\gamma (\omega_{5}(k + 1) + \omega_{7}) \langle x_{k + 1} - x_{k}, \Phi_{k + 1}(x_{k + 1}) - \Phi_{k + 1}(w_{k})\rangle \nonumber \\
		&\leq \sqrt{\omega_{5}(k + 1) + \omega_{7}} \Bigl[ \| x_{k + 1} - x_{k}\|^{2} + \gamma^{2} (\omega_{5}(k + 1) + \omega_{7}) \| \Phi_{k + 1}(x_{k + 1}) - \Phi_{k + 1}(w_{k})\|^{2}\Bigr] \nonumber \\
		&\leq \sqrt{\omega_{5}(k + 1) + \omega_{7}} \Bigl[ \| x_{k + 1} - x_{k}\|^{2} + \gamma^{2} (\omega_{5}(k + 1) + \omega_{7}) \| v_{k + 1} - v_{k}\|^{2}\Bigr] \label{eq:descent-cG-6}
	\end{align}
	and 
	\begin{align}
		2\gamma^{2} c \Omega_{k} \langle v_{k + 1}, \Phi_{k}(x_{k}) - \Phi_{k}(w_{k - 1})\rangle &\leq \gamma^{2} c \Bigl[ \Omega_{k}^{\frac{3}{2}} \| \Phi_{k}(x_{k}) - \Phi_{k}(w_{k - 1})\|^{2} + \sqrt{\Omega_{k}} \| v_{k + 1}\|^{2} \Bigr] \nonumber \\
		&\leq \gamma^{2} c \Bigl[ \gamma^{2} \bar{L}^{2} \Omega_{k}^{\frac{3}{2}} \| v_{k} - v_{k - 1}\|^{2} + \sqrt{\Omega_{k}} \| v_{k + 1}\|^{2}\Bigr] \nonumber \\
		&= -\gamma^{4} \bar{L}^{2} c \Bigl[ \Omega_{k + 1}^{\frac{3}{2}} \| v_{k + 1} - v_{k}\|^{2} - \Omega_{k}^{\frac{3}{2}} \| v_{k} - v_{k - 1}\|^{2}\Bigr] \nonumber \\
		&\rph{=}{} + \gamma^{4} \bar{L}^{2} c \Omega_{k + 1}^{\frac{3}{2}} \| v_{k + 1} - v_{k}\|^{2} + \gamma^{2} c \sqrt{\Omega_{k}} \| v_{k + 1}\|^{2}. \label{eq:descent-cG-7}
	\end{align}
	Additionally, 
	\begin{align}
		&\rph{\leq}{} 2\gamma^{2} \Omega_{k} (k + \alpha - c) \langle v_{k + 1} - v_{k}, \Phi_{k}(x_{k}) - \Phi_{k}(w_{k - 1})\rangle \nonumber \\
		&\leq 2\gamma^{3} \bar{L} \Omega_{k} (k + \alpha - c) \| v_{k + 1} - v_{k}\| \| v_{k} - v_{k - 1}\| \nonumber \\
		&\leq \gamma^{3} \bar{L} \Omega_{k} (k + \alpha - c) \Bigl[ \| v_{k + 1} - v_{k}\|^{2} + \| v_{k} - v_{k - 1}\|^{2}\Bigr] \nonumber\\
		&\leq -\gamma^{3} \bar{L} \Bigl[ \Omega_{k + 1} (k + 1 + \alpha - c) \| v_{k + 1} - v_{k}\|^{2} - \Omega_{k} (k + \alpha -  c) \| v_{k} - v_{k - 1}\|^{2}\Bigr] \nonumber \\
		&\rph{\leq}{} + 2\gamma^{3} \bar{L} \Omega_{k + 1} (k + 1 + \alpha - c) \| v_{k + 1} - v_{k}\|^{2}. \label{eq:descent-cG-8}
	\end{align}
	Now, we plug \eqref{eq:descent-cG-6}, \eqref{eq:descent-cG-7} and \eqref{eq:descent-cG-8} back into \eqref{eq:descent-cG-5} and add the resulting inequality to \eqref{eq:descent-cG-4}, which gives us
	\begin{align}
		&\rph{\leq}{} {-}4 (c - 1) \lambda \gamma \langle x_{k + 1} - x^{*}, v_{k + 1}\rangle - 2 \gamma (k + \alpha)\Omega_{k} \langle x_{k + 1} - x_{k}, v_{k + 1} - v_{k}\rangle \nonumber \\
		&\leq 2\gamma \Bigl[ \Omega_{k + 1} (k + 1) \langle x_{k + 1} - x_{k}, \Phi_{k + 1}(x_{k + 1}) - \Phi_{k + 1}(w_{k})\rangle - \Omega_{k} k \langle x_{k} - x_{k - 1}, \Phi_{k}(x_{k}) - \Phi_{k}(w_{k - 1})\rangle\Bigr] \nonumber \\
		&\rph{\leq}{} - \gamma^{4} \bar{L}^{2} c \Bigl[ \Omega_{k + 1}^{\frac{3}{2}} \| v_{k + 1} - v_{k}\|^{2} - \Omega_{k}^{\frac{3}{2}} \| v_{k} - v_{k - 1}\|^{2}\Bigr] \nonumber \\
		&\rph{\leq}{} -\gamma^{3} \bar{L} \Bigl[ \Omega_{k + 1} (k + 1 + \alpha - c) \| v_{k + 1} - v_{k}\|^{2} - \Omega_{k} (k + \alpha -  c) \| v_{k} - v_{k - 1}\|^{2}\Bigr] \nonumber \\
		&\rph{\leq}{} - 4 (c - 1) \lambda\gamma \langle x_{k + 1} - x^{*}, \Phi_{k + 1}(x_{k + 1}) + \xi_{k + 1}\rangle + \frac{4 (c - 1)^{2}}{(k + 1)^{\frac{3}{2}}}\lambda^{2} \| x_{k + 1} - x^{*}\|^{2} \nonumber\\
		&\rph{\leq}{} + \gamma^{2}\Bigl[ (k + \alpha)\Omega_{k} - \mu_{k}\Bigr] \| v_{k + 1} - v_{k}\|^{2} + \sqrt{\omega_{5}(k + 1) + \omega_{7}} \| x_{k + 1} - x_{k}\|^{2} + \gamma^{2} c \sqrt{\Omega_{k}} \| v_{k + 1}\|^{2} \nonumber\\
		&\rph{\leq}{} + 2\gamma (k + \alpha) \Omega_{k} (\varepsilon_{k} - \varepsilon_{k + 1}) \langle x_{k + 1} - x_{k}, g_{k}\rangle, \label{eq:descent-cG-9}
	\end{align}
	where 
	\begin{align*}
		\mu_{k} &= (k + \alpha)\Omega_{k} - 2\gamma \bar{L} \Omega_{k + 1} (k + 1 + \alpha - c) - (k + 1)^{\frac{3}{2}} - (\omega_{5} (k + 1) + \omega_{7})^{\frac{3}{2}} - \gamma^{2} \bar{L}^{2} c \Omega_{k + 1}^{\frac{3}{2}} \\
		&= t (1 - 2\gamma \bar{L}) k^{2} + (2\omega_{6} + t \alpha) k + 2\omega_{6}\alpha \\
		&\rph{=}{} - 2\gamma\bar{L} \Bigl[ \Bigl( 2(t + 2\omega_{6}) - s\omega_{6}\Bigr)k + (t + 2\omega_{6})(\alpha + 1 - c)\Bigr] - (k + 1)^{\frac{3}{2}} \\
		&\rph{=}{} -\bigl( \omega_{5}(k + 1) + \omega_{7}\bigr)^{\frac{3}{2}} - \gamma^{2} \bar{L}^{2} c \Omega_{k + 1}^{\frac{3}{2}}.
	\end{align*}
	We now substitute \eqref{eq:descent-cG-9} into \eqref{eq:descent-cG-3}, and this yields the desired estimate. 
\end{proof}

\subsection{Proof of Lemma \ref{lem:lower-bound-descent-cE}}\label{subsec:proof-lem:lower-bound-descent-cE}
\begin{proof}
    (i) Let $k \geq 1$. First of all, we rewrite $\cA_{k}$. Developing the term $\frac{1}{2} \| V_{k}\|^{2}$ gives 
    \begin{equation*}
        \begin{split}
            \frac{1}{2} \| V_{k}\|^{2} &= 2\lambda^{2} \| x_{k} - x^{*}\|^{2} + 2k^{2} \| x_{k} - x_{k - 1}\|^{2} + \frac{s^{2} \gamma^{2} k^{2}}{2} \| v_{k}\|^{2} \\
            &\rph{=}{} + 4\lambda k \langle x_{k} - x^{*}, x_{k} - x_{k - 1}\rangle + 2s\lambda \gamma k \langle x_{k} - x^{*}, v_{k}\rangle + 2s \gamma k^{2} \langle x_{k} - x_{k - 1}, v_{k}\rangle.
        \end{split}
    \end{equation*}
    Adding the rest of the terms of $\cA_{k}$ and recalling that $\Omega_{k} = tk + 2\omega_{6}$ gives the following coefficients: 
    \begin{align*}
        2\lambda^{2} + 2\lambda (\alpha - 1 - \lambda) &= 2\lambda (\alpha - 1), \\
        2s\lambda \gamma k + 2\lambda \gamma (tk + 2(\alpha - c)) &= 4\lambda \gamma (k + \alpha - c), \\
        \frac{\gamma^{2}}{2} \Bigl[ s^{2} k^{2} + (tk + 2\omega_{6})(sk + 2c)\Bigr] &= s \gamma^{2} k^{2} + \gamma^{2} \bigl[ (tc + s\omega_{6})k + 2\omega_{6}c\bigr].
    \end{align*}
    This results in 
    \begin{align*}
        \cA_{k} &= 2\lambda (\alpha - 1) \| x_{k} - x^{*}\|^{2} \\
        &\rph{=}{} + 2k^{2} \| x_{k} - x_{k - 1}\|^{2} + 2s \gamma k^{2} \langle x_{k} - x_{k - 1}, v_{k}\rangle + s\gamma^{2} k^{2} \| v_{k}\|^{2} \\
        &\rph{=}{} + 4\lambda k \bigl\langle x_{k} - x^{*}, x_{k} - x_{k - 1} + \gamma v_{k}\bigr\rangle \\
        &\rph{=}{} + 4\lambda \omega_{6} \gamma \langle x_{k} - x^{*}, v_{k}\rangle \\
        &\rph{=}{} + \gamma^{2} \bigl[ (tc + s\omega_{6})k + 2\omega_{6}c\bigr] \| v_{k}\|^{2}.
    \end{align*}
    Now, use that 
    \begin{equation*}
        2k^{2} \| x_{k} - x_{k - 1}\|^{2} + 2s \gamma k^{2} \langle x_{k} - x_{k - 1}, v_{k}\rangle + s\gamma^{2} k^{2} \| v_{k}\|^{2} = s k^{2} \bigl\| x_{k} - x_{k - 1} + \gamma v_{k}\bigr\|^{2} + tk^{2} \| x_{k} - x_{k - 1}\|^{2}
    \end{equation*}
    and complete the square
    \begin{equation*}
        \begin{split}
            &\rph{=}{} sk^{2} \bigl\| x_{k} - x_{k - 1} + \gamma v_{k}\bigr\|^{2} + 4\lambda k \bigl\langle x_{k} - x^{*}, x_{k} - x_{k - 1} + \gamma v_{k}\bigr\rangle \\
            &= s \left\| k \bigl( x_{k} - x_{k - 1} + \gamma v_{k}\bigr) + \frac{2\lambda}{s}(x_{k} - x^{*})\right\|^{2} - \frac{4\lambda^{2}}{s} \| x_{k} - x^{*}\|^{2}
        \end{split}
    \end{equation*}
    to get 
    \begin{equation}\label{eq:coercive-cG-1}
        \begin{split}
            \cA_{k} &= s \left\| k \bigl( x_{k} - x_{k - 1} + \gamma v_{k}\bigr) + \frac{2\lambda}{s} (x_{k} - x^{*})\right\|^{2} + 2\lambda \left(\alpha - 1 - \frac{2\lambda}{s}\right) \| x_{k} - x^{*}\|^{2} + tk^{2} \| x_{k} - x_{k - 1}\|^{2} \\
            &\rph{=}{} + 4\lambda \omega_{6} \gamma \langle x_{k} - x^{*}, v_{k}\rangle + \gamma^{2} \bigl[ (tc + s\omega_{6}) k + 2\omega_{6} c\bigr] \| v_{k}\|^{2}. 
        \end{split}
    \end{equation}
    Now, for $k$ large enough, recalling the definition of $\cE_{k}$ and \eqref{eq:alg-facts-6} in Lemma \ref{lem:algorithm-facts}, we use Young's inequality and write 
    \begin{align*}
        &\rph{\leq}{} 2\gamma \Omega_{k} k \bigl| \bigl\langle x_{k} - x_{k - 1}, \Phi_{k}(x_{k}) - \Phi_{k}(w_{k - 1})\bigr\rangle\bigr| \\
        &\leq 2\gamma^{2} \bar{L} \Omega_{k} k \| x_{k} - x_{k - 1}\| \| v_{k} - v_{k - 1}\| \\
        &\leq \frac{2\gamma \bar{L}\Omega_{k}}{k + \alpha - c} k^{2} \| x_{k} - x_{k - 1}\|^{2} + \frac{\gamma^{3} \bar{L} \Omega_{k} (k + \alpha - c)}{2} \| v_{k} - v_{k - 1}\|^{2}. 
    \end{align*}
    We combine the previous estimate with \eqref{eq:coercive-cG-1}, and after dropping some nonnegative terms we arrive at 
    \begin{align}
        \cE_{k} &\geq s \left\| k \bigl( x_{k} - x_{k - 1} + \gamma v_{k}\bigr) + \frac{2\lambda}{s}(x_{k} - x^{*})\right\|^{2} + 2\lambda \left( \alpha - 1 - \frac{2\lambda}{s}\right) \| x_{k} - x^{*}\|^{2} \nonumber\\
        &\rph{\geq}{} + \left( t - \frac{2\gamma \bar{L} \Omega_{k}}{k + \alpha - c}\right) k^{2} \| x_{k} - x_{k - 1}\|^{2} + \frac{\gamma^{3} \bar{L} \Omega_{k} (k + \alpha - c)}{2} \| v_{k} - v_{k - 1}\|^{2} \nonumber\\
        &\rph{\geq}{} + 4\lambda \omega_{6} \gamma \langle x_{k} - x^{*}, v_{k}\rangle. \label{eq:coercive-cG-2}
    \end{align}
    Recalling that $\Omega_{k} = tk + 2\omega_{6}$, we get 
    \begin{align*}
        t - \frac{2\gamma \bar{L} \Omega_{k}}{k + \alpha - c} = t(1 - 2\gamma \bar{L}) - \frac{2\gamma \bar{L}s\omega_{6}}{k + \alpha - c} &\geq \frac{t(1 - 2\gamma \bar{L})}{2}, \\
        \frac{\gamma^{3} \bar{L} \Omega_{k} (k + \alpha - c)}{2} &\geq \frac{\gamma^{3} \bar{L} t}{2} k^{2}
    \end{align*}
    for large enough $k$, so from \eqref{eq:coercive-cG-2} we get 
    \begin{equation}\label{eq:coercive-cG-4}
        \begin{split}
            \cE_{k} &\geq s \left\| k \bigl( x_{k} - x_{k - 1} + \gamma v_{k}\bigr) + \frac{2\lambda}{s}(x_{k} - x^{*})\right\|^{2} + 2\lambda \left( \alpha - 1 - \frac{2\lambda}{s}\right) \| x_{k} - x^{*}\|^{2} \\
            &\rph{\geq}{} + \frac{t(1 - 2\gamma \bar{L})}{2} k^{2} \| x_{k} - x_{k - 1}\|^{2} + \frac{\gamma^{3}\bar{L} t}{2} k^{2} \| v_{k} - v_{k - 1}\|^{2} + 4\lambda \omega_{6} \gamma \langle x_{k} - x^{*}, v_{k}\rangle.
        \end{split}
    \end{equation} 
    We now want to absorb the term corresponding to $\langle x_{k} - x^{*}, v_{k}\rangle$ into the other norm-squared terms. By using Young's inequality we obtain 
    \begin{equation}\label{eq:coercive-cG-3}
        4\lambda \omega_{6} \gamma | \langle x_{k} - x^{*}, v_{k}\rangle| \leq \frac{4\lambda\omega_{6} \gamma}{k} \|x_{k} - x^{*}\| k \| v_{k}\| \leq \frac{2\lambda\omega_{6} \gamma}{k} \bigl( \| x_{k} - x^{*}\|^{2} + k^{2} \|v_{k}\|^{2} \bigr).
    \end{equation}
    Notice that 
    \[
        2\lambda \left( \alpha - 1 - \frac{2\lambda}{s}\right) - \frac{2\lambda \omega_{6} \gamma}{k} > \lambda \left( \alpha - 1 - \frac{2\lambda}{s}\right) > 0
    \]
    for $k$ large enough. Thus, combining the previous statement with \eqref{eq:coercive-cG-3} and \eqref{eq:coercive-cG-4} yields the existence of a constant $\kappa_{2} > 0$ such that 
    \begin{equation}\label{eq:coercive-cG-5}
        \begin{split}
            \cE_{k} &\geq \kappa_{2} \Biggl(\left\| k \bigl( x_{k} - x_{k - 1} + \gamma v_{k}\bigr) + \frac{2\lambda}{s}(x_{k} - x^{*})\right\|^{2} \\
            &\rph{\geq}{} \qquad \qquad + \| x_{k} - x^{*}\|^{2} + k^{2} \| x_{k} - x_{k - 1}\|^{2} + k^{2} \| v_{k} - v_{k - 1}\|^{2}\Biggr) - \frac{2\lambda \omega_{6} \gamma}{k} \cdot k^{2} \| v_{k}\|^{2}. 
        \end{split}
    \end{equation}
    Since 
    \[
        \gamma k v_{k} = \left[ k \bigl( x_{k} - x_{k - 1} + \gamma v_{k}\bigr) + \frac{2\lambda}{s} (x_{k} - x^{*})\right] - k(x_{k} - x_{k - 1}) - \frac{2\lambda}{s} (x_{k} - x^{*}), 
    \]
    Young's inequality once again entails
    \[
        \gamma^{2} k^{2} \| v_{k}\|^{2} \leq 3 \left\| k \bigl( x_{k} - x_{k - 1} + \gamma v_{k}\bigr) + \frac{2\lambda}{s} (x_{k} - x^{*})\right\|^{2} + 3 k^{2} \| x_{k} - x_{k - 1}\|^{2} + \frac{12 \lambda^{2}}{s^{2}} \| x_{k} - x^{*}\|^{2}. 
    \]
    Combining this upper bound with \eqref{eq:coercive-cG-5} means that by possibly redefining $\kappa_{2}$, we obtain 
    \[
        \cE_{k} \geq \kappa_{2} \Bigl( \|x_{k} - x^{*}\|^{2} + k^{2} \| x_{k} - x_{k - 1}\|^{2} + k^{2} \| v_{k}\|^{2} + k^{2} \| v_{k} - v_{k - 1}\|^{2}\Bigr) - \frac{2\lambda \omega_{6} \gamma}{k} \cdot k^{2} \| v_{k}\|^{2}.
    \]
    Since we eventually have $\kappa_{2} - \frac{2\lambda \omega_{6} \gamma}{k} > \frac{\kappa_{2}}{2}$, our desired lower bound follows after possibly redefining $\kappa_{2} > 0$ once more. 

    (ii) From the descent estimate obtained in Lemma \ref{lem:preliminary-descent-cE}, we first bound the quantity involving $\langle x_{k + 1} - x^{*}, \Phi_{k + 1}(x_{k + 1}) + \xi_{k + 1}\rangle$ using part (iv) of Lemma \ref{lem:assumptions-disc}. Second, we use the $\lambda = \alpha - c$, $t = 2 - s$ and $\theta$ choices from Lemma \ref{lem:quad-inequality} to eliminate the term of indefinite sign involving $\langle x_{k + 1} - x_{k}, v_{k + 1}\rangle$. We are left with 
    \begin{align}
        \cE_{k + 1} - \cE_{k} &\leq \frac{4(c - 1)^{2} \lambda^{2}}{(k + 1)^{\frac{3}{2}}} \| x_{k + 1} - x^{*}\|^{2} + 4(c - 1) \lambda \gamma \varphi_{x^{*}, p^{*}}(\varepsilon_{k + 1}) - \gamma^{2}\mu_{k} \| v_{k + 1} - v_{k}\|^{2} \nonumber\\
        &\rph{\leq}{} + 2(1 - \theta) \Bigl( \omega_{3}k + \sqrt{\omega_{5}(k + 1) + \omega_{7}}\Bigr) \| x_{k + 1} - x_{k}\|^{2} \nonumber\\
        &\rph{\leq}{} + \gamma^{2}(1 - \theta) \Bigl( \omega_{4} k + c\sqrt{\Omega_{k}} + s\omega_{6}\Bigr) \| v_{k + 1}\|^{2} \nonumber\\
        &\rph{\leq}{} + 2\gamma (k + \alpha) \Omega_{k} (\varepsilon_{k} - \varepsilon_{k + 1}) \langle x_{k + 1} - x_{k}, g_{k}\rangle. \label{eq:final-descent-cG-1}
    \end{align}
    Recalling the leading coefficient in the formula for $\mu_{k}$, as well as the fact that $\omega_{3}, \omega_{4} < 0$, for large enough $k$ we have the inequalities
    \begin{align}
        - \gamma^{2}\mu_{k} &\leq - \frac{\gamma^{2} t(1 - 2\gamma \bar{L})}{2} k^{2}, \nonumber\\
        2(1 - \theta) \Bigl( \omega_{3} k + \sqrt{\omega_{5}(k + 1) + \omega_{7}}\Bigr) &\leq (1 - \theta) \omega_{3} k, \nonumber\\
        \gamma^{2}(1 - \theta) \Bigl( \omega_{4}k + c\sqrt{\Omega_{k}} + s \omega_{6}\Bigr) &\leq \frac{ (1 - \theta) \gamma^{2} \omega_{4}}{2} k. \label{eq:final-descent-cG-2}
    \end{align}
    Additionally, by using Young's inequality, we obtain 
    \begin{equation}
        \begin{split}
            2 \gamma (k + \alpha) \Omega_{k} (\varepsilon_{k} - \varepsilon_{k + 1}) | \langle x_{k + 1} - x_{k}, g_{k}\rangle| &\leq -\frac{(1 - \theta) \omega_{3}}{2} k \| x_{k + 1} - x_{k}\|^{2} - \frac{4 \gamma^{2} (k + \alpha)^{2} \Omega_{k}^{2}}{2 (1 - \theta) \omega_{3} k} (\varepsilon_{k} - \varepsilon_{k + 1})^{2} \| g_{k}\|^{2} \\
            &\leq - \frac{(1 - \theta) \omega_{3}}{2} k \| x_{k + 1} - x_{k}\|^{2} + C_{3} k^{3} (\varepsilon_{k} - \varepsilon_{k + 1})^{2} \|g_{k}\|^{2} \label{eq:final-descent-cG-3}
        \end{split}
    \end{equation}
    for large enough $k$, recalling that $\Omega_{k}^{2} = \mathcal{O}(k^{2})$ as $k\to +\infty$. Now, we substitute the bounds \eqref{eq:final-descent-cG-2} and \eqref{eq:final-descent-cG-3} into \eqref{eq:final-descent-cG-1} to obtain the desired estimate. 
\end{proof}

\section{Auxiliary results}
We give both the continuous- and discrete-time versions of the weighted Cesàro theorem. The discrete version can be seen as a corollary of the Silverman--Toeplitz Lemma. 

\begin{lemma}\label{lem:Cesaro-cont}
    Let $a: [t_{0}, +\infty) \to \R$ and $b : [t_{0}, +\infty) \to (0, +\infty)$ be functions such that $t\mapsto b(t)$ and $t\mapsto a(t)b(t)$ are locally integrable. Furthermore, assume that $\lim_{t\to +\infty} a(t) = L \in \R$, and that $\chi(t) := \int_{t_{0}}^{t} b(s) ds \to +\infty$ as $t\to +\infty$. Then, 
    \[
        \lim_{t\to +\infty} \frac{1}{\chi(t)} \int_{t_{0}}^{t} b(s) a(s) ds = L. 
    \]
\end{lemma}
\begin{proof}
    Since $\lim_{t\to +\infty} a(t) = L$, let $\varepsilon > 0$ and choose $t_{1} > t_{0}$ such that for $t \geq t_{1}$, we have $|a(t) - L| \leq \varepsilon$. Then, for $t \geq t_{1}$, we have  
    \begin{align*}
        \left| \frac{1}{\chi(t)} \int_{t_{0}}^{t} b(s) (a(s) - L) ds\right| &\leq \frac{1}{\chi(t)} \int_{t_{0}}^{t_{1}} b(s) |a(s) - L| ds + \frac{1}{\chi(t)} \int_{t_{1}}^{t} b(s) |a(s) - L| ds \\
        &\leq \frac{1}{\chi(t)} \int_{t_{0}}^{t_{1}} b(s) |a(s) - L| ds + \frac{\varepsilon(\chi(t) - \chi(t_{1}))}{\chi(t)}. 
    \end{align*}
    Thus, using that $\lim_{t\to +\infty} \chi(t) = +\infty$ and the local integrability assumption, we obtain 
    \[
        \limsup_{t\to +\infty} \left|\frac{1}{\chi(t)} \int_{t_{0}}^{t} b(s) (a(s) - L) ds\right| \leq \varepsilon. 
    \]
    Since $\varepsilon > 0$ was arbitrary, our claim follows. 
\end{proof}

\begin{lemma}\label{lem:Cesaro-disc}
    Let $(a_{k})_{k\geq 1}$ and $(b_{k})_{k\geq 1}$ be sequences of real and positive numbers, respectively. Assume that $\lim_{k\to +\infty} a_{k} = L \in \R$, and that $\chi_{k}:= \sum_{j = 1}^{k} b_{j} \to +\infty$ as $k\to +\infty$. Then, 
    \[
        \lim_{k\to +\infty} \frac{1}{\chi_{k}} \sum_{j = 1}^{k} b_{j} a_{j} = L. 
    \]
\end{lemma}
\begin{proof}
    The proof proceeds exactly as the one for the previous lemma, since the sum can be similarly split: 
    \[
        \left| \frac{1}{\chi_{k}} \sum_{j = 1}^{k} b_{j} (a_{j} - L)\right| \leq \frac{1}{\chi_{k}} \sum_{j = 1}^{k_{1} - 1} b_{j} |a_{j} - L| + \frac{\varepsilon (\chi_{k} - \chi_{k_{1} - 1})}{\chi_{k}}, 
    \]
    for any $\varepsilon > 0$ and all $k\geq k_{1}$, where $k_{1}\geq 2$ is chosen so that $|a_{j}-L|\leq\varepsilon$ for every $j\geq k_{1}$. 
\end{proof}

\begin{lemma}\label{lem:lim-q-cont}
    Let $t_{0}>0$ and $a > 0$, and let $q : [t_{0}, +\infty) \to \R$ be a continuously differentiable function such that for $t\geq t_{0}$
    \begin{equation}\label{eq:limit-q-cont}
        a q(t) + t \dot{q}(t) = \ell (t) + r(t), 
    \end{equation}
    where $ \ell, r : [t_{0}, +\infty) \to \R$ are functions such that $\lim_{t\to +\infty} \ell(t) = L \in \R$ and $\int_{t_{0}}^{+\infty} \frac{|r(t)|}{t} dt < +\infty$. Then, $\lim_{t\to +\infty} q(t) = \frac{L}{a}$. 
\end{lemma}
\begin{proof}
    We multiply \eqref{eq:limit-q-cont} by $t^{a - 1}$ and obtain 
    \[
        \frac{d}{dt}(t^{a} q(t)) = a t^{a - 1} q(t) + t^{a} \dot{q}(t) = t^{a - 1} \ell(t) + t^{a - 1} r(t),
    \]
    which means that 
    \[
        q(t) = \frac{1}{t^{a}} \int_{t_{0}}^{t} \frac{d}{ds} (s^{a} q(s)) ds + \frac{t_{0}^{a} q(t_{0})}{t^{a}} = \frac{1}{t^{a}} \int_{t_{0}}^{t} s^{a - 1} \ell(s) ds + \frac{1}{t^{a}} \int_{t_{0}}^{t} s^{a - 1} r(s) ds + \frac{t_{0}^{a} q(t_{0})}{t^{a}}.
    \]
    Denote the three summands on the right-hand side by $I_{1}(t)$, $I_{2}(t)$ and $I_{3}(t)$, respectively. Since $\ell$ is locally integrable by \eqref{eq:limit-q-cont} and the assumption on $r$, Lemma \ref{lem:Cesaro-cont} with weight $s^{a-1}$ gives
    \[
        I_{1}(t) = \frac{t^{a} - t_{0}^{a}}{a t^{a}}
        \frac{\int_{t_{0}}^{t} s^{a-1}\ell(s)\,ds}{\int_{t_{0}}^{t} s^{a-1}\,ds}
        \to \frac{L}{a}
        \quad \text{as } t\to +\infty.
    \]
    Next, we claim that $\lim_{t\to +\infty} I_{2}(t) = 0$. Indeed, for $t_{0} \leq T \leq t$, we have 
    \begin{align*}
        |I_{2}(t)| &\leq \frac{1}{t^{a}}\int_{t_{0}}^{t} s^{a} \frac{|r(s)|}{s} ds = \frac{1}{t^{a}} \int_{t_{0}}^{T} s^{a} \frac{|r(s)|}{s} ds + \frac{1}{t^{a}}\int_{T}^{t} s^{a} \frac{|r(s)|}{s} ds \\
        &\leq \frac{1}{t^{a}} \int_{t_{0}}^{T} s^{a} \frac{|r(s)|}{s} ds + \frac{1}{t^{a}}\int_{T}^{t} t^{a} \frac{|r(s)|}{s} ds \\
        &\leq \frac{1}{t^{a}} \int_{t_{0}}^{T} s^{a} \frac{|r(s)|}{s} ds + \int_{T}^{+\infty} \frac{|r(s)|}{s} ds.
    \end{align*}
    It follows that $\limsup_{t\to +\infty} |I_{2}(t)| \leq \int_{T}^{+\infty} \frac{|r(s)|}{s} ds$. Since $T \geq t_{0}$ was arbitrary, by taking $T\to +\infty$ we obtain $\lim_{t\to +\infty} I_{2}(t) = 0$. Finally, we obviously have $\lim_{t\to +\infty} I_{3}(t) = 0$. 
\end{proof}

The previous lemma admits a discrete-time counterpart. 
\begin{lemma}\label{lem:lim-q-disc}
    Let $a > 0$ and let $(q_{k})_{k\geq 0}$ be a sequence such that for $k\geq 1$
    \begin{equation}\label{eq:lim-q-disc-1}
        a q_{k} + k (q_{k} - q_{k - 1}) = \ell_{k} + r_{k},
    \end{equation}
    where $(\ell_{k})_{k\geq 1}, (r_{k})_{k\geq 1}$ are sequences such that $\lim_{k\to +\infty} \ell_{k} = L \in \R$ and $\sum_{k = 1}^{+\infty} \frac{|r_{k}|}{k} < +\infty$. Then, $\lim_{k\to +\infty} q_{k} = \frac{L}{a}$.
\end{lemma}
\begin{proof}
    The recurrence \eqref{eq:lim-q-disc-1} can be rewritten as 
    \begin{equation}\label{eq:lim-q-disc-2}
        q_{k} - \frac{L}{a} = \frac{k}{k + a} \left(q_{k - 1} - \frac{L}{a}\right) + \frac{\ell_{k} - L}{k + a} + \frac{r_{k}}{k + a}.
    \end{equation}
    Fix $\varepsilon > 0$, and choose $N$ large enough such that for $k\geq N$ we have 
    \begin{equation}\label{eq:lim-q-disc-3}
        |\ell_{k} - L| \leq a \varepsilon \quad \text{and} \quad \sum_{k = N}^{+\infty} \frac{|r_{k}|}{k + a} \leq \varepsilon.
    \end{equation}
    From \eqref{eq:lim-q-disc-2}, for $k\geq N$ we thus obtain 
    \[
        \left| q_{k} - \frac{L}{a}\right| \leq \frac{k}{k + a} \left| q_{k - 1} - \frac{L}{a}\right| + \frac{a}{k + a} \varepsilon + \frac{|r_{k}|}{k + a}. 
    \]
    We may recursively apply the previous inequality up until $k = N$ and get 
    \begin{equation}\label{eq:lim-q-disc-4}
        \left| q_{k} - \frac{L}{a}\right| \leq \left(\prod_{j = N}^{k} \frac{j}{j + a}\right) \left| q_{N - 1} - \frac{L}{a}\right| + \varepsilon \sum_{j = N}^{k} \frac{a}{j + a} \prod_{i = j + 1}^{k} \frac{i}{i + a} + \sum_{j = N}^{k} \frac{|r_{j}|}{j + a}, 
    \end{equation}
    since the coefficient multiplying $\frac{|r_{j}|}{j + a}$ is always less than or equal to $1$. We focus on the coefficient accompanying $\varepsilon$: notice that 
    \[
        \frac{a}{j + a} \prod_{i = j + 1}^{k} \frac{i}{i + a} = \left( 1 - \frac{j}{j + a}\right) \prod_{i = j + 1}^{k} \frac{i}{i + a} = \prod_{i = j + 1}^{k} \frac{i}{i + a} - \prod_{i = j}^{k} \frac{i}{i + a}, 
    \]
    so the sum telescopes (with the convention that the empty product equals $1$)
    \[
        \sum_{j = N}^{k} \frac{a}{j + a} \prod_{i = j + 1}^{k} \frac{i}{i + a} = 1 - \prod_{i = N}^{k} \frac{i}{i + a} \leq 1. 
    \]
    Going back to \eqref{eq:lim-q-disc-4} and recalling \eqref{eq:lim-q-disc-3}, this means we now have 
    \[
        \left| q_{k} - \frac{L}{a}\right| \leq \left(\prod_{j = N}^{k} \frac{j}{j + a}\right) \left| q_{N - 1} - \frac{L}{a}\right| + 2\varepsilon. 
    \]
    Using the inequality $1 - x \leq e^{-x}$ we get
    \[
        0 \leq \prod_{j = N}^{k} \frac{j}{j + a} = \prod_{j = N}^{k} \left(1 - \frac{a}{j + a}\right) \leq \exp \left( - \sum_{j = N}^{k} \frac{a}{j + a}\right) \to 0 
    \]
    as $k\to +\infty$, which yields 
    \[
        \limsup_{k\to +\infty} \left| q_{k} - \frac{L}{a}\right| \leq 2\varepsilon.
    \]
    Since $\varepsilon > 0$ was arbitrary, our claim follows. 
\end{proof}

\begin{lemma}\label{lem:quasi-Fejer}
	Let $(a_{k})_{k\geq 1}, (b_{k})_{k\geq 1}, (d_{k})_{k\geq 1}, (s_{k})_{k\geq 1}$ be sequences of real numbers such that $(d_{k})_{k\geq 1}$ and $(s_{k})_{k\geq 1}$ are nonnegative and summable, $(b_{k})_{k\geq 1}$ is nonnegative, and 
	\begin{equation}\label{eq:quasi-Fejer-1}
		a_{k + 1} \leq (1 + d_{k})a_{k} - b_{k} + s_{k}
	\end{equation}
	for all $k\geq 1$. Then, $(a_{k})_{k\geq 1}$ is upper bounded. Moreover, if $(a_{k})_{k\geq 1}$ is lower bounded, then $\lim_{k\to +\infty} a_{k}$ exists and $(b_{k})_{k\geq 1}$ is summable.  
\end{lemma}
\begin{proof}
	From \eqref{eq:quasi-Fejer-1}, we momentarily drop the nonpositive term $-b_{k}$ and recursively write
	\begin{align}
		a_{k + 1} &\leq (1 + d_{k})a_{k} - b_{k} + s_{k} \leq (1 + d_{k})(1 + d_{k - 1})a_{k - 1} + (1 + d_{k}) s_{k - 1} + s_{k} \nonumber\\
		&\;\;\vdots \nonumber\\
		&\leq \left(\prod_{j = 1}^{k} (1 + d_{j})\right) |a_{1}| + \sum_{j = 1}^{k - 1} \left(\prod_{\ell = j + 1}^{k} (1 + d_{\ell})\right) s_{j} + s_{k}. \label{eq:quasi-Fejer-2}
	\end{align}
	Now, we use the inequality $1 + x \leq e^{x}$. Since $1 + d_{k} \geq 1$, for every $k\geq 1$ and $1 \leq k_{0} \leq k$, we get
	\[
		1\leq \prod_{j = k_{0}}^{k} (1 + d_{j}) \leq \prod_{j = k_{0}}^{k} e^{d_{j}} = \exp\left(\sum_{j = k_{0}}^{k} d_{j}\right) \leq \exp\left(\sum_{n = 1}^{+\infty} d_{n}\right).
	\]
	Plugging this upper bound back into \eqref{eq:quasi-Fejer-2} gives 
	\[
		a_{k + 1} \leq \exp\left(\sum_{n = 1}^{+\infty} d_{n}\right) |a_{1}| + \exp\left(\sum_{n = 1}^{+\infty} d_{n}\right) \sum_{j = 1}^{k} s_{j} \leq \exp\left(\sum_{n = 1}^{+\infty} d_{n}\right) |a_{1}| + \exp\left(\sum_{n = 1}^{+\infty} d_{n}\right) \sum_{n = 1}^{+\infty} s_{n} < +\infty, 
	\]
	which yields the upper boundedness of $(a_{k})_{k\geq 1}$. Denote $\sup |a| := \sup_{n\geq 1} |a_{n}|$. Assume now that $(a_{k})_{k\geq 1}$ is lower bounded. Again from \eqref{eq:quasi-Fejer-1}, we get 
	\[
		a_{k + 1} - a_{k} \leq d_{k}a_{k} - b_{k} + s_{k} \leq d_{k} \sup_{n\geq 1}a_{n} + s_{k},
	\]
	and since we just established that $\sup_{n\geq 1} a_{n} < +\infty$, the right-hand side of the previous inequality is summable. Combining this with the lower boundedness of $(a_{k})_{k\geq 1}$ yields the existence of $\lim_{k\to +\infty} a_{k}$; in particular, $\sup |a| < +\infty$. Going back to \eqref{eq:quasi-Fejer-1}, we get
	\[
		b_{k} \leq a_{k} - a_{k + 1} + d_{k}a_{k} + s_{k} \leq (a_{k} - a_{k + 1}) + d_{k} \sup |a| + s_{k}, 
	\]
	so summing the previous inequality from $j = 1$ to $j = k$ yields 
	\begin{align*}
		\sum_{j = 1}^{k} b_{j} &\leq \sum_{j = 1}^{k} (a_{j} - a_{j + 1}) + \sup |a| \sum_{j = 1}^{k} d_{j} + \sum_{j = 1}^{k} s_{j} \leq (a_{1} - a_{k + 1}) + \sup |a| \sum_{j = 1}^{+\infty} d_{j} + \sum_{n = 1}^{+\infty} s_{n} \\
		&\leq a_{1} + \sup |a| + \sup |a| \sum_{j = 1}^{+\infty} d_{j} + \sum_{n = 1}^{+\infty} s_{n} \\
		&< +\infty, 
	\end{align*}
	which finishes the proof of this lemma. 
\end{proof}

\printbibliography


\end{document}